\documentclass[11pt]{article}
\usepackage{textpos}
\renewcommand{\LARGE}{\Large}
\renewcommand{\Large}{\large}
\renewcommand{\j}{\ensuremath{\text{j}}}

\newcommand{\commentout}[1]{}

\newtheorem{lemma}{Lemma}

\usepackage{tabularx}
\usepackage{multirow}
\newtheorem{theorem}{Theorem}

\newtheorem{proposition}{Proposition}

\newtheorem{definition}{Definition}

\usepackage[shortlabels]{enumitem}

\usepackage{amsmath}
\usepackage{array}

\usepackage{amssymb}
\usepackage[normalem]{ulem}
\usepackage{amsxtra}
\usepackage{graphicx}
\usepackage{subfig}
\usepackage{epsfig}
\usepackage{natbib}
\usepackage{soul}
\usepackage{float}
\bibpunct[, ]{(}{)}{,}{a}{}{,}%
 \def\bibfont{\footnotesize}%
\newcommand{\E}{\mathbb{E}}

\newcommand{\R}{\mathbb{R}}
\newcommand{\N}{\mathbb{N}}

\newcommand{\Z}{\mathbb Z}
\usepackage[titletoc,title]{appendix}
\usepackage{titlesec}
\usepackage{amstext}
\DeclareMathOperator*{\argmax}{arg\,max}

\newtheorem{example}{Example}
\newtheorem{remark}{Remark}
\usepackage{xcolor}
\usepackage[mathscr]{eucal}
\usepackage{url}
\usepackage{tikz}
\usetikzlibrary{arrows.meta, positioning}
\usetikzlibrary{calc}
\usepackage{caption}
\renewcommand{\vec}[1]{\boldsymbol{#1}}
\usepackage{booktabs}
\usepackage{authblk}
\allowdisplaybreaks

\usepackage{algorithm}
\usepackage{algorithmic}
\usepackage{hyperref}
\ifdefined\XeTeXversion\else
  \ifpdf\else
    \usepackage{breakurl}
  \fi
\fi
\expandafter\def\expandafter\UrlBreaks\expandafter{\UrlBreaks%  save the current one
  \do\a\do\b\do\c\do\d\do\e\do\f\do\g\do\h\do\i\do\j%
  \do\k\do\l\do\m\do\n\do\o\do\p\do\q\do\r\do\s\do\t%
  \do\u\do\v\do\w\do\x\do\y\do\z\do\A\do\B\do\C\do\D%
  \do\E\do\F\do\G\do\H\do\I\do\J\do\K\do\L\do\M\do\N%
  \do\O\do\P\do\Q\do\R\do\S\do\T\do\U\do\V\do\W\do\X%
  \do\Y\do\Z\do\0\do1\do2\do3\do4\do5\do6\do7\do8\do9}

\title{{\bf {\LARGE Capacity of Collaborative and Multitasking
Stochastic Processes}}}
\vspace{0.5cm}

\author{Yuhong Shi, Zhichao Feng}
\affil{\footnotesize Department of Logistics and Maritime Studies, Faculty of Business, The Hong Kong Polytechnic University\\
       yu-hong.shi@connect.polyu.hk, zhi-chao.feng@polyu.edu.hk}
\usepackage{varioref}

\begin{document}

\baselineskip=19pt

\date{}
\maketitle

\vspace*{-1.4cm}

\begin{abstract}

\smallskip

\noindent \textbf{Problem definition:} Evaluating process capacity is a fundamental problem in operations management. In healthcare, manufacturing, and service systems, completing a job often requires multiple activities that share indivisible resources through collaboration (where a single activity simultaneously requires multiple resources) and multitasking (where a single resource serves multiple activities). While deterministic process capacity is characterized by a static linear program over resource-feasible activity configurations, random service times disrupt the resource synchronization of deterministic schedules. Consequently, it remains unclear how to characterize stochastic process capacity and whether service-time variability erodes it.
\smallskip

\noindent \textbf{Methodology/results:} We study a stochastic collaborative and multitasking process with independent and identically distributed service times. Defining stochastic process capacity as the supremum of long-run throughput rates achievable by nonanticipating policies, we prove that it equals the deterministic capacity benchmark evaluated at mean service times. Specifically, we first establish that deterministic capacity is a policy-independent upper bound on stochastic capacity, and show that a standard MaxWeight policy achieves any throughput rate up to this capacity benchmark when service is preemptive and unconstrained by precedence. Under nonpreemptive service and precedence constraints, however, naive MaxWeight policies can yield zero throughput; to overcome this, we augment MaxWeight with backlog-dependent review-and-drain frames (to synchronize resources) and sequential activity routing with backpressure (to prioritize eligible jobs), thereby achieving the full capacity. A numerical study of an assembly-and-inspection cell confirms that our policy achieves full capacity.\smallskip

\noindent \textbf{Managerial implications:} Our findings decouple strategic capacity planning from real-time scheduling: managers can evaluate capacity, identify process bottlenecks, and guide resource provisioning directly via the static linear program, while deploying our scheduling policies to achieve full capacity.

\bigskip

\noindent {\bf Keywords:}~{\em stochastic processes, process capacity, collaboration, multitasking, maximum pressure}
\end{abstract}

\section{Introduction}
\label{sec:introduction}

Process capacity (i.e., the maximum sustainable long-run throughput rate of a production or service system) is a foundational concept in operations management; its accurate assessment is essential for resource planning, bottleneck identification, and demand admission. In classical operations analysis, process capacity is evaluated via the textbook ``bottleneck formula'' (\citealp{anupindi2008managing,cachon2013matching,stevenson2015operations}), which computes each resource's workload in isolation and equates overall system capacity to that of the most heavily loaded resource. Modern healthcare, manufacturing, and service systems, however, are increasingly defined by the interplay of \emph{collaboration} and \emph{multitasking} \citep{gurvich2015collaboration,bo2019determining,dawande2021structure}. Collaboration occurs when a single activity simultaneously requires multiple indivisible resources, such as a surgical procedure requiring a surgeon, an anesthesiologist, and a nurse, or a cloud deployment requiring concurrent CPU, storage, and network capacity. Multitasking occurs when a single resource is shared across multiple activities, such as a clinician dividing time between pre-operative preparation and surgery, or a warehouse worker alternating between picking and packing orders. Together, collaboration and multitasking create synchronization constraints across resources: even when some resources are idle, a collaborative activity cannot begin until its entire required set of resources becomes available simultaneously. Evaluating process capacity therefore requires determining how subsets of activities that can run in parallel (called \emph{configurations}) are scheduled over time, rather than examining individual resources in isolation.

In deterministic settings, process capacity and its bottleneck structures are characterized by a static linear program (LP) that allocates time across resource-feasible activity configurations, and this capacity can be achieved via offline cyclic schedules even under nonpreemptive service and precedence constraints \citep{bo2019determining,dawande2021structure}. Real-world operational environments, however, are inherently stochastic: random service times continually disrupt such offline cyclic schedules, requiring scheduling decisions to be made online without knowledge of future service durations. 
Moreover, standard dynamic scheduling policies such as MaxWeight and maximum pressure, which select resource-feasible configurations to maximize completion rates weighted by queue lengths or inter-stage queue differentials, achieve throughput optimality in preemptive or non-collaborative stochastic processing networks \citep{tassiulas1990stability,dai2005maximum}. When collaboration and multitasking are combined with random nonpreemptive service, however, ongoing activities finish at staggered times and retain their resources until completion, which can persistently lock out multi-resource collaborative activities. Consequently, three fundamental questions remain open: how to characterize stochastic process capacity, whether service-time variability erodes it relative to the deterministic benchmark, and how to schedule shared resources in real time to achieve full capacity.

To answer these questions, we study a stochastic collaborative and multitasking process with independent and identically distributed (i.i.d.) service times of finite mean. Focusing on \emph{admissible} policies (those that make nonanticipating decisions while respecting the process's operating constraints), we evaluate each policy by its almost-sure long-run throughput rate and define \emph{stochastic process capacity} as the supremum of these achievable rates across all admissible policies. Remarkably, we prove that stochastic process capacity suffers no structural loss: it exactly equals the deterministic capacity benchmark evaluated at the mean service times, regardless of whether execution is preemptive or nonpreemptive, and whether activities are subject to precedence constraints.

Our findings establish a clean separation principle for managing collaborative and multitasking operations: strategic capacity planning and real-time scheduling can be decoupled without loss of optimality. For long-term planning decisions, such as capacity evaluation, bottleneck identification, and resource investment, managers need not rely on complex stochastic simulations or account for fine-grained precedence topologies and preemption rules; the static configuration LP and its dual, evaluated at mean service times, completely determine the system's stochastic capacity and bottleneck structures. Meanwhile, the burden of absorbing service-time variability, preventing multi-resource starvation, and enforcing precedence constraints shifts entirely to real-time scheduling. At this operational level, our constructive policies reveal a counterintuitive principle: deliberately sacrificing myopic resource utilization---whether by enforcing brief synchronization pauses or restricting within-job parallelism via sequential activity routing---is precisely what unlocks full long-run capacity.

\subsection*{Main Results and Analysis}
\label{subsec:intro-contributions}

Our main contribution is proving that stochastic process capacity equals the deterministic capacity benchmark (i.e., the optimal value of the configuration LP) evaluated at mean service times. We establish this characterization in two parts: first showing that the LP optimum bounds the long-run throughput of every admissible policy from above, and then constructing dynamic scheduling policies that achieve every rate up to this benchmark almost surely across progressively more constrained operating regimes. The central challenge is translating the static time-sharing allocation of the LP into a real-time schedule that coordinates shared resources for eligible activities under random service~times.

\smallskip

\noindent {\bf Universal Upper Bound and Preemptive Benchmark.}
We begin with one copy of each resource. Under any admissible policy, the realized fractions of time spent in each configuration form a feasible allocation for the static LP. By the strong law of large numbers, an activity's busy-time fraction divided by its mean service time gives its long-run completion rate; since every job requires every activity, the LP optimum bounds job throughput from above. For achievability, admitting jobs at any target rate up to this bound reduces the problem to \emph{pathwise stability}: ensuring that activity queues grow sublinearly over time so that long-run departures match admissions. Under preemptive service without precedence, the standard MaxWeight policy maximizes the queue-weighted completion rate, which is always at least the corresponding weighted rate under an optimal LP allocation. In a \emph{fluid limit}, obtained by rescaling time and queues proportionally, we show that service preserves this maximum rate and thus reduces a quadratic Lyapunov function (half the sum of squared queue lengths) at least as fast as admissions increase it, keeping all fluid queues at zero and proving pathwise stability even at full capacity.

\smallskip

\noindent {\bf Review-and-Drain Synchronization for Nonpreemptive Service.}
Unlike the preemptive setting, nonpreemptive service forces ongoing tasks (where each task is a job's execution of an activity) to retain their resources until completion. Starting new tasks whenever resources become free can keep those resources staggered so they are never simultaneously available for a collaborative activity, trapping naive MaxWeight at zero throughput even strictly below capacity (Example~\ref{ex:npp-counterexample}). Our \emph{review-and-drain} policy eliminates locking by holding a selected configuration fixed over a nominal interval and then suspending new starts at the interval cutoff to drain all ongoing tasks, freeing all resources together. Scaling nominal intervals sublinearly with the backlog makes pauses infrequent as queues grow while keeping decisions responsive. Analytically, bounding total drain time is challenging because tasks still running at cutoffs depend on past decisions and skew toward longer durations, so the law of large numbers cannot be applied directly to them. Yet infrequent cutoffs wait for only a vanishing fraction of tasks, and we develop a uniform sample-selection estimate requiring only finite mean service times to prove that any such fraction accounts for a negligible share of total work. In the precedence-free regime, this recovers the fluid Lyapunov argument, yielding pathwise stability.

\smallskip

\noindent {\bf Sequential Activity Routing and Backpressure for Precedence Constraints.}
Under general precedence constraints, total unfinished counts conflate ready tasks with blocked ones awaiting upstream predecessors, while tracking exact eligibility requires monitoring each job's set of completed activities. We bypass per-job tracking via \emph{sequential activity routing}, which sends all jobs through the same precedence-respecting order and induces a tandem chain of executable queues in which each job awaits only its next activity. At each review, our policy selects a configuration via \emph{backpressure}, weighting each activity's completion rate by its \emph{differential pressure} (its queue excess over the next stage) and pruning zero-pressure activities to avoid pushing jobs into more congested downstream stages. Extending our fluid Lyapunov analysis to these tandem queues, we prove that the policy achieves full capacity for \emph{any} precedence-respecting order. This reveals a notable operational insight: although restricting each job to sequential, one-at-a-time execution may affect individual flow times, it sacrifices no long-run throughput, as executing resource-compatible activities in parallel across \emph{different} jobs suffices to achieve the capacity benchmark.

\smallskip

\noindent {\bf Extension to Multiple Resource Copies.}
Finally, we extend our capacity characterization and scheduling framework to settings with multiple interchangeable copies of each resource, where several jobs can execute the same activity in parallel. Because parallel tasks at the same activity can finish out of start order, our single-copy strong-law argument no longer applies directly. Yet the finite number of resource copies limits how many tasks can be in progress at once, so their remaining work is negligible relative to elapsed time, restoring the link between total processing effort and task completions. Our extended policy retains sequential activity routing and review-and-drain frames and uses backpressure at each review to decide how many parallel tasks to run at each activity, achieving the multi-copy deterministic capacity benchmark.

\section{Literature Review}
\label{sec:related-literature}

Our work contributes to two main streams of literature: (i) the analysis of
process capacity under collaboration and multitasking, and (ii) the dynamic
scheduling of stochastic processing networks.

The first stream studies how collaboration and multitasking shape process
capacity
(\citealp{gurvich2015collaboration,gurvich2018prioritization,bo2019determining,dawande2021structure,feng2021capacity}).
\citet{gurvich2015collaboration} show that when indivisible resources must be
used simultaneously, synchronization requirements can create unavoidable
idleness, causing the classical isolated-resource bottleneck formula to overestimate capacity. They formulate
the \emph{static planning problem for collaboration} (SPPC) to compute network
utilization for a given throughput rate and identify a nested collaboration
architecture under which the bottleneck formula is exact. Focusing on
deterministic single-product processes,
\citet{bo2019determining} characterize process capacity via a configuration-based linear
program related to the fractional chromatic number of the collaboration graph,
and show that precedence and nonpreemption constraints can be accommodated without capacity loss through offline
$k$-unit cyclic schedules. Building on this framework, \citet{dawande2021structure} use
the dual fractional-clique problem to characterize bottleneck structures of
activities and bottleneck sets of resources, applying these characterizations
to resource-investment and process-design decisions. Whereas \citet{bo2019determining} and
\citet{dawande2021structure} study deterministic processes using offline cyclic
schedules, we analyze collaborative and multitasking
processes under stochastic service times and nonanticipating control, proving that their static LP benchmark evaluated at mean service times remains the exact stochastic capacity and retains the same dual bottleneck structure.

\medskip

The second stream focuses on the dynamic scheduling of stochastic processing
networks (SPNs), a general framework introduced by
\citet{harrison2003brownian,harrison2002stochastic,harrison2003broader}; see also
\citet{jiang2010scheduling}. A cornerstone of this literature is the
development of MaxWeight and maximum-pressure policies, pioneered by
\citet{tassiulas1990stability} and extended to general processing networks by
\citet{tassiulas2000allocation} and \citet{dai2005maximum}. Using fluid models,
\citet{dai2005maximum} connect static linear-programming planning problems with
dynamic scheduling and prove that maximum-pressure policies are throughput
optimal when service is preemptive. When service is nonpreemptive, however,
they show that maximum-pressure policies can fail to stabilize the network;
their nonpreemptive throughput-optimality result is therefore restricted to
\emph{reversed Leontief} networks---in which each activity requires only a
single processor, ruling out collaboration---under additional service-time
regularity. In contrast, our model features collaborative activities that hold
multiple indivisible resources simultaneously (violating the reversed Leontief
property) together with job-level precedence constraints. Building on discrete-review and variable-frame ideas (\citealp{maglaras1999dynamic,celik2011variable}), we establish pathwise stability by combining backlog-dependent review-and-drain frames with sequential activity routing and differential backpressure.
\medskip

Analogous notions of collaboration and multitasking also arise in
resource-constrained project scheduling
(\citealp{brucker1999resource,Dorndorf2000,Mohring2003,Debels2007,Hartmann2010}),
resource-constrained machine scheduling (\citealp{Dobson1989,Wang2015}),
fork--join networks (\citealp{ozkanward2019forkjoin,ozkan2022forkjoin}), and
loss networks (\citealp{Kelly1991,Bertsimas1999,Jung2019}). Whereas project-scheduling
and machine-scheduling studies primarily focus on deterministic or
finite-horizon problems such as makespan minimization, and fork--join and
loss-network models focus on specific network topologies or blocking systems,
we characterize the long-run capacity of collaborative and multitasking
stochastic processes and construct dynamic scheduling policies that
achieve their capacity.

\section{Preliminaries: Deterministic Process and Capacity Benchmark}
\label{sec:deterministic-preliminaries}

We first present the deterministic benchmark, which builds upon the single-product process models of \citet{bo2019determining}. Consistent with their work, the completion of each flow unit requires a specific collection of activities that share resources through collaboration and multitasking. Section~\ref{sec:process-architecture} formally defines the deterministic process and its resource-feasible configurations, while Section~\ref{sec:deterministic-benchmark} presents the deterministic capacity characterization that serves as the benchmark for our analysis. 

\subsection{Deterministic Process Architecture}
\label{sec:process-architecture}

A deterministic, single-product process $\mathcal P^D$ is described by the following components.  The finite, nonempty set of activities required to produce one flow unit is denoted by $V=\{v_1,v_2,\ldots,v_n\}$. Each flow unit must undergo every activity in $V$ exactly once. This convention is
without loss of generality: repeated occurrences of the same task can be modeled as distinct activities. Let $m_v$ denote the deterministic processing time of activity $v\in V$, and let $\vec m=(m_v)_{v\in V}$ be the vector of these processing times. Let $W$ be the finite set of resources, with $N_w$ denoting the number of available units of resource $w\in W$. Write $\vec N=(N_w)_{w\in W}$ for the vector of resource multiplicities. For each activity $v\in V$, let $W_v\subseteq W$ denote the nonempty set of resources required simultaneously throughout its execution; specifically, one unit of each resource in  $W_v$ is occupied whenever an instance of activity $v$ is in progress.  Precedence relationships are represented by a directed acyclic graph (DAG) $G=(V,A)$, where, for $v_i, v_j\in V$, a directed edge $(v_i,v_j)\in A$ indicates that activity $v_i$ must be completed before $v_j$ can begin. If the process has no precedence constraints, then $A=\emptyset$. Finally, an indicator $\mathcal Z\in\{0,1\}$ specifies whether preemption is allowed in the processing of the activities. We set $\mathcal Z=0$ for preemptive processing and $\mathcal Z=1$ for nonpreemptive processing. Using these components, we denote the deterministic process by the tuple
\[
\mathcal P^D
:=
\bigl(
V,A,\vec m,W,
\vec N,
(W_v)_{v\in V},
\mathcal Z
\bigr).
\]
The process exhibits \emph{collaboration} if at least one activity requires
multiple resources simultaneously (i.e., $|W_v|\ge 2$ for some
$v\in V$). It exhibits \emph{multitasking} if at least one resource is required
by multiple activities (i.e., there exist distinct $v_i,v_j\in V$ such that $W_{v_i}\cap W_{v_j}\neq \emptyset$).

\medskip

Throughout the paper, except when extending our results to multiple resource copies in Remark~\ref{rem:multiple-copies} and Appendix~\ref{sec:multiple-copies}, we assume that exactly one unit of each resource is available:
\begin{equation}
\label{eq:one-copy-per-resource}
N_w=1 \quad \text{for all } w\in W.
\end{equation}
Under assumption \eqref{eq:one-copy-per-resource}, resource conflicts can be captured by a \emph{collaboration graph} 
$H=(V,E)$. In this graph, each node $v\in V$ represents an activity, and an edge connects two activities if and only if they share at least one common resource: $E=\{(v,\tilde v)\in V\times V: W_v\cap W_{\tilde v}\neq \emptyset,\, v\neq \tilde v\}$.
A key implication of the collaboration graph is that any set of activities that can be performed simultaneously corresponds to an {\em independent set} of this graph, meaning no two activities in the set share a common resource.
Let $\mathcal I$ denote the collection of all such resource-feasible configurations (i.e., independent sets) in $H$: $\mathcal I=\{S\subseteq V: W_v\cap W_{\tilde v}=\emptyset \text{ for all distinct } v,\tilde v\in S\}$.

\subsection{Computing Deterministic Process Capacity}
\label{sec:deterministic-benchmark}
The capacity of $\mathcal P^D$, denoted by $\mu(\mathcal P^D)$, is the maximum throughput rate that can be achieved by allocating processing time across all feasible configurations in $\mathcal I$. We represent this allocation as a time-sharing vector $\vec x=(x_I)_{I\in\mathcal I}$, where $x_I\ge 0$ is the fraction of time allocated to the configuration~$I$; thus, $\sum_{I\in \mathcal I}x_I = 1$. Idle time is represented by the empty
configuration.
Then, $\vec x$ belongs
to the~simplex
\begin{align}\label{eq:simplex}
\Delta_{\mathcal I}
:=
\left\{
\vec x:
 x_I\ge 0\ \text{for all }I\in\mathcal I,
 \quad
 \sum_{I\in\mathcal I}x_I=1
\right\}.
\end{align}
Given an allocation $\vec x\in\Delta_{\mathcal I}$, activity $v$ is assigned a fraction
$\sum_{I\in\mathcal I}x_I\mathbf 1\{v\in I\}$ of calendar time. Since each instance of activity $v$ requires $m_v$ units of processing time, its effective completion rate is
\begin{align}\label{eq:output_rate_v}
s_v(\vec x):=\sum_{I\in\mathcal I}x_I\frac{\mathbf 1\{v\in I\}}{m_v},\qquad v\in V.
\end{align}

Because every completed flow unit requires exactly one completion of every activity, the process can sustain a throughput rate $\theta$ under an allocation $\vec x$ only if $s_v(\vec x)\ge\theta$ for all $v\in V$. The process capacity is defined as the maximum throughput rate that can be sustained across all activities.  Following the configuration-based characterization of \citet{bo2019determining}, we can compute this deterministic process capacity via the following linear program:
\begin{align}  \notag
\mu(\mathcal P^D) =\max ~~~ & \theta \\    \label{Primal-LP} \tag{$P$}
\text{s.t.}~~~ & s_v(\vec x)  \ge \theta~~\text{for}~~v\in V, \\  \notag
& \sum_{I\in \mathcal I}x_I  = 1,\\ \notag
& x_I  \ge 0~~\text{for}~~I\in \mathcal I.
\end{align}
Equivalently, $\mu(\mathcal P^D)=\max_{\vec x\in\Delta_{\mathcal I}}\min_{v\in V}s_v(\vec x)$.

\section{Stochastic Process, Capacity, and Upper Bound}
\label{sec:model-pathwise-capacity}

We now formulate the stochastic counterpart of the deterministic process and establish a policy-independent upper bound on its capacity. While the system retains the activity and resource architecture of Section~\ref{sec:deterministic-preliminaries}, the processing times are now random, and scheduling decisions must be made online without future information. Section~\ref{sec:stochastic-capacity} formalizes this stochastic setting, specifies the class of admissible policies, and defines stochastic process capacity as the supremum of achievable long-run throughput rates. Section~\ref{sec:common-upper-bound} then shows that the deterministic capacity $\mu(\mathcal P^D)$ provides an upper bound on the capacity of the corresponding stochastic process.

\subsection{Stochastic Model and Process Capacity}
\label{sec:stochastic-capacity}

\paragraph{Stochastic Process and Primitives.}
We refer to a flow unit as a \emph{job} and its required execution of
activity $v\in V$ as an activity-$v$ \emph{task}.
Following \citet{bo2019determining}, we assume that an unlimited supply of jobs is
available in an external input reservoir, from which a policy admits
jobs into the system over time.
Initially, no jobs have been admitted and all resources are idle.
We index admitted jobs by $j=1,2,\ldots$ in admission order, breaking
ties according to a fixed rule. To model stochastic processing times, we associate each activity
$v\in V$ with an i.i.d.\ sequence of random service requirements
$\{\sigma_{v,k}\}_{k\geq1}$ satisfying $\sigma_{v,1}>0$ a.s.\ and $\mathbb E[\sigma_{v,1}]=m_v\in(0,\infty)$,
where the mean $m_v$ matches the deterministic processing time in
$\mathcal P^D$, and the sequences are mutually independent across
activities.
Specifically, for each $k\ge 1$, the $k$th activity-$v$ task to initiate service has service requirement $\sigma_{v,k}$. Retaining the structural components of
Section~\ref{sec:process-architecture}, we represent the stochastic
process by the tuple
\[
\mathcal P^S
:=
\bigl(
V,A,\{\sigma_{v,k}\}_{v\in V,k\geq1},
W,\vec N,(W_v)_{v\in V},\mathcal Z
\bigr).
\]

\paragraph{Admissible Policies and Capacity.}
A policy $\pi$ specifies which activities are scheduled on each job at each time $t \ge 0$. Specifically, we define
\[
I_{j,v}^{\pi}(t):=
\begin{cases}
1, & \text{if the activity-$v$ task of job $j$
          receives service at time $t$},\\
0, & \text{otherwise}.
\end{cases}
\]
The cumulative processing effort received by the activity-$v$ task of job $j$ up to time $t$ is $\int_0^t I_{j,v}^\pi(s)\,ds$; the task completes as soon as this effort reaches its service requirement. A policy is \emph{admissible} if it respects the operating constraints of Section~\ref{sec:process-architecture}: at every time $t$, the set of activities receiving service must belong to the feasible configuration family $\mathcal I$; task executions must satisfy the precedence constraints in $A$; and tasks run nonpreemptively when $\mathcal Z=1$. When preemption is allowed ($\mathcal Z=0$), an interrupted task at activity $v$ retains its accumulated effort and must be resumed and completed before another task at activity $v$ can start. In addition, the policy must be \emph{nonanticipating}, meaning that scheduling decisions at any time $t$ depend only on the history observed up to time $t$, without knowledge of the realized service requirements of unfinished or future tasks.

Let $\Pi$ denote the class of all admissible policies for $\mathcal P^S$. For any policy $\pi\in\Pi$, let $D^\pi(t)$ denote the cumulative number of jobs that have completed all of their required tasks by time $t$. We extend the deterministic throughput definition to the stochastic setting by measuring the long-run throughput rate that a policy guarantees almost surely. Specifically, we say that a throughput rate $r\geq0$ is \emph{achievable} under $\pi$ if
\begin{equation}\label{eq:throughput-rate}
\mathbb P\!\left(
\liminf_{t\to\infty}\frac{D^\pi(t)}{t}\geq r
\right)=1.
\end{equation}
We then define the \emph{almost-sure throughput rate} of policy $\pi$ as $r^\pi := \sup\{r\geq0 : r \text{ is achievable under }\pi\}$. Taking the supremum of $r^\pi$ over all admissible policies yields the capacity of the stochastic process.

\begin{definition}[Stochastic Process Capacity]
\label{def:stochastic-capacity}
The capacity of the stochastic process $\mathcal P^S$ is
\begin{equation*}
\mu(\mathcal P^S):=\sup_{\pi\in\Pi}r^\pi.
\end{equation*}
\end{definition}

\subsection{An Upper Bound on the Capacity}
\label{sec:common-upper-bound}

We next show that the deterministic benchmark $\mu(\mathcal P^D)$
bounds the stochastic process capacity $\mu(\mathcal P^S)$ from above.
While process capacity is measured through completed jobs, service
requirements and resource conflicts operate at the activity level.
For any admissible policy $\pi\in\Pi$ and activity $v\in V$, let
$D_v^\pi(t)$ denote the cumulative number of activity-$v$ tasks
completed by time $t$. Because every completed job has finished one task at each activity, $D^\pi(t)\leq D_v^\pi(t)$ for all $v\in V$ and $t\geq 0$.

We next relate task completions to the cumulative processing effort delivered by the policy. Let
\begin{align}\label{eq:busy_time}
B_v^\pi(t):=\sum_{j\geq1}\int_0^t I_{j,v}^\pi(s)\,ds
\end{align}
denote the cumulative busy time of activity $v$ up to time $t$ under policy $\pi$. By the strong law of large numbers for service requirements, the following lemma shows that dividing an activity's busy-time fraction $B_v^\pi(t)/t$ by its mean processing time $m_v$ yields its completion rate $D_v^\pi(t)/t$, up to an error that vanishes as $t\to\infty$. All proofs omitted from the main text are provided in the Online Appendix.
\begin{lemma}
\label{lem:busy-time-rate}
For every admissible policy $\pi\in\Pi$, almost surely,
\begin{equation*}
\frac{B_v^\pi(t)-m_vD_v^\pi(t)}{t}\longrightarrow 0 \qquad \text{as } t\to\infty,
\qquad v\in V.
\end{equation*}
\end{lemma}

Because activities sharing a resource cannot be processed simultaneously, the busy times $B_v^\pi(t)$ in Lemma~\ref{lem:busy-time-rate} must be jointly realized by time-sharing across resource-feasible configurations in $\mathcal I$, which connects stochastic throughput directly to the deterministic capacity in~\eqref{Primal-LP}. Specifically, let
\[
Y^\pi(t):=\left\{
v\in V:\sum_{j\geq1}I_{j,v}^\pi(t)>0
\right\}
\]
denote the set of activities receiving service at time $t$ under policy $\pi\in\Pi$. Resource feasibility requires $Y^\pi(t)\in\mathcal I$ for almost every $t\ge 0$. For each $I\in\mathcal I$ and $t> 0$, the cumulative time spent in configuration~$I$ up to time $t$ and the corresponding fraction of elapsed time are given by
\begin{align}\label{eq:I-time}
T_I^\pi(t):=\int_0^t\mathbf 1\{Y^\pi(s)=I\}\,ds \quad\text{and}\quad
x_I^\pi(t):=\frac{T_I^\pi(t)}{t}.
\end{align}
Note that $\mathcal I$ includes the empty configuration to account for periods when all resources are idle. Hence, $\sum_{I\in\mathcal I} T_I^\pi(t)=t$ and the time-sharing vector $\vec x^\pi(t):=(x^\pi_I(t))_{I\in\mathcal I}$  belongs to the simplex $\Delta_{\mathcal I}$ defined in~\eqref{eq:simplex}. Evaluating the effective completion rate of activity $v$ from~\eqref{eq:output_rate_v} at $\vec x^\pi(t)$ yields
\begin{equation}
\label{eq:occupation-busy-identity}
s_v(\vec x^\pi(t))
=
\sum_{I\in\mathcal I}
x_I^\pi(t)\frac{\mathbf 1\{v\in I\}}{m_v}
=
\frac{B_v^\pi(t)}{m_vt},
\qquad v\in V.
\end{equation}

Combining this time-sharing representation with Lemma~\ref{lem:busy-time-rate} and the deterministic capacity in~\eqref{Primal-LP} establishes the following upper bound.

\begin{theorem}
\label{thm:common-upper-bound}
For every admissible policy $\pi\in \Pi$,
\begin{equation}
\label{eq:pathwise-upper-bound}
\limsup_{t\to\infty}\frac{D^\pi(t)}{t}\leq\mu(\mathcal P^D)
\qquad\text{a.s.}
\end{equation}
Consequently, $\mu(\mathcal P^S) \leq\mu(\mathcal P^D)$.
\end{theorem}
We establish this bound by noting that the job completion rate $D^\pi(t)/t$ is always limited by the slowest activity's completion rate $\min_{v\in V} D_v^\pi(t)/t$. By Lemma~\ref{lem:busy-time-rate} and~\eqref{eq:occupation-busy-identity}, this bottleneck rate tracks $\min_{v\in V} s_v(\vec x^\pi(t))$ under the policy's realized time-sharing allocation $\vec x^\pi(t)\in\Delta_{\mathcal I}$, which by definition cannot exceed the optimal value $\mu(\mathcal P^D)$ of the deterministic program~\eqref{Primal-LP}.

%\ZF{The proof compares the bottleneck rate under a policy's realized time-sharing
%allocation with the optimal value of the deterministic capacity program, using Lemma~\ref{lem:busy-time-rate} to account for random service times.} 

% Replaces the original Section 6 after adopting the revised Section 4.
% Do not also insert the earlier admission_bridge.tex: it is incorporated here.
% The labels sec:operational-regimes, prop:activity-characterization, and
% thm:main-capacity retain their original mathematical roles.
% Replaces the original Section 6 after adopting the revised Section 4.
% Do not also insert the earlier admission_bridge.tex: it is incorporated here.
% The labels sec:operational-regimes, prop:activity-characterization, and
% thm:main-capacity retain their original mathematical roles.
\section{Preemptive and Non-Precedence Benchmark}
\label{sec:scenario1}

Theorem~\ref{thm:common-upper-bound} establishes the deterministic process
capacity $\mu(\mathcal P^D)$ as a policy-independent upper bound on
stochastic process capacity. 
We now construct admissible policies that
achieve every target throughput rate $\lambda\leq\mu(\mathcal P^D)$ almost
surely, showing that this upper bound is both tight and attained.
%We now construct admissible online policies to show that this bound is tight. Because capacity is defined as the supremum of achievable throughput rates, it suffices to construct policies that achieve every target rate $\lambda\in[0,\mu(\mathcal P^D))$ almost surely.

We begin with a relaxed benchmark process
$\mathcal P_0^S$, in which preemption is allowed ($\mathcal Z=0$) and there
are no precedence constraints ($A=\emptyset$). In this setting, all tasks of
a job become eligible for service immediately upon admission, and ongoing
tasks can be interrupted to switch among resource-feasible configurations
instantaneously. Let $\Pi_0$ denote the class of admissible policies for $\mathcal P_0^S$, with capacity $\mu(\mathcal P_0^S):=\sup_{\pi\in\Pi_0} r^\pi$. Section~\ref{subsec:s1-policy-achievability} introduces our controlled
renewal admission scheme and defines the MaxWeight policy.
Section~\ref{subsec:s1-fluid-analysis} then develops a fluid-limit
stability analysis to show that the MaxWeight policy achieves every
throughput rate $\lambda\leq\mu(\mathcal P^D)$, thereby establishing
$\mu(\mathcal P_0^S)=\mu(\mathcal P^D)$. Section~\ref{sec:nonpreemptive-precedence}
builds on this benchmark to incorporate nonpreemptive service
and precedence constraints.

\subsection{Controlled Admission and the MaxWeight Policy}
\label{subsec:s1-policy-achievability}
To achieve a target throughput rate $\lambda\le \mu(\mathcal P^D)$, a policy
must specify both job admissions from the external reservoir and service
allocations over time. We decouple these two decisions: we first admit jobs
into the system at a long-run rate $\lambda\le\mu(\mathcal P^D)$, and we then
construct a dynamic scheduling rule under which the long-run departure rate
matches this admission rate.

Specifically, for any fixed $0<\lambda\leq\mu(\mathcal P^D)$,
%for any fixed $0<\lambda<\mu(\mathcal P^D)$, 
let $\{X_\ell^\lambda\}_{\ell\geq1}$ be an i.i.d.\ sequence of inter-admission
times, independent of all service requirements, satisfying
$X_1^\lambda>0$ almost surely and $\mathbb E[X_1^\lambda]=\lambda^{-1}<\infty$.
Let $N^\lambda(t)$ denote the cumulative number of jobs admitted into the
system up to time $t$, governed by the renewal counting process
\begin{equation}
\label{eq:controlled-admission}
N^\lambda(t)
:=
\max\left\{
k\in\mathbb Z_{\geq0}:
\sum_{\ell=1}^{k}X_\ell^\lambda\leq t
\right\}
\end{equation}
(with $N^0(t)\equiv0$ for $\lambda=0$).
By the strong law of large numbers for renewal processes, $N^\lambda(t)/t\to\lambda$ almost surely as $t\to\infty$. Throughout the achievability
analysis, we omit the superscripts $\lambda$ and $\pi$ when the admission
rate and policy are clear from the context.

To determine whether a scheduling policy sustains the admission rate
$\lambda$, we track the unfinished work remaining from admitted jobs.
At any time $t\ge 0$, the number of unfinished
activity-$v$ tasks is given by
\begin{equation}
\label{eq:unfinished-activity-Q}
    Q_v(t):=N(t)-D_v(t),
\qquad v\in V,
\end{equation}
while $N(t)-D(t)$ represents the number of incomplete admitted jobs in the
system. Following \citet{dai2005maximum}, we say that the process is
\emph{pathwise stable} (or simply \emph{stable}) under a policy if $Q_v(t)/t\to 0$ almost surely as $t\to\infty$ for every $v\in V$.
The following proposition shows that achieving throughput rate $\lambda$ under
controlled renewal admissions is equivalent to pathwise stability.

\begin{proposition}
\label{prop:activity-characterization}
Consider an admissible policy under which $N(t)/t\to\lambda$ almost surely
for some finite $\lambda\geq0$. The following statements are equivalent:
\begin{enumerate}
\item[\textnormal{(i)}]
The policy achieves throughput rate $\lambda$ as in \eqref{eq:throughput-rate},
i.e., $\liminf_{t\to\infty} D(t)/t \geq \lambda$ almost surely.

\item[\textnormal{(ii)}]
Every activity has completion rate $\lambda$, i.e.,
$D_v(t)/t\to\lambda$ almost surely for every $v\in V$.

\item[\textnormal{(iii)}]
The process is pathwise stable, i.e.,
$Q_v(t)/t\to0$ almost surely for every $v\in V$.
\end{enumerate}
\end{proposition}
This equivalence follows from two simple accounting facts: first, $D(t)\leq D_v(t)\leq N(t)$ for every $v\in V$, because a job departs only after completing all activities and no task can finish before its job is admitted; second, $0\leq N(t)-D(t)\leq \sum_{v\in V}Q_v(t)$, because every incomplete job has at least one unfinished task. Dividing these bounds by $t$ and using $N(t)/t\to\lambda$ almost surely shows that the job departure rate $D(t)/t$ matches the admission rate $\lambda$ if and only if every activity completes tasks at rate $\lambda$, or equivalently, the unfinished task queues satisfy $Q_v(t)/t\to0$.

Guided by Proposition~\ref{prop:activity-characterization}, we now define a MaxWeight policy in $\Pi_0$ designed to stabilize the queues $\vec Q(t)=(Q_v(t))_{v\in V}$ for any $\lambda\leq\mu(\mathcal P^D)$. Under this policy, tasks at each activity are served in first-come, first-served (FCFS) order determined by job index; if a task is interrupted, it retains its accumulated effort and its FCFS position, resuming before any new task at that activity begins service. To allocate resources across activities, we define the weight of each feasible configuration $I\in\mathcal I$ for a given queue-length vector $\vec q=(q_v)_{v\in V}$ by
\[
W_I(\vec q):=\sum_{v\in I}\frac{q_v}{m_v}.
\]
Because $1/m_v$ is the long-run completion rate of activity $v$, $W_I(\vec q)$ measures the queue-weighted completion rate of configuration $I$. At each time $t$, the policy selects a configuration that maximizes $W_I(\vec Q(t))$ (breaking ties according to a fixed ordering of $\mathcal I$):
\begin{equation}
C(t)\in\argmax_{I\in\mathcal I}W_I(\vec Q(t)).
\label{eq:p0-mw-selection}
\end{equation}
Each activity $v\in C(t)$ with $Q_v(t)>0$ then serves its unfinished tasks in FCFS order, while all other activities remain idle.

\subsection{Fluid-Limit Stability Analysis}
\label{subsec:s1-fluid-analysis}
We establish pathwise stability of the MaxWeight policy through a four-step fluid-limit analysis:
\begin{enumerate}
\item[\textnormal{1.}] \emph{Sample-path service accounting.} We decompose the time scheduled for each activity into actual busy time (when its queue is nonempty) and unused time (when its queue is empty), and use a functional law of large numbers (FLLN) to relate busy time to task completions.
\item[\textnormal{2.}] \emph{Fluid-limit dynamics.} By scaling time and queue lengths to smooth out random fluctuations, we derive the deterministic fluid-limit equations of the system and show that the MaxWeight rule maximizes the queue-weighted completion rate of the fluid queues.
\item[\textnormal{3.}] \emph{Lyapunov drift.} For any admission rate $\lambda \le \mu(\mathcal P^D)$, we show that service under the MaxWeight policy reduces a quadratic Lyapunov function at least as fast as admissions increase it, forcing fluid queues starting from zero to remain identically zero.
\item[\textnormal{4.}] \emph{Pathwise stability.} Finally, we show that having identically zero fluid queues implies that the original stochastic queues grow sublinearly over time ($Q_v(t)/t \to 0$ almost surely).
\end{enumerate}

To carry out the first step, we distinguish between the configuration selected by the policy and the service actually delivered. At time $t$, the MaxWeight policy selects a nominal configuration $C(t)$ according to~\eqref{eq:p0-mw-selection}. For each $I\in\mathcal I$, let $T_I^C(t):=\int_0^t\mathbf 1\{C(s)=I\}\,ds$ denote the cumulative time that configuration $I$ is selected by the policy up to time $t$. Unlike $T_I^\pi(t)$ in~\eqref{eq:I-time}, which tracks the configuration of activities actually receiving service, $T_I^C(t)$ tracks the policy's nominal configuration choices. The resulting cumulative time nominally allocated to activity $v\in V$ is
\[
G_v(t):=\sum_{I\in\mathcal I:v\in I}T_I^C(t)
       =\int_0^t\mathbf 1\{v\in C(s)\}\,ds.
\]

An activity $v\in C(t)$ actually processes a task at time $t$ if and only if its queue is nonempty ($Q_v(t)>0$). Thus, the nominal allocation $G_v(t)$ splits into realized busy time $B_v(t)$ (defined in~\eqref{eq:busy_time}) and unused allocation $E_v(t)$, where
\[
B_v(t) = \int_0^t \mathbf 1\{v\in C(s),\,Q_v(s)>0\}\,ds
\quad\text{and}\quad
E_v(t) := G_v(t)-B_v(t) = \int_0^t\mathbf 1\{v\in C(s),\,Q_v(s)=0\}\,ds.
\]
By construction, $E_v(t)$ is nondecreasing and can increase only when $Q_v(t)=0$, which yields the sample-path complementarity condition $\int_0^t Q_v(s)\,dE_v(s)=0$ for all $t\ge 0$.
Next, we strengthen Lemma~\ref{lem:busy-time-rate} to a uniform activity-level FLLN, which relates realized busy time $B_v(t)$ to task completions $D_v(t)$ over compact time intervals.

\begin{lemma}
\label{lem:s1-completion}
Almost surely, for every $v\in V$ and every finite time horizon $T\ge0$,
\[
\sup_{0\le s\le T}
\left|
\frac{D_v(rs)}{r}
-\frac{B_v(rs)}{rm_v}
\right|
\longrightarrow0
\qquad\text{as }r\to\infty.
\]
\end{lemma}

Proceeding to the second step, we combine Lemma~\ref{lem:s1-completion} with the queue balance $Q_v(t)=N(t)-D_v(t)$ and the renewal FLLN for admissions to characterize the system's fluid limit. For any scaling parameter $r>0$, define the fluid-scaled processes
\begin{equation}
\label{eq:p0-fluid-scaling}
    \bar Q_v^r(t):=\frac{Q_v(rt)}{r},
\qquad \bar T_I^r(t):=\frac{T_I^C(rt)}{r},
\qquad \bar B_v^r(t):=\frac{B_v(rt)}{r},
\qquad \bar E_v^r(t):=\frac{E_v(rt)}{r},
\end{equation}
and let $\vec{\bar Q}^r=(\bar Q_v^r)_{v\in V}$, $\vec{\bar T}^r=(\bar T_I^r)_{I\in\mathcal I}$,
$\vec{\bar B}^r=(\bar B_v^r)_{v\in V}$, and $\vec{\bar E}^r=(\bar E_v^r)_{v\in V}$ denote the
corresponding vector processes. A \emph{fluid limit} is any trajectory to which these fluid-scaled processes converge uniformly on compact time intervals (u.o.c.) along a sequence of scaling parameters tending to infinity.

\begin{lemma}
\label{lem:s1-fluid-characterization}
Almost surely, every sequence $\{r_\ell\}_{\ell\ge 1}$ with $r_\ell\to\infty$ admits a subsequence $\{r'_m\}_{m\ge 1}$ and a limit trajectory $(\vec q,\vec\Gamma,\vec b,\vec e)$ such that
\[
(\vec{\bar Q}^{r'_m},\vec{\bar T}^{r'_m},\vec{\bar B}^{r'_m},\vec{\bar E}^{r'_m})
\longrightarrow (\vec q,\vec\Gamma,\vec b,\vec e)
\qquad\text{u.o.c.\ as } m\to\infty.
\]
Every such fluid limit
$(\vec{q},\vec{\Gamma},\vec{b},\vec{e})$ satisfies $\vec{q}(0)=\vec{b}(0)=\vec{e}(0)=\vec{0}$ and $\vec{\Gamma}(0)=\vec{0}$.
Moreover, each $q_v$ is nonnegative and Lipschitz continuous, and each $\Gamma_I$, $b_v$, and $e_v$ is nondecreasing and $1$-Lipschitz
for all $v\in V$ and $I\in\mathcal I$. For all $t\ge0$,
\begin{align}
q_v(t) &= \lambda t-\frac{b_v(t)}{m_v}, \qquad v\in V, \label{eq:p0-fluid-balance}\\
b_v(t)+e_v(t) &= \sum_{I\in\mathcal I:v\in I}\Gamma_I(t), \qquad v\in V, \label{eq:p0-fluid-allocation}\\
\sum_{I\in\mathcal I}\Gamma_I(t) &= t, \label{eq:p0-fluid-normalization}\\
\int_0^t q_v(s)\,de_v(s) &= 0, \qquad v\in V. \label{eq:p0-fluid-complementarity}
\end{align}
\end{lemma}
Lemma~\ref{lem:s1-fluid-characterization} shows that every fluid limit
$(\vec{q},\vec{\Gamma},\vec{b},\vec{e})$ consists of Lipschitz-continuous trajectories that preserve our
sample-path accounting relations on the fluid scale. Because cumulative busy, unused, and configuration times grow at most at unit rate and fluid admissions arrive at constant rate $\lambda$, all fluid trajectories are Lipschitz continuous and hence differentiable at almost every time $t>0$. The fluid
equations have a direct physical interpretation: (i) Equation~\eqref{eq:p0-fluid-balance} states that the fluid queue length $q_v(t)$ equals cumulative admissions $\lambda t$ minus cumulative completions $b_v(t)/m_v$; (ii) Equation~\eqref{eq:p0-fluid-allocation} decomposes the nominal time allocated to activity $v$ into realized busy time $b_v(t)$ and unused time $e_v(t)$; (iii) Equation~\eqref{eq:p0-fluid-normalization} states that the configuration occupation times sum to elapsed time $t$; and (iv) the complementarity condition~\eqref{eq:p0-fluid-complementarity} ensures that unused time $e_v(t)$ can accumulate only when the fluid queue is empty ($q_v(t)=0$).

\medskip

To translate the MaxWeight configuration rule~\eqref{eq:p0-mw-selection} to the fluid model, we call $t>0$ a \emph{regular time} of a fluid trajectory---here, $(\vec{q},\vec{\Gamma},\vec{b},\vec{e})$---if all of its components are differentiable at $t$, and we denote time derivatives by an overdot. By Lipschitz continuity, almost every $t>0$ is a regular time. For any $\vec{q}\in\mathbb R_+^V$, define the maximum configuration weight $W^*(\vec{q}):=\max_{I\in\mathcal I}W_I(\vec{q})$.
The next lemma shows that at every regular time $t>0$, the queue-weighted sum of fluid completion rates $\dot b_v(t)/m_v$ attains this maximum $W^*(\vec{q}(t))$.
\begin{lemma}\label{lem:s1-maxweight-fluid}
Almost surely, every fluid limit induced by the MaxWeight policy satisfies, at every regular time $t>0$,
\begin{equation}
\sum_{v\in V}\frac{q_v(t)}{m_v}\dot b_v(t)
=
W^*(\vec{q}(t)).
\label{eq:p0-mw-busy-time}
\end{equation}
\end{lemma}

The intuition behind~\eqref{eq:p0-mw-busy-time} is as follows. First, differentiating the allocation equation~\eqref{eq:p0-fluid-allocation} at a regular time $t>0$ gives $\dot b_v(t)+\dot e_v(t)=\sum_{I\in\mathcal I:v\in I}\dot\Gamma_I(t)$. Because the complementarity condition~\eqref{eq:p0-fluid-complementarity} implies $q_v(t)\dot e_v(t)=0$, any unused service allocation carries zero queue weight. Second, under the MaxWeight rule~\eqref{eq:p0-mw-selection}, only configurations that maximize $W_I(\vec{q}(t))$ can receive a positive fluid occupation rate $\dot\Gamma_I(t)>0$. Combining these two facts with $\dot\Gamma_I(t)\ge0$ and $\sum_{I\in\mathcal I}\dot\Gamma_I(t)=1$ yields
\[
\sum_{v\in V}\frac{q_v(t)}{m_v}\dot b_v(t)
=
\sum_{v\in V}\frac{q_v(t)}{m_v}\sum_{I\in\mathcal I:v\in I}\dot\Gamma_I(t)
=
\sum_{I\in\mathcal I}\dot\Gamma_I(t)W_I(\vec{q}(t))
=
W^*(\vec{q}(t)).
\]

\medskip

For the third step of our analysis, we use a Lyapunov argument to establish a fluid-stability criterion for any trajectory pair $(\vec{q},\vec{b})$ satisfying the fluid queue balance~\eqref{eq:p0-fluid-balance} and the fluid MaxWeight identity~\eqref{eq:p0-mw-busy-time}. We state the criterion in this general form so that it also applies directly to the nonpreemptive regime in Section~\ref{sec:scenario2}.

\begin{lemma}
\label{lem:s1-fluid-stability}
Let $\vec{q}=(q_v)_{v\in V}$ and $\vec{b}=(b_v)_{v\in V}$ be Lipschitz-continuous trajectories such that each $q_v$ is nonnegative, each $b_v$ is nondecreasing, and $\vec{q}(0)=\vec{0}$. Suppose that for all $t\ge0$,
\[
q_v(t)=\lambda t-\frac{b_v(t)}{m_v}, \qquad v\in V,
\]
and that for almost every $t>0$ at which $(\vec{q},\vec{b})$ is differentiable and $\vec{q}(t)\ne\vec{0}$,
\[
\sum_{v\in V}\frac{q_v(t)}{m_v}\dot b_v(t) = W^*(\vec{q}(t)).
\]
If $0\le\lambda\le\mu(\mathcal P^D)$, then $\vec{q}(t)\equiv\vec{0}$.
\end{lemma}

To see why Lemma~\ref{lem:s1-fluid-stability} holds, consider the quadratic Lyapunov function $L(\vec{q}):=\frac12\sum_{v\in V}q_v^2$. Differentiating $L(\vec{q}(t))$ at any such time $t>0$ with $\vec{q}(t)\ne\vec{0}$ and substituting $\dot q_v(t) = \lambda - \dot b_v(t)/m_v$~gives
\[
\frac{d}{dt}L(\vec{q}(t))
= \sum_{v\in V}q_v(t)\left(\lambda - \frac{\dot b_v(t)}{m_v}\right)
= \lambda\sum_{v\in V}q_v(t) - W^*(\vec{q}(t)),
\]
where the second equality uses~\eqref{eq:p0-mw-busy-time}. Thus, admissions increase $L(\vec{q}(t))$ at rate $\lambda\sum_{v\in V}q_v(t)$, while service decreases it at rate $W^*(\vec{q}(t))$. Because an optimal solution $\vec x^*\in\Delta_{\mathcal I}$ to the deterministic capacity program~\eqref{Primal-LP} delivers a completion rate of $s_v(\vec x^*)\ge\mu(\mathcal P^D)$ to every activity, the maximum weight $W^*(\vec{q})$ is at least the average weight under $\vec x^*$:
\[
W^*(\vec{q})
\ge \sum_{I\in\mathcal I}x_I^*W_I(\vec{q})
= \sum_{v\in V}q_v s_v(\vec x^*)
\ge \mu(\mathcal P^D)\sum_{v\in V}q_v.
\]
Whenever $\lambda \le \mu(\mathcal P^D)$ and $\vec{q}(t)\ne\vec{0}$, service reduces $L(\vec{q}(t))$ at least as fast as admissions increase it, yielding $\frac{d}{dt}L(\vec{q}(t)) \le -(\mu(\mathcal P^D)-\lambda)\sum_{v\in V}q_v(t) \le 0$. Because $L(\vec{q}(t))$ starts at $L(\vec{q}(0))=0$ and cannot increase, $\vec{q}(t)\equiv\vec{0}$.

\medskip

For the fourth step, the following lemma translates fluid stability ($\vec{q}(t)\equiv\vec{0}$) into pathwise stability of the stochastic queues.
\begin{lemma}
\label{prop:fluid-weak-to-rate}
Consider an admissible policy under which, almost surely, every sequence $\{r_\ell\}_{\ell\ge 1}$ with $r_\ell\to\infty$ admits a subsequence $\{r'_m\}_{m\ge 1}$ along which $\vec{\bar Q}^{r'_m}$ converges u.o.c.\ to the zero trajectory $\vec{q}(t)\equiv \vec{0}$ as $m\to\infty$. Then, almost surely,
\[
\frac{Q_v(t)}{t}\longrightarrow 0
\qquad\text{as }t\to\infty,\qquad v\in V.
\]
\end{lemma}

\noindent The intuition is as follows: if $Q_v(t)/t$ failed to converge to zero for some $v\in V$, there would exist a constant $\delta>0$ and a sequence of times $t_\ell\to\infty$ such that $Q_v(t_\ell)/t_\ell\ge\delta$. Setting $r_\ell=t_\ell$ maps each $t_\ell$ to unit fluid time ($\bar Q_v^{r_\ell}(1)=Q_v(t_\ell)/t_\ell\ge\delta$), so passing to a convergent subsequence would yield a fluid limit with $q_v(1)\ge\delta>0$, contradicting $\vec{q}(t)\equiv\vec{0}$.

Combining all four steps (Lemmas~\ref{lem:s1-completion}--\ref{prop:fluid-weak-to-rate}) establishes pathwise stability under the MaxWeight policy for every admission rate $\lambda\le\mu(\mathcal P^D)$. By Proposition~\ref{prop:activity-characterization}, the policy therefore achieves every throughput rate up to $\mu(\mathcal P^D)$; together with the upper bound in Theorem~\ref{thm:common-upper-bound}, this yields the capacity characterization for the benchmark process $\mathcal P_0^S$.

\begin{theorem}
\label{thm:s1-achievability}
For the benchmark process $\mathcal P_0^S$, under controlled renewal admissions at any rate $0\le\lambda \le\mu(\mathcal P^D)$, the MaxWeight policy makes the system pathwise stable:
\[
\frac{Q_v(t)}{t}\longrightarrow 0
\qquad\text{a.s.\ as }t\to\infty,\qquad v\in V,
\]
and thus achieves the throughput rate $\lambda$. Consequently, $\mu(\mathcal P_0^S)=\mu(\mathcal P^D)$.
\end{theorem}

\section{Nonpreemptive Service and Precedence Constraints}
\label{sec:nonpreemptive-precedence}

The benchmark process $\mathcal P_0^S$ in Section~\ref{sec:scenario1} relies on two operational simplifications: ongoing tasks can be preempted to switch configurations instantaneously, and all tasks of an admitted job are immediately eligible for service. We now extend our capacity characterization to nonpreemptive service ($\mathcal Z=1$) and general precedence constraints. To see how these constraints complicate scheduling, consider a direct (\emph{naive}) extension of the MaxWeight policy. First, because service is nonpreemptive, any task already in service at a decision epoch must continue running until completion. Second, because of precedence constraints, a job's activity-$v$ task enters the queue of eligible tasks at activity~$v$ only after all of its predecessors have completed. At each admission or completion epoch, the policy therefore selects a feasible configuration $I\in\mathcal I$ that retains all currently active tasks and maximizes the queue-weighted completion rate based on each activity's eligible task count. As the following example illustrates, this naive MaxWeight extension can become trapped in a staggered resource-locking cycle, yielding zero throughput even at a strictly subcritical admission rate $\lambda<\mu(\mathcal P^D)$.

\begin{example}[Failure of Naive MaxWeight]
\label{ex:npp-counterexample}
Consider a process with four activities $\{A,B,C,D\}$ and three resources
$\{w_1,w_2,w_3\}$. Activities $A$, $B$, and $C$ use distinct single
resources, whereas activity $D$ requires all three resources simultaneously:
\[
W_A=\{w_1\}, \qquad
W_B=\{w_2\}, \qquad
W_C=\{w_3\}, \qquad
W_D=\{w_1,w_2,w_3\}.
\]
Each job follows the precedence chain
$A\rightarrow B\rightarrow C\rightarrow D$, with deterministic
nonpreemptive processing times $m_A=m_B=m_C=4$ and $m_D=1/2$.
Thus, $A$, $B$, and $C$ can run in parallel across different jobs, while $D$
can start only when $w_1,w_2,w_3$ are all idle. Solving the deterministic
program~\eqref{Primal-LP} yields $\mu(\mathcal P^D)=2/9$.

Suppose one job is admitted every $5$ time
units starting at $t=0$, so that $\lambda=1/5<\mu(\mathcal P^D)$. Under the naive MaxWeight
extension, each job starts $A$ upon admission and advances immediately to $B$
and then $C$ as soon
as its preceding task finishes. Specifically, Job~$1$ (admitted at $t=0$) processes $A$ on
$[0,4)$, $B$ on $[4,8)$, and $C$ on $[8,12)$, becoming eligible for $D$ at
$t=12$. Meanwhile, Job~$2$ (admitted at $t=5$) processes $A$ on $[5,9)$ and $B$
on $[9,13)$, and Job~$3$ (admitted at $t=10$) processes $A$ on $[10,14)$. As
Figure~\ref{fig:example1}(a) illustrates, this $5$-unit admission spacing causes
the $4$-unit tasks at $A$, $B$, and $C$ to overlap in a staggered pattern so
that at least one resource remains busy at every decision epoch $t\ge 5$. Consequently, activity $D$ can never
acquire all three resources simultaneously, even as its queue of eligible tasks
grows without bound, resulting in zero job completions ($D(t)=D_D(t)\equiv0$
and $Q_D(t)/t\to 1/5$).

\begin{figure}[!htbp]
    \centering
    \includegraphics[width=\textwidth]{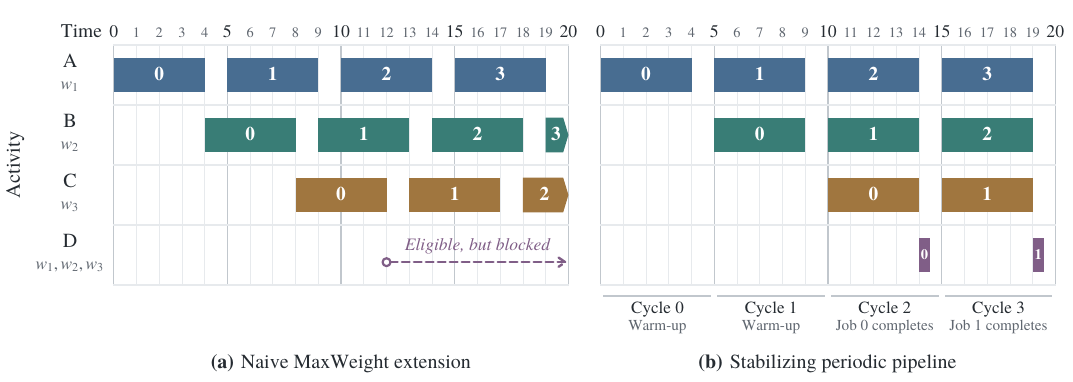}
    \caption{Schedules for Example~\ref{ex:npp-counterexample} at admission rate $\lambda=1/5$.}
    \label{fig:example1}
\end{figure}

This throughput loss is entirely policy-induced. Figure~\ref{fig:example1}(b) shows a coordinated periodic schedule that avoids resource locking: after two warm-up cycles that align task starts, each $5$-unit cycle runs $A$, $B$, and $C$ in parallel across three consecutive jobs for $4$ time units, then executes $D$ on the simultaneously freed resources for $1/2$ time unit, and idles for the remaining $1/2$ time unit. Consequently, one job departs every $5$ time units, achieving the target throughput rate $\lambda=1/5$.
\end{example}

The coordinated schedule in Example~\ref{ex:npp-counterexample} sustains the admission rate $\lambda=1/5$ by deliberately delaying newly eligible upstream tasks so that all three resources become available simultaneously for activity~$D$. More generally, achieving the deterministic capacity $\mu(\mathcal P^D)$ in a stochastic process under
nonpreemptive service and precedence constraints requires overcoming two
operational obstacles:
\begin{enumerate}
\item[\textnormal{(i)}] \emph{Nonpreemptive resource locking:} ongoing tasks
finish at staggered times, preventing collaborative activities that require
multiple resources simultaneously from entering service; and
\item[\textnormal{(ii)}] \emph{Precedence-constrained task eligibility:}
because tasks become executable only after their predecessors complete, the
policy must track which tasks are currently eligible and coordinate how jobs
progress across the precedence DAG.
\end{enumerate}
We address these two obstacles sequentially: Section~\ref{sec:scenario2}
introduces a review-and-drain mechanism to eliminate resource locking under
nonpreemptive service, and Section~\ref{sec:scenario3} combines this mechanism
with sequential activity routing and pressure-based control to handle general
precedence constraints, followed by a numerical study in Section~\ref{sec:numerical} that illustrates the policy's real-time coordination and finite-horizon performance.

\subsection{Nonpreemptive Service without Precedence Constraints}
\label{sec:scenario2}

We first consider the process $\mathcal P_1^S$, which has
nonpreemptive service ($\mathcal Z=1$) and no precedence constraints
($A=\emptyset$). Let $\Pi_1$ denote the class of admissible
policies for $\mathcal P_1^S$, with capacity $\mu(\mathcal P_1^S):=\sup_{\pi\in\Pi_1}r^\pi$.
For any target rate $0\le\lambda\le\mu(\mathcal P^D)$, we retain the controlled
renewal admission scheme $N(t)$ in~\eqref{eq:controlled-admission}.
Because there are no precedence constraints, all tasks of an admitted job are
immediately eligible for service, and the activity queues remain
$Q_v(t)=N(t)-D_v(t)$ as in~\eqref{eq:unfinished-activity-Q}.

\paragraph{Review-and-Drain MaxWeight Policy.}
To prevent staggered resource locking under nonpreemptive service, we construct
a policy $\pi_1\in\Pi_1$ that operates in review frames $[t_k,t_{k+1})$ for
$k=0,1,\ldots$, starting at $t_0=0$. Each review epoch $t_k$ occurs only when all resources are simultaneously idle, ensuring that any configuration in $\mathcal I$ can be started without conflict. At each review epoch $t_k$, the policy observes the current queue lengths $\vec{Q}(t_k)$ and selects a MaxWeight configuration $I_k\in\argmax_{I\in\mathcal I}W_I(\vec{Q}(t_k))$,
breaking ties according to a fixed ordering of $\mathcal I$. Given prespecified frame parameters $T_0>0$ and $\alpha\in(0,1)$, the policy then commits to configuration $I_k$ for a nominal duration $h_k:=T_0+L_k^\alpha$, where $L_k:=\sum_{v\in V}Q_v(t_k)$ is the total backlog at $t_k$. Letting $\tau_k:=t_k+h_k$ denote the
nominal cutoff time, each frame $[t_k,t_{k+1})$ proceeds in two phases:
\begin{enumerate}
\item \emph{Nominal execution interval $[t_k,\tau_k)$:}
The policy holds configuration $I_k$ fixed and initiates service only at activities in $I_k$. Whenever an activity $v\in I_k$ is idle at time $t\in[t_k,\tau_k)$ with $Q_v(t)>0$, the policy immediately starts the next waiting activity-$v$ task in FCFS order. Each task started during $[t_k,\tau_k)$ runs nonpreemptively to completion, even if it extends past $\tau_k$.
\item \emph{Residual-drain period $[\tau_k,t_{k+1})$:}
At the cutoff time $\tau_k$, the policy suspends new task starts and allows any tasks still in service to finish. The next review epoch is the first time at or after $\tau_k$ when all resources are idle: $t_{k+1}:=\inf\{t\ge\tau_k:\text{all resources are idle at }t\}$.
\end{enumerate}

Because all resources are free at
every review epoch $t_{k+1}$, the new configuration $I_{k+1}$ can always be
implemented immediately without resource blocking. Any fixed choice of
$T_0>0$ and $\alpha\in(0,1)$ suffices to achieve full
capacity. Specifically, $T_0>0$ guarantees a positive minimum frame length even when the system is empty ($L_k=0$), preventing degenerate zero-length frames. Meanwhile, $\alpha\in(0,1)$ balances two competing requirements as the backlog $L_k$ grows: $\alpha>0$ ensures $h_k\to\infty$ so that the fraction of time lost to residual draining vanishes, whereas $\alpha<1$ ensures $h_k/L_k\to 0$ so that each frame remains short relative to the backlog and configurations are updated before queue weights become stale.

\paragraph{Fluid-Limit Stability Analysis.}
To prove that $\pi_1$ achieves pathwise stability, we examine the fluid-scaled queue-length and busy-time processes $(\vec{\bar Q}^r,\vec{\bar B}^r)$ of $\mathcal P_1^S$ defined in~\eqref{eq:p0-fluid-scaling}. We show (Lemma~\ref{lem:s2-fluid-characterization} in Appendix~\ref{app:scenario2-proof}) that, almost surely,  every scaling sequence tending to infinity admits a u.o.c.\ convergent subsequence. Every resulting fluid limit $(\vec{q},\vec{b})$ is Lipschitz continuous and obeys the same fluid queue balance~\eqref{eq:p0-fluid-balance} as in the preemptive benchmark, $q_v(t)=\lambda t-b_v(t)/m_v$ ($v\in V$, $t\ge 0$), with $\vec{q}(0)=\vec{0}$, each $q_v$ nonnegative, and each $b_v$ nondecreasing.
To invoke the Lyapunov stability criterion of Lemma~\ref{lem:s1-fluid-stability}, it remains to show that $(\vec{q},\vec{b})$ also satisfies the fluid MaxWeight identity~\eqref{eq:p0-mw-busy-time} at every regular time $t>0$ with $\vec{q}(t)\ne\vec{0}$.

Fix any fluid limit $(\vec{q},\vec{b})$ obtained along a scaling sequence $\{r_\ell\}_{\ell\ge 1}$ with $r_\ell\to\infty$, and consider a regular time $t>0$ with $\vec{q}(t)\ne\vec{0}$. To evaluate $\sum_{v\in V}\frac{q_v(t)}{m_v}\dot b_v(t)$ in~\eqref{eq:p0-mw-busy-time}, we fix a small $\delta\in(0,t)$ and examine how queue-weighted busy time accumulates over the fluid-time neighborhood $[t-\delta,t+\delta]$, which corresponds to the unscaled time window $J_\ell:=[r_\ell(t-\delta),\,r_\ell(t+\delta)]$ of length $2\delta r_\ell$. Under policy $\pi_1$, time is partitioned into review frames $[t_k,t_{k+1})$, each consisting of a nominal execution interval $[t_k,\tau_k)$ on which the MaxWeight configuration $I_k$ is held fixed, followed by a residual-drain period $[\tau_k,t_{k+1})$ of duration $\Delta_k:=t_{k+1}-\tau_k$. Within the window $J_\ell$, any time not covered by a complete nominal interval $[t_k,\tau_k)\subset J_\ell$ arises from two sources:
\begin{enumerate}
\item[\textnormal{(i)}] the residual-drain periods $[\tau_k,t_{k+1})$ of frames starting in $J_\ell$ (i.e., $t_k\in J_\ell$); and
\item[\textnormal{(ii)}] the at most two \emph{boundary frames} $[t_k,t_{k+1})$ containing the endpoints $r_\ell(t-\delta)$ and $r_\ell(t+\delta)$ of $J_\ell$, which may lie only partially within $J_\ell$.\end{enumerate}

The next lemma shows that when $\vec{q}(t)\ne\vec{0}$ and $\delta>0$ is sufficiently small, both contributions are $o(r_\ell)$ almost surely, so complete nominal intervals account for nearly the entire length $2\delta r_\ell$ of $J_\ell$.

\begin{lemma}
\label{lem:s2-residual-control}
Almost surely, for every fluid limit $(\vec{q},\vec{b})$ of $\pi_1$ obtained along a scaling sequence $\{r_\ell\}_{\ell\ge 1}$ with $r_\ell\to\infty$ and every $t>0$ with $\vec{q}(t)\ne\vec{0}$, there exists $\delta_0\in(0,t/2)$ such that for any fixed $\delta\in(0,\delta_0)$ and $J_\ell=[r_\ell(t-\delta),\,r_\ell(t+\delta)]$, the following hold as $\ell\to\infty$:
\begin{enumerate}
\item[\textnormal{(i)}] $\sum_{k:\,t_k\in J_\ell}\Delta_k=o(r_\ell)$; and
\item[\textnormal{(ii)}] each review frame $[t_k,t_{k+1})$ containing an endpoint of $J_\ell$ (i.e., $r_\ell(t-\delta)$ or $r_\ell(t+\delta)$) has total length $t_{k+1}-t_k=o(r_\ell)$.
\end{enumerate}
Consequently, the complete nominal intervals $[t_k,\tau_k)$ contained in $J_\ell$ have combined length $2\delta r_\ell-o(r_\ell)$.
\end{lemma}

The intuition behind Lemma~\ref{lem:s2-residual-control} is as follows. For part~\textnormal{(i)}, when $\vec{q}(t)\ne\vec{0}$ and $\delta>0$ is sufficiently small, every frame starting in $J_\ell$ sees a large backlog ($L_k=\Theta(r_\ell)$) and therefore has a long nominal execution phase ($h_k=\Theta(r_\ell^\alpha)$). Consequently, only $\mathcal O(r_\ell^{1-\alpha})=o(r_\ell)$ frames start in the window $J_\ell$ of length $2\delta r_\ell$. Because each drain period waits for at most one ongoing task per activity to finish, their combined drain time is bounded by the sum of $o(r_\ell)$ service times selected from among the first $\mathcal O(r_\ell)$ tasks of each activity. Even though these cutoff tasks are endogenously selected by past scheduling decisions, a uniform sample-selection estimate (Lemma~\ref{lem:s2-selection} in Appendix~\ref{app:scenario2-proof}) ensures that this sum is $o(r_\ell)$ almost surely under finite service means ($m_v<\infty$). For part~\textnormal{(ii)}, each boundary frame starts by time $r_\ell(t+\delta)=\mathcal O(r_\ell)$, by which time $\mathcal O(r_\ell)$ jobs have been admitted. Its initial backlog is therefore $L_k=\mathcal O(r_\ell)$, giving a nominal phase of length $h_k=\mathcal O(r_\ell^\alpha)=o(r_\ell)$ and cutoff time $\tau_k=t_k+h_k=\mathcal O(r_\ell)$. Thus, at most $\mathcal O(r_\ell)$ tasks can start at any activity by time~$\tau_k$, bounding the single drain period $\Delta_k$ by the largest service time among $\mathcal O(r_\ell)$ tasks across activities; this maximum is also $o(r_\ell)$ almost surely, so each boundary frame has total length $h_k+\Delta_k=o(r_\ell)$.

Using Lemma~\ref{lem:s2-residual-control}, we now derive the fluid MaxWeight identity~\eqref{eq:p0-mw-busy-time}. Because complete nominal intervals cover nearly all of $J_\ell$, the weighted busy time accumulated over this window is governed by the configurations selected during those intervals.
By continuity of $\vec{q}$ and uniform convergence $\vec{\bar Q}^{r_\ell}\to\vec{q}$, for sufficiently small $\delta>0$ and large $\ell$, $\vec{\bar Q}^{r_\ell}(s)$ remains uniformly close to $\vec{q}(t)$ for all $s\in[t-\delta,t+\delta]$. For every complete nominal interval $[t_k,\tau_k)\subset J_\ell$, the policy therefore selects a configuration $I_k$ maximizing $W_I(\vec{q}(t))$ at $t_k$; throughout $[t_k,\tau_k)$, every selected activity $v\in I_k$ with $q_v(t)>0$ stays nonempty and continuously busy ($B_v(\tau_k)-B_v(t_k)=h_k$) while unselected activities remain idle and activities with $q_v(t)=0$ carry zero weight, giving
\begin{align}\label{eq:per-frame-identity}
\sum_{v\in V}\frac{q_v(t)}{m_v}
\bigl[B_v(\tau_k)-B_v(t_k)\bigr]
=
h_k W_{I_k}(\vec{q}(t))
=
h_k W^*(\vec{q}(t)).
\end{align}

By Lemma~\ref{lem:s2-residual-control}, the complete nominal intervals $[t_k,\tau_k)\subset J_\ell$ have combined length $2\delta r_\ell-o(r_\ell)$, while the remaining $o(r_\ell)$ time in $J_\ell$ contributes at most $o(r_\ell)$ busy time to each activity. Summing the per-frame identity \eqref{eq:per-frame-identity} over all $[t_k,\tau_k)\subset J_\ell$ therefore yields
\[
\sum_{v\in V}\frac{q_v(t)}{m_v}
\Bigl[B_v\bigl(r_\ell(t+\delta)\bigr)-B_v\bigl(r_\ell(t-\delta)\bigr)\Bigr]
=
2\delta r_\ell W^*(\vec{q}(t))+o(r_\ell).
\]
Dividing both sides by $2\delta r_\ell$ and letting $\ell\to\infty$ gives
\[
\sum_{v\in V}\frac{q_v(t)}{m_v}\frac{b_v(t+\delta)-b_v(t-\delta)}{2\delta}=W^*(\vec{q}(t)),
\]
and taking $\delta\downarrow 0$ recovers the fluid MaxWeight identity below.
\begin{lemma}
\label{lem:s2-mw-identity}
Almost surely, every fluid limit $(\vec{q},\vec{b})$ induced by policy~$\pi_1$ satisfies
\[
\sum_{v\in V}\frac{q_v(t)}{m_v}\dot b_v(t)
=
W^*(\vec{q}(t))
\]
at every regular time $t>0$ with $\vec{q}(t)\ne\vec{0}$.
\end{lemma}

Given the fluid queue balance~\eqref{eq:p0-fluid-balance} and the fluid MaxWeight identity of Lemma~\ref{lem:s2-mw-identity}, the Lyapunov criterion of Lemma~\ref{lem:s1-fluid-stability} implies that, almost surely, every fluid limit satisfies $\vec{q}(t)\equiv\vec{0}$ whenever $0\le\lambda\le\mu(\mathcal P^D)$. Lemma~\ref{prop:fluid-weak-to-rate} then yields pathwise stability ($Q_v(t)/t\to 0$ almost surely for all $v\in V$). By Proposition~\ref{prop:activity-characterization}, policy~$\pi_1$ therefore achieves every throughput rate up to $\mu(\mathcal P^D)$; together with the upper bound in Theorem~\ref{thm:common-upper-bound}, this yields the capacity characterization for $\mathcal P_1^S$.
\begin{theorem}
\label{thm:s2-achievability}
Consider the process $\mathcal P_1^S$ under controlled renewal admissions at any rate $0\le\lambda\le\mu(\mathcal P^D)$. For any frame parameters $T_0>0$ and $\alpha\in(0,1)$, policy~$\pi_1$ ensures pathwise stability, i.e.,
\[
\frac{Q_v(t)}{t}\longrightarrow 0
\qquad\text{a.s.\ as }t\to\infty,\qquad v\in V,
\]
and therefore achieves throughput rate $\lambda$. Consequently, $\mu(\mathcal P_1^S)=\mu(\mathcal P^D)$.
\end{theorem}
\subsection{Nonpreemptive Service with Precedence Constraints}
\label{sec:scenario3}

We now consider the general process $\mathcal P_2^S$, which combines nonpreemptive service ($\mathcal Z=1$) with general precedence constraints represented by a DAG $G=(V,A)$. Letting $\Pi_2$ denote its class of admissible policies, the capacity of $\mathcal P_2^S$ is $\mu(\mathcal P_2^S):=\sup_{\pi\in\Pi_2}r^\pi$. For any target rate $0\le\lambda\le\mu(\mathcal P^D)$, we retain the controlled renewal admission process $N(t)$ in~\eqref{eq:controlled-admission}.

Although the review-and-drain mechanism of Section~\ref{sec:scenario2} eliminates resource locking, general precedence constraints complicate both how eligible tasks are tracked and how jobs progress across activities. When $A=\emptyset$, every unfinished task is immediately eligible, so $Q_v(t)=N(t)-D_v(t)$ directly counts ready work at activity~$v$, and completing a task at one activity does not affect eligibility at any other. Under a general DAG $G=(V,A)$, however, a job's downstream task becomes eligible only after that job finishes all of its upstream predecessors. Thus, aggregate counts $Q_v(t)$ no longer suffice to track eligibility (which depends on each job's set of completed activities), and task completions do not simply advance jobs from one queue to the next.

To ensure that each completion advances a job directly from one stage to the next without tracking per-job completion sets, we convert the partial order of $G=(V,A)$ into a single linear sequence. Because $G$ is a finite DAG, we can index its activities (relabeling $V$ if necessary) in a \emph{topological ordering} $(v_1,\ldots,v_n)$ such that every directed edge $(v_i,v_j)\in A$ satisfies $i<j$. Fixing any such ordering, we apply \emph{sequential activity routing}: upon admission, each job is routed first to $v_1$, and for each $j=1,\ldots,n-1$, it advances to $v_{j+1}$ immediately upon completing $v_j$. Because every predecessor of $v_{j+1}$ in $G$ lies in $\{v_1,\ldots,v_j\}$, all of them are completed before the job reaches $v_{j+1}$, so any schedule under this routing rule automatically respects the precedence constraints in $G$. Moreover, while each individual job progresses one activity at a time along the chain $v_1\rightarrow v_2\rightarrow\cdots\rightarrow v_n$, resource-compatible tasks from different jobs can still run in parallel, which, as we show below, suffices to achieve the full capacity $\mu(\mathcal P^D)$.

Under sequential activity routing, each incomplete job resides at a single executable stage, namely, its first unfinished activity in the topological ordering $(v_1,\ldots,v_n)$. At any time $t\ge 0$, we can therefore track the system backlog through $n$ tandem \emph{executable queues} $\vec{U}(t)=(U_1(t),\ldots,U_n(t))$, where each $U_j(t)$ counts the admitted jobs waiting for or receiving service at activity~$v_j$ (having completed earlier activities $v_1,\ldots,v_{j-1}$). Because admitted jobs enter~$U_1$, advance from $U_j$ to $U_{j+1}$ upon completing $v_j$ ($j<n$), and depart upon completing $v_n$, these queues satisfy the tandem conservation equations
\begin{align}
U_1(t)
&=N(t)-D_{v_1}(t),
\label{eq:s3-chain-0}\\
U_j(t)
&=D_{v_{j-1}}(t)-D_{v_j}(t),
\qquad j=2,\ldots,n.
\label{eq:s3-chain-i}
\end{align}
Summing~\eqref{eq:s3-chain-0}--\eqref{eq:s3-chain-i} across stages $1$ through $j$ expresses the unfinished task count $Q_{v_j}(t)$ as a prefix sum of the executable queues,
\begin{equation}
Q_{v_j}(t)
=N(t)-D_{v_j}(t)
=\sum_{i=1}^{j}U_i(t),
\qquad j=1,\ldots,n,
\label{eq:s3-prefix-relation}
\end{equation}
reflecting that an admitted job has not yet completed $v_j$ by time~$t$ if and only if it resides in one of stages $1,\ldots,j$. By~\eqref{eq:s3-prefix-relation}, stabilizing the executable queues $\vec{U}(t)$ directly ensures pathwise stability of the unfinished task counts $\vec{Q}(t)$ in Proposition~\ref{prop:activity-characterization}.

\paragraph{MaxWeight Policy with Sequential Activity Routing.}
In the tandem network formed by queues $U_1,\ldots,U_n$, completing a task at activity~$v_j$ decreases $U_j$ by one and, for $j<n$, increases $U_{j+1}$ by one. Following the maximum-pressure extension of MaxWeight for multi-stage networks \citep{tassiulas1990stability,dai2005maximum}, we weight each activity~$v_j$ by its \emph{differential pressure}. Specifically, for any queue-length vector $\vec{u}=(u_1,\ldots,u_n)\in\mathbb R_+^n$ (with $u_{n+1}:=0$, and correspondingly $U_{n+1}(t)\equiv 0$), define $p_j(\vec{u}):=(u_j-u_{j+1})^+$ for $j=1,\ldots,n$.
Our policy $\pi_2\in\Pi_2$, summarized in Algorithm~\ref{alg:pi2}, combines sequential activity routing and differential-pressure weights with the review-and-drain mechanism of Section~\ref{sec:scenario2}. At each all-idle review epoch $t_k$, the policy selects a configuration $J_k\in\mathcal I$ maximizing the pressure-weighted completion rate (breaking ties according to a fixed ordering of $\mathcal I$) and prunes all zero-pressure activities to form the active configuration~$I_k$:
\[
J_k\in
\argmax_{I\in\mathcal I}
\sum_{j:\,v_j\in I}\frac{p_j(\vec{U}(t_k))}{m_{v_j}}
\qquad\text{and}\qquad
I_k:=\{v_j\in J_k:p_j(\vec{U}(t_k))>0\}.
\]

Pruning zero-pressure activities preserves both the objective value and resource feasibility while ensuring that every selected activity $v_j\in I_k$ satisfies $U_j(t_k)>U_{j+1}(t_k)\ge 0$, so it has ready work and avoids pushing jobs into a more congested downstream stage. With frame parameters $T_0>0$ and $\alpha\in(0,1)$, the policy sets $h_k:=T_0+L_k^\alpha$ and $\tau_k:=t_k+h_k$, where $L_k:=\sum_{j=1}^n U_j(t_k)$ is the number of incomplete jobs at $t_k$. As under $\pi_1$, it then holds $I_k$ fixed on $[t_k,\tau_k)$ (serving nonempty queues $U_j$ for $v_j\in I_k$ in FCFS order) and suspends new starts at $\tau_k$ until all resources are idle at the next review epoch $t_{k+1}$.

\begingroup
\makeatletter
\let\saved@algorithm@style\fs@ruled
\def\fs@ruled{%
  \saved@algorithm@style
  \let\saved@algorithm@pre\@fs@pre
  \let\saved@algorithm@mid\@fs@mid
  \let\saved@algorithm@post\@fs@post
  \def\@fs@pre{{\color{black}\saved@algorithm@pre}}%
  \def\@fs@mid{{\color{black}\saved@algorithm@mid}}%
  \def\@fs@post{{\color{black}\saved@algorithm@post}}%
}
\makeatother
\begin{algorithm}[htbp]
\caption{Review-and-Drain MaxWeight Policy with Sequential Activity Routing ($\pi_2$)}
\label{alg:pi2}
\begin{algorithmic}[1]
\STATE \textbf{Input:} Target throughput rate $\lambda \in [0,\mu(\mathcal P^D)]$, topological ordering $(v_1,\ldots,v_n)$ of $G=(V,A)$, and frame parameters $T_0>0$, $\alpha\in(0,1)$.
\STATE \textbf{Initialization:} Set review epoch $t_0 \leftarrow 0$ and executable queues $U_j(0) \leftarrow 0$ for $j=1,\ldots,n$ (with $U_{n+1}(t)\equiv 0$).
\STATE \textbf{Admission and Sequential Activity Routing:} Admit jobs according to the renewal process $N^\lambda(t)$ in~\eqref{eq:controlled-admission}, routing each newly admitted job into queue $U_1$ for service at $v_1$. Whenever a job completes activity $v_j$ ($j<n$), route it to $v_{j+1}$ by moving it from $U_j$ to $U_{j+1}$; whenever a job completes $v_n$, it departs the system.
\FOR{each review frame $k = 0, 1, 2, \ldots$ at all-idle review epoch $t_k$}
    \STATE \textbf{Select active configuration:} Compute $p_j(\vec{U}(t_k)) = (U_j(t_k)-U_{j+1}(t_k))^+$ for $j=1,\ldots,n$, select
    \[
    J_k \in \argmax_{I\in\mathcal I}\sum_{j:v_j\in I}\frac{p_j(\vec{U}(t_k))}{m_{v_j}},
    \qquad\text{and set}\qquad
    I_k \leftarrow \{v_j\in J_k : p_j(\vec{U}(t_k))>0\}.
    \]
    \vspace{-0.4em}
\STATE \textbf{Set nominal duration:} Compute $L_k \leftarrow \sum_{j=1}^n U_j(t_k)$, $h_k \leftarrow T_0 + L_k^\alpha$, and $\tau_k \leftarrow t_k + h_k$.
    \STATE \textbf{Nominal execution on $[t_k,\tau_k)$:} Hold $I_k$ fixed; whenever an activity $v_j\in I_k$ is idle and $U_j(t)>0$, immediately start the next waiting task in queue $U_j$ in FCFS order and run it nonpreemptively to completion.
    \STATE \textbf{Residual drain on $[\tau_k,t_{k+1})$:} At time $\tau_k$, stop starting new tasks and wait until all ongoing tasks complete; set $t_{k+1} \leftarrow \inf\{t\ge\tau_k : \text{all resources are idle at } t\}$.
\ENDFOR
\end{algorithmic}
\end{algorithm}
\endgroup

\paragraph{Fluid-Limit Stability Analysis.}
To establish pathwise stability under policy~$\pi_2$, fix $0\le\lambda\le\mu(\mathcal P^D)$. For any scaling parameter $r>0$, define the fluid-scaled processes $\bar U_j^r(t):=U_j(rt)/r$ and $\bar B_{v_j}^r(t):=B_{v_j}(rt)/r$ as in~\eqref{eq:p0-fluid-scaling}, and collect them into the vector processes $\vec{\bar U}^r:=(\bar U_j^r)_{j=1}^n$ and $\vec{\bar B}^r:=(\bar B_{v_j}^r)_{j=1}^n$. The next lemma characterizes the resulting fluid limits of $(\vec{\bar U}^r,\vec{\bar B}^r)$.

\begin{lemma}
\label{lem:s3-fluid-characterization}
Almost surely, every sequence $\{r_\ell\}_{\ell\ge 1}$ with $r_\ell\to\infty$ admits a subsequence
$\{r'_m\}_{m\ge 1}$ and a limit trajectory $(\vec{u},\vec{b})$ such that
\[
(\vec{\bar U}^{r'_m},\vec{\bar B}^{r'_m})\longrightarrow (\vec{u},\vec{b})
\qquad\text{u.o.c.\ as }m\to\infty.
\]
Every such fluid limit $(\vec{u},\vec{b})$ satisfies $\vec{u}(0)=\vec{b}(0)=\vec{0}$. Each $u_j$ is nonnegative and
Lipschitz continuous, and each $b_{v_j}$ is nondecreasing and $1$-Lipschitz. Moreover,
for every $t\ge0$, the fluid executable queues satisfy
\begin{align}
u_1(t)
&=\lambda t-\frac{b_{v_1}(t)}{m_{v_1}},
\label{eq:s3-fluid-0}\\
u_j(t)
&=\frac{b_{v_{j-1}}(t)}{m_{v_{j-1}}}
-\frac{b_{v_j}(t)}{m_{v_j}},
\qquad j=2,\ldots,n.
\label{eq:s3-fluid-i}
\end{align}
\end{lemma}

Lemma~\ref{lem:s3-fluid-characterization} follows directly from the Arzel\`a--Ascoli theorem together with the admission and service FLLNs applied to the tandem conservation equations~\eqref{eq:s3-chain-0}--\eqref{eq:s3-chain-i}. To state the fluid pressure identities below, we define the maximum pressure-weighted completion rate for any $\vec{u}\in\mathbb R_+^n$ by $$W^{\mathrm P}(\vec{u}):=\max_{I\in\mathcal I}\sum_{j:\,v_j\in I}\frac{p_j(\vec{u})}{m_{v_j}}.$$

\begin{lemma}
\label{prop:s3-fluid-pressure-identities}
Almost surely, every fluid limit $(\vec{u},\vec{b})$ induced by policy~$\pi_2$ satisfies
\begin{align}
\sum_{j=1}^n\frac{p_j(\vec{u}(t))}{m_{v_j}}\dot b_{v_j}(t)
&= W^{\mathrm P}(\vec{u}(t)),
\label{eq:s3-fluid-positive-pressure}\\
\sum_{j=1}^n\frac{u_j(t)-u_{j+1}(t)}{m_{v_j}}\dot b_{v_j}(t)
&= W^{\mathrm P}(\vec{u}(t))
\label{eq:s3-fluid-signed-pressure}
\end{align}
at every regular time $t>0$ with $\vec{u}(t)\ne\vec{0}$.
\end{lemma}

The proof of Lemma~\ref{prop:s3-fluid-pressure-identities} parallels our analysis of policy~$\pi_1$ in Section~\ref{sec:scenario2}. Fix a fluid limit $(\vec{u},\vec{b})$ along $r_\ell\to\infty$ and a regular time $t>0$ with $\vec{u}(t)\ne\vec{0}$. For sufficiently small $\delta\in(0,t)$, set $J_\ell:=[r_\ell(t-\delta),\,r_\ell(t+\delta)]$. As in Lemma~\ref{lem:s2-residual-control}, the complete nominal intervals $[t_k,\tau_k)\subset J_\ell$ have combined length $2\delta r_\ell-o(r_\ell)$ as $\ell\to\infty$, while continuity of $\vec{u}$ and uniform convergence keep $\vec{\bar U}^{r_\ell}$ uniformly close to $\vec{u}(t)$ on $[t-\delta,t+\delta]$ for all large $\ell$. On each such interval $[t_k,\tau_k)\subset J_\ell$, policy~$\pi_2$ therefore selects a configuration $J_k$ attaining $W^{\mathrm P}(\vec{u}(t))$. Moreover, every stage~$j$ with $p_j(\vec{u}(t))>0$ satisfies $u_j(t)>u_{j+1}(t)\ge 0$, ensuring that $U_j(t_k)>U_{j+1}(t_k)$ (so $v_j$ survives pruning) and that $U_j$ remains nonempty throughout $[t_k,\tau_k)$ (so $v_j$ stays continuously busy if selected). Summing the pressure-weighted busy time over these intervals, dividing by $2\delta r_\ell$, and letting $\ell\to\infty$ followed by $\delta\downarrow 0$ yields~\eqref{eq:s3-fluid-positive-pressure}. Finally, $u_j(t)-u_{j+1}(t)$ differs from $p_j(\vec{u}(t))$ only when $u_j(t)<u_{j+1}(t)$, in which case $U_j(t_k)<U_{j+1}(t_k)$ for every $[t_k,\tau_k)\subset J_\ell$; zero-pressure pruning then excludes $v_j$ from $I_k$ on all such intervals, forcing $\dot b_{v_j}(t)=0$. Thus, $\bigl(u_j(t)-u_{j+1}(t)\bigr)\dot b_{v_j}(t)=p_j(\vec{u}(t))\dot b_{v_j}(t)$ for all~$j$, which together with~\eqref{eq:s3-fluid-positive-pressure} establishes~\eqref{eq:s3-fluid-signed-pressure}.

Next, we apply Lemmas~\ref{lem:s3-fluid-characterization} and~\ref{prop:s3-fluid-pressure-identities} with the quadratic Lyapunov function $L(\vec{u}):=\frac12\sum_{j=1}^{n}u_j^2$ to show that, almost surely, every fluid limit satisfies $\vec{u}(t)\equiv\vec{0}$. At any regular time $t>0$ with $\vec{u}(t)\ne\vec{0}$, differentiating $L(\vec{u}(t))$, substituting the tandem balance equations~\eqref{eq:s3-fluid-0}--\eqref{eq:s3-fluid-i}, and applying~\eqref{eq:s3-fluid-signed-pressure} yield
\[
\frac{d}{dt}L(\vec{u}(t))
=\lambda u_1(t)
-\sum_{j=1}^n
\frac{u_j(t)-u_{j+1}(t)}{m_{v_j}}\dot b_{v_j}(t)
=\lambda u_1(t)-W^{\mathrm P}(\vec{u}(t)).
\]
Thus, admissions into the first queue increase $L(\vec{u}(t))$ at rate $\lambda u_1(t)$, while service decreases it at rate $W^{\mathrm P}(\vec{u}(t))$. To show that service reduces $L(\vec{u}(t))$ at least as fast as admissions increase it whenever $0\le\lambda\le\mu(\mathcal P^D)$, we bound $u_1$ and $W^{\mathrm P}(\vec{u})$ in terms of the total pressure $\sum_{j=1}^n p_j(\vec{u})$:
\begin{itemize}
\item First, since $u_{n+1}=0$ and $u_j-u_{j+1}\le p_j(\vec{u})$, telescoping the stage differences bounds $u_1$ by the total pressure:
\begin{equation}\label{eq:arrival_bound}
u_1 = \sum_{j=1}^n (u_j-u_{j+1}) \le \sum_{j=1}^n p_j(\vec{u}).
\end{equation}
\item Second, let $\vec x^*\in\Delta_{\mathcal I}$ be an optimal time-sharing allocation for the deterministic capacity program~\eqref{Primal-LP}, so that every activity~$v_j$ has effective completion rate $s_{v_j}(\vec x^*)\ge\mu(\mathcal P^D)$. Because $\vec x^*\in\Delta_{\mathcal I}$ forms a convex combination over $\mathcal I$, the maximum $W^{\mathrm P}(\vec{u})$ is at least the average pressure-weighted completion rate under $\vec x^*$:
\begin{equation}\label{eq:drain_bound}
W^{\mathrm P}(\vec{u})
\ge \sum_{I\in\mathcal I}x_I^*\sum_{j:\,v_j\in I}\frac{p_j(\vec{u})}{m_{v_j}}
= \sum_{j=1}^n p_j(\vec{u})s_{v_j}(\vec x^*)
\ge \mu(\mathcal P^D)\sum_{j=1}^n p_j(\vec{u}).
\end{equation}
\end{itemize}

Combining~\eqref{eq:arrival_bound} and~\eqref{eq:drain_bound} with $0\le\lambda\le\mu(\mathcal P^D)$ shows that, at every regular time $t>0$ with $\vec{u}(t)\ne\vec{0}$,
\[
\frac{d}{dt}L(\vec{u}(t))
\le -\bigl(\mu(\mathcal P^D)-\lambda\bigr)
\sum_{j=1}^n p_j(\vec{u}(t))
\le 0,
\]
while $\frac{d}{dt}L(\vec{u}(t))=0$ at every regular time $t>0$ with $\vec{u}(t)=\vec{0}$. Because each $u_j$ is Lipschitz continuous, $t\mapsto L(\vec{u}(t))$ is Lipschitz continuous on every finite interval with $L(\vec{u}(0))=0$ and $\frac{d}{dt}L(\vec{u}(t))\le 0$ almost everywhere; hence $0\le L(\vec{u}(t))\le L(\vec{u}(0))=0$ for all $t\ge 0$. Consequently, almost surely, every fluid limit satisfies $\vec{u}(t)\equiv\vec{0}$.
Together with Lemma~\ref{lem:s3-fluid-characterization}, this implies that, almost surely, every sequence $\{r_\ell\}_{\ell\ge 1}$ with $r_\ell\to\infty$ admits a subsequence $\{r'_m\}_{m\ge 1}$ along which $\vec{\bar U}^{r'_m}\to\vec{0}$ u.o.c. Since $\bar Q_{v_j}^{r'_m}(t)=\sum_{i=1}^j \bar U_i^{r'_m}(t)$ for all $j=1,\ldots,n$ by~\eqref{eq:s3-prefix-relation}, we likewise have $\vec{\bar Q}^{r'_m}\to\vec{0}$ u.o.c.\ along the same subsequence. Applying Lemma~\ref{prop:fluid-weak-to-rate} then yields pathwise stability. By Proposition~\ref{prop:activity-characterization}, policy~$\pi_2$ therefore achieves every throughput rate up to $\mu(\mathcal P^D)$; together with the upper bound in Theorem~\ref{thm:common-upper-bound}, this yields the capacity characterization for $\mathcal P_2^S$.
\begin{theorem}
\label{thm:s3-achievability}
Consider the process $\mathcal P_2^S$ under controlled renewal admissions at any rate $0\le\lambda\le\mu(\mathcal P^D)$. For any topological ordering of $G$ and any frame parameters $T_0>0$ and $\alpha\in(0,1)$, policy~$\pi_2$ (Algorithm~\ref{alg:pi2}) ensures pathwise stability, i.e.,
\[
\frac{Q_v(t)}{t}\longrightarrow 0
\qquad\text{a.s.\ as }t\to\infty,\qquad v\in V,
\]
and therefore achieves throughput rate $\lambda$. Consequently, $\mu(\mathcal P_2^S)=\mu(\mathcal P^D)$.
\end{theorem}

Finally, combining the universal upper bound in Theorem~\ref{thm:common-upper-bound} with the achievability results in Theorems~\ref{thm:s1-achievability}--\ref{thm:s3-achievability} yields our main capacity characterization across all operating regimes.
\begin{theorem}[Stochastic Capacity Characterization]
\label{thm:main-capacity}
For any stochastic process $\mathcal P^S$ satisfying the single-copy resource
assumption~\eqref{eq:one-copy-per-resource},
\[
\mu(\mathcal P^S)=\mu(\mathcal P^D).
\]
\end{theorem}

\begin{remark}[Extension to Multiple Copies of Resources]
\label{rem:multiple-copies}
\setlength{\emergencystretch}{1em}
Our capacity characterization and dynamic scheduling framework extend directly when the single-copy assumption~\eqref{eq:one-copy-per-resource} is relaxed so that each resource $w\in W$ has $N_w\ge 1$ interchangeable copies, with multiplicity vector $\vec N=(N_w)_{w\in W}$ (see Appendix~\ref{sec:multiple-copies} for full details). Let $\mathcal P^D(\vec N)$ and $\mathcal P^S(\vec N)$ denote the corresponding deterministic and stochastic processes. With multiple copies, each activity $v\in V$ can process up to $\bar c_v:=\min_{w\in W_v} N_w$ tasks in parallel across different jobs. A resource-feasible configuration then generalizes from an activity subset to a slot-allocation vector $\vec c=(c_v)_{v\in V}\in\widetilde{\mathcal I}(\vec N)$ specifying the number of parallel service slots $c_v$ assigned to each activity $v\in V$, where
\[
\widetilde{\mathcal I}(\vec N)
:=
\left\{
\vec c\in\mathbb Z_{\ge 0}^V:
\sum_{v\in V:\,w\in W_v}c_v\le N_w,\quad w\in W
\right\}.
\]
Replacing $\mathcal I$ in~\eqref{Primal-LP} with $\widetilde{\mathcal I}(\vec N)$, where configuration $\vec c$ delivers effective completion rate $c_v/m_v$ at activity~$v$, yields the multi-copy deterministic capacity benchmark $\mu\bigl(\mathcal P^D(\vec N)\bigr)$. On the control side, each job still progresses sequentially along a fixed topological ordering $(v_1,\ldots,v_n)$. Adapting Algorithm~\ref{alg:pi2}, at each review epoch $t_k$ the policy selects a slot allocation $\vec c\in\widetilde{\mathcal I}(\vec N)$ maximizing $\sum_{j=1}^n c_{v_j}p_j(\vec{U}(t_k))/m_{v_j}$, zeroes out slots for zero-pressure activities, serves up to the allocated number of jobs in parallel at each activity during the nominal interval $[t_k,\tau_k)$, and suspends new starts at $\tau_k$ until all ongoing tasks finish. The fluid-limit and Lyapunov arguments carry over to establish $\mu\bigl(\mathcal P^S(\vec N)\bigr)=\mu\bigl(\mathcal P^D(\vec N)\bigr)$.
\end{remark}

\begin{remark}[Bottleneck Identification and Capacity Expansion]
\label{rem:bottleneck}
\setlength{\emergencystretch}{1em}
Theorem~\ref{thm:main-capacity} and Remark~\ref{rem:multiple-copies} imply that bottleneck identification and capacity expansion in the stochastic process share the exact same structure as in the deterministic setting. As \citet{dawande2021structure} show, collaboration and multitasking couple resources across activities so that capacity is governed not by isolated resource workloads, but by the configuration LP~\eqref{Primal-LP} (and its multi-copy counterpart in Appendix~\ref{sec:multiple-copies}), whose dual characterizes the bottleneck activity structures and minimal bottleneck resource sets. Evaluated at the mean service times $\vec m$, this dual structure immediately screens candidate investments: interventions that neither reduce mean processing times of bottleneck activities nor add resource copies  within a minimal bottleneck resource set leave capacity unchanged. For targeted investments that do relax these bottlenecks, managers can quantify the exact capacity gain directly from the static LP, knowing that stochastic capacity expands by the exact same amount and that our dynamic scheduling policies achieve all newly unlocked throughput rates.
\end{remark}

\subsection{Numerical Study}
\label{sec:numerical}

In this section, we conduct a numerical study of an electro-mechanical assembly-and-inspection cell to illustrate how policy $\pi_2$ (Algorithm~\ref{alg:pi2}) coordinates shared technicians and equipment in real time, verify that it achieves throughput rates up to the deterministic capacity benchmark $\mu(\mathcal P^D)$, and examine its robustness across inter-admission and service-time distributions as well as the frame parameters~$(T_0,\alpha)$.

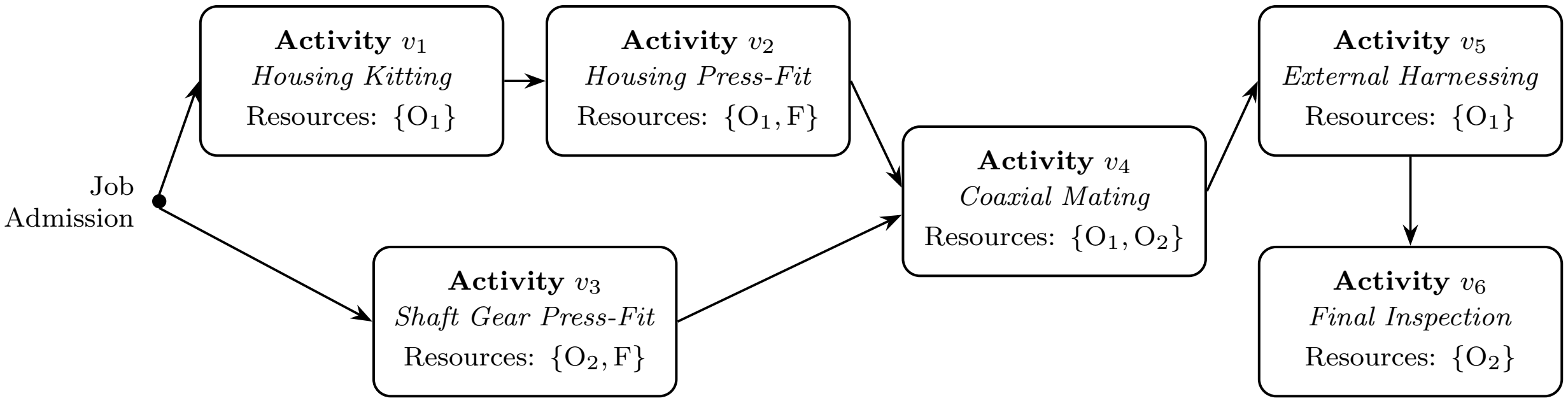
\begin{figure}[htbp]
\centering
\begin{tikzpicture}[
    x=1cm, y=1cm,
    activity/.style={
        rectangle,
        rounded corners=5pt,
        draw=black,
        fill=white,
        line width=0.75pt,
        text=black,
        align=center,
        font=\scriptsize,
        inner xsep=3.2pt,
        inner ysep=4.5pt,
        text width=2.92cm,
        minimum height=1.55cm
    },
    arrow/.style={
        -{Stealth[length=2.2mm, width=1.6mm]},
        draw=black,
        line width=0.70pt
    }
]
    \coordinate (start) at (0.95, 0.0);
    \fill[black] (start) circle (2.1pt);
    \node[left=3.5pt of start, align=right, font=\scriptsize] {Job\\Admission};

    \node[activity] (v1) at (2.95, 1.25) {
        \textbf{Activity $v_1$}\\[1pt]
        \textit{Housing Kitting}\\[2.5pt]
        Resources: $\{\mathrm{O_1}\}$
    };

    \node[activity] (v2) at (6.55, 1.25) {
        \textbf{Activity $v_2$}\\[1pt]
        \textit{Housing Press-Fit}\\[2.5pt]
        Resources: $\{\mathrm{O_1},\mathrm{F}\}$
    };

    \node[activity] (v3) at (4.75, -1.25) {
        \textbf{Activity $v_3$}\\[1pt]
        \textit{Shaft Gear Press-Fit}\\[2.5pt]
        Resources: $\{\mathrm{O_2},\mathrm{F}\}$
    };

    \node[activity] (v4) at (10.25, 0.0) {
        \textbf{Activity $v_4$}\\[1pt]
        \textit{Coaxial Mating}\\[2.5pt]
        Resources: $\{\mathrm{O_1},\mathrm{O_2}\}$
    };

    \node[activity] (v5) at (13.95, 1.25) {
        \textbf{Activity $v_5$}\\[1pt]
        \textit{External Harnessing}\\[2.5pt]
        Resources: $\{\mathrm{O_1}\}$
    };

    \node[activity] (v6) at (13.95, -1.25) {
        \textbf{Activity $v_6$}\\[1pt]
        \textit{Final Inspection}\\[2.5pt]
        Resources: $\{\mathrm{O_2}\}$
    };

    \draw[arrow] ([yshift=2pt]start) -- (v1.west);
    \draw[arrow] ([yshift=-2pt]start) -- (v3.west);
    \draw[arrow] (v1.east) -- (v2.west);
    \draw[arrow] (v2.east) -- ([yshift=4pt]v4.west);
    \draw[arrow] (v3.east) -- ([yshift=-4pt]v4.west);
    \draw[arrow] ([yshift=3pt]v4.east) -- (v5.west);
    \draw[arrow] (v5.south) -- (v6.north);
\end{tikzpicture}
\caption{Assembly-and-inspection cell workflow.}
\label{fig:workflow_arch}
\end{figure}

\paragraph{Simulation Setup.}
Consider a dedicated electro-mechanical assembly-and-inspection cell that produces actuators using one unit each of three resources, $W=\{\mathrm{O_1}, \mathrm{O_2},\mathrm{F}\}$, representing two technicians ($\mathrm{O_1}$ and $\mathrm{O_2}$) and a shared benchtop arbor press ($\mathrm{F}$). As illustrated in Figure~\ref{fig:workflow_arch}, each production order undergoes six nonpreemptive activities $V=\{v_1,\ldots,v_6\}$ with mean durations $\vec m=(3,5,8,7,3,3)$ (in normalized time units):
\begin{itemize}
\item \emph{Housing kitting ($v_1$):} unpacking the outer casing and bearing kit on a carrier tray ($W_{v_1}=\{\mathrm{O_1}\}$);
\item \emph{Housing press-fit ($v_2$, after $v_1$):} seating the bearing in the housing on press~$\mathrm{F}$ ($W_{v_2}=\{\mathrm{O_1},\mathrm{F}\}$);
\item \emph{Shaft gear press-fit ($v_3$):} pressing gears and spacers onto the rotor shaft and verifying axial play on press~$\mathrm{F}$ ($W_{v_3}=\{\mathrm{O_2},\mathrm{F}\}$);
\item \emph{Coaxial mating ($v_4$, after $v_2$ and $v_3$):} performing two-person assembly in which $\mathrm{O_1}$ aligns the housing while $\mathrm{O_2}$ inserts the rotor shaft and secures the retaining ring ($W_{v_4}=\{\mathrm{O_1},\mathrm{O_2}\}$);
\item \emph{External harnessing ($v_5$, after $v_4$):} attaching the sensor lead and protective boot ($W_{v_5}=\{\mathrm{O_1}\}$);
\item \emph{Final inspection ($v_6$, after $v_5$):} checking tolerances, testing continuity, and completing barcode sign-off ($W_{v_6}=\{\mathrm{O_2}\}$).
\end{itemize}
Activities $v_2$, $v_3$, and $v_4$ pairwise share resources and therefore cannot run in parallel. Because each order requires $m_{v_2}+m_{v_3}+m_{v_4}=5+8+7=20$~time units across these three mutually exclusive activities, solving the deterministic linear program~\eqref{Primal-LP} (together with Theorem~\ref{thm:main-capacity}) yields the process capacity $\mu(\mathcal P^S)=\mu(\mathcal P^D)=1/20=0.05$~orders per time unit.

We measure the variability of inter-admission and service times by their coefficient of variation ($\mathrm{CV}$, the ratio of standard deviation to mean). In our baseline setting, which reflects paced order releases and right-skewed assembly durations, inter-admission times are drawn independently from a uniform distribution with mean $1/\lambda$ and $\mathrm{CV}=0.05$, and activity service times are drawn independently from lognormal distributions with means $m_{v_1},\ldots,m_{v_6}$ and $\mathrm{CV}=0.50$. To test robustness under higher variability, we also consider unpaced Poisson admissions at rate $\lambda$ (exponential inter-admission times with $\mathrm{CV}=1.00$) and lognormal service times with $\mathrm{CV}=1.00$, yielding four admission--service regimes.

\begin{figure}[ht]
    \centering
    \includegraphics[width=0.95\textwidth]{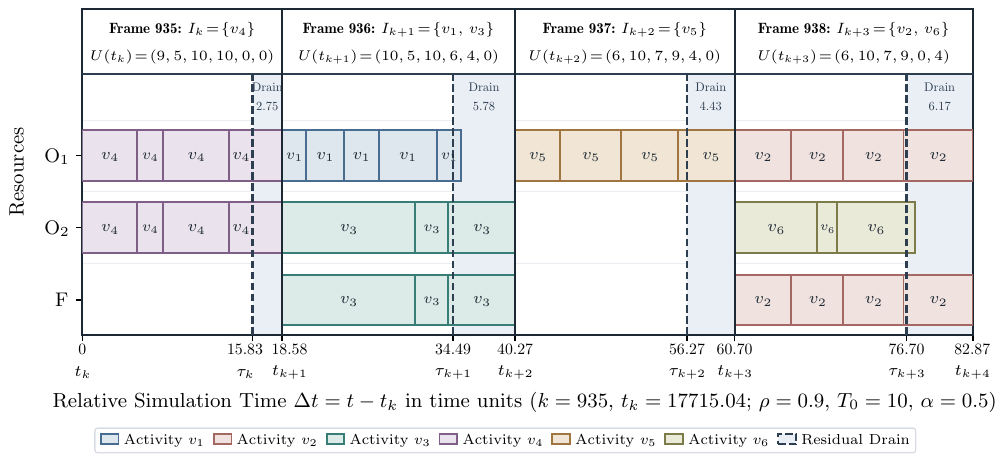}
    \caption{Cell resource schedule under policy $\pi_2$ across four consecutive review frames along a representative sample path, with each block representing one order's task execution at an activity.}
    \label{fig:micro_schedule}
\end{figure}

To illustrate how policy~$\pi_2$ coordinates the two technicians and shared arbor press in real time, we simulate it under our baseline setting at load $\rho=\lambda/\mu(\mathcal{P}^D)=0.9$ ($\lambda=0.045$), with frame parameters $(T_0,\alpha)=(10,0.5)$ and topological ordering $(v_1,v_2,v_3,v_4,v_5,v_6)$. Figure~\ref{fig:micro_schedule} depicts four consecutive review frames (Frames~$935$--$938$) along a representative sample path:
\begin{enumerate}
\item[\textnormal{1.}] \emph{Frame~$935$:} At $t_{935}$, the executable queue vector is $\vec{U}(t_{935})=(9,5,10,10,0,0)$, giving $L_{935}=34$ incomplete orders and a nominal duration of $h_{935}=10+34^{0.5}\approx 15.83$~time units. Driven by the high pressure at stage~$4$ ($p_4=10$), the policy selects $I_{935}=\{v_4\}$, under which technicians~$\mathrm{O_1}$ and $\mathrm{O_2}$ assemble $4$ orders at $v_4$ and move them into $U_5$; the frame concludes with a residual-drain period of $\Delta_{935}\approx 2.75$~time units that frees all resources for the next review frame.
\item[\textnormal{2.}] \emph{Frame~$936$:} At $t_{936}$, the queue vector is $\vec{U}(t_{936})=(10,5,10,6,4,0)$ ($h_{936}\approx 15.92$) and the policy selects $I_{936}=\{v_1,v_3\}$. Although each order visits one activity at a time under sequential activity routing, policy~$\pi_2$ achieves parallel resource utilization \emph{across} distinct orders: technician~$\mathrm{O_1}$ kits $5$ newer orders from $U_1$ while $\mathrm{O_2}$ and press~$\mathrm{F}$ concurrently press-fit rotor-shaft gears on $3$ earlier orders from $U_3$; the frame ends with a residual-drain period of $\Delta_{936}\approx 5.78$.
\item[\textnormal{3.}] \emph{Frames~$937$--$938$:} In Frame~$937$ ($\vec{U}(t_{937})=(6,10,7,9,4,0)$, $h_{937}=16.00$), the policy selects $J_{937}=\{v_3,v_5\}$; however, because $U_3=7<U_4=9$ yields zero differential pressure ($p_3=0$), activity~$v_3$ is pruned, leaving $I_{937}=\{v_5\}$. Technician~$\mathrm{O_1}$ completes external harnessing on all $4$ orders in $U_5$ (draining in $\Delta_{937}\approx 4.43$) and advances them into $U_6$. This triggers $I_{938}=\{v_2,v_6\}$ in Frame~$938$ ($\vec{U}(t_{938})=(6,10,7,9,0,4)$, $h_{938}=16.00$), where $\mathrm{O_1}$ and press~$\mathrm{F}$ press-fit $4$ housings from $U_2$ while $\mathrm{O_2}$ inspects and releases $3$ finished orders from $U_6$, draining in $\Delta_{938}\approx 6.17$.
\end{enumerate}

\begin{figure}[!htbp]
    \centering
    \includegraphics[width=0.85\textwidth]{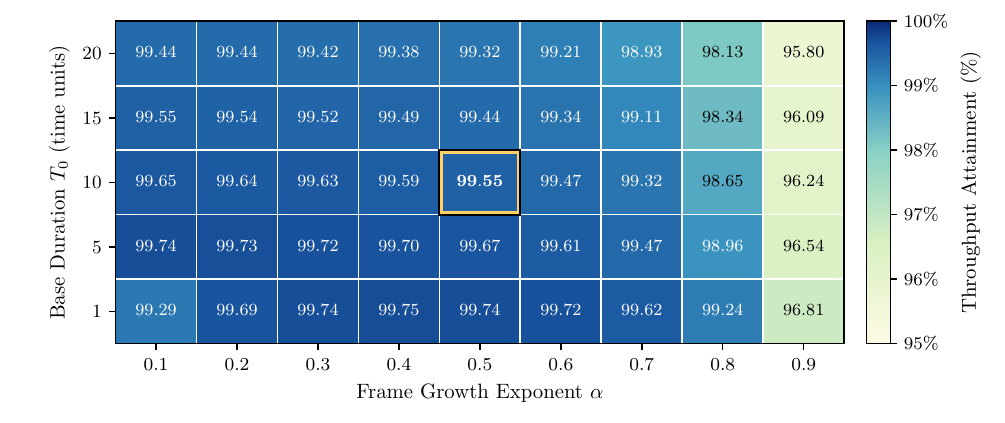}
    \caption{Throughput attainment $D(T)/(\lambda T)$ as a function of frame parameters $(T_0,\alpha)$.}
\label{fig:sensitivity_heatmap}
\end{figure}

\paragraph{Throughput Achievability.}
We next evaluate policy~$\pi_2$ across all four admission--service regimes and five load levels $\rho=\lambda/\mu(\mathcal P^D)\in\{0.6,0.7,0.8,0.9,1.0\}$, corresponding to target admission rates $\lambda\in\{0.030,0.035,0.040,0.045,0.050\}$ up to the capacity boundary $\mu(\mathcal P^D)=0.05$. For each setting, we run $100$ independent replications over a horizon of $T=2\times 10^5$~time units with frame parameters $(T_0,\alpha)=(10,0.5)$. Mirroring the throughput definition in~\eqref{eq:throughput-rate}, we report the sample-average empirical throughput rate $D(T)/T$ and \emph{throughput attainment} $D(T)/(\lambda T)$ (expressed as a percentage). Consistent with Theorem~\ref{thm:s3-achievability}, Table~\ref{tab:load_sweep} shows that policy~$\pi_2$ attains $99.36\%$--$99.99\%$ of the target rate across all subcritical loads ($\rho\le 0.9$) and variability regimes. At the critical boundary ($\rho=1.0$), attainment reaches $96.41\%$--$97.74\%$ over $T=2\times 10^5$~time units. The remaining gap reflects a finite-horizon transient rather than structural capacity loss: extending the horizon tenfold to $T=2\times 10^6$~time units raises attainment to $98.81\%$--$99.46\%$.
\begin{table}[!htbp]
\centering
\caption{Empirical throughput rate $D(T)/T$ and throughput attainment $D(T)/(\lambda T)$ under policy $\pi_2$.}
\label{tab:load_sweep}
{\footnotesize
\renewcommand{\arraystretch}{1.20}
\setlength{\tabcolsep}{0pt}
\begin{tabular*}{\textwidth}{@{\extracolsep{\fill}}cc cc cc cc cc}
\toprule
 & & \multicolumn{4}{c}{Uniform Admissions ($\mathrm{CV}=0.05$)} & \multicolumn{4}{c}{Poisson Admissions ($\mathrm{CV}=1.00$)} \\
\cmidrule(lr){3-6}\cmidrule(lr){7-10}
 & & \multicolumn{2}{c}{Lognormal Service} & \multicolumn{2}{c}{Lognormal Service} & \multicolumn{2}{c}{Lognormal Service} & \multicolumn{2}{c}{Lognormal Service} \\
 & & \multicolumn{2}{c}{($\mathrm{CV}=0.50$)} & \multicolumn{2}{c}{($\mathrm{CV}=1.00$)} & \multicolumn{2}{c}{($\mathrm{CV}=0.50$)} & \multicolumn{2}{c}{($\mathrm{CV}=1.00$)} \\
\cmidrule(lr){3-4}\cmidrule(lr){5-6}\cmidrule(lr){7-8}\cmidrule(lr){9-10}
$\rho$ & $\lambda$ & $D(T)/T$ & $D(T)/(\lambda T)$ & $D(T)/T$ & $D(T)/(\lambda T)$ & $D(T)/T$ & $D(T)/(\lambda T)$ & $D(T)/T$ & $D(T)/(\lambda T)$ \\
\midrule
$0.6$ & $0.030$ & $0.02997$ & $99.91\%$ & $0.02997$ & $99.90\%$ & $0.03000$ & $99.99\%$ & $0.02999$ & $99.97\%$ \\
$0.7$ & $0.035$ & $0.03497$ & $99.90\%$ & $0.03496$ & $99.88\%$ & $0.03499$ & $99.98\%$ & $0.03498$ & $99.95\%$ \\
$0.8$ & $0.040$ & $0.03994$ & $99.85\%$ & $0.03992$ & $99.81\%$ & $0.03993$ & $99.83\%$ & $0.03992$ & $99.79\%$ \\
$0.9$ & $0.045$ & $0.04480$ & $99.55\%$ & $0.04472$ & $99.38\%$ & $0.04480$ & $99.54\%$ & $0.04471$ & $99.36\%$ \\
$1.0$ & $0.050$ & $0.04887$ & $97.74\%$ & $0.04827$ & $96.54\%$ & $0.04876$ & $97.53\%$ & $0.04820$ & $96.41\%$ \\
\bottomrule
\end{tabular*}%
}
\end{table}
\paragraph{Sensitivity to Frame Parameters $(T_0,\alpha)$.}
Although Theorem~\ref{thm:s3-achievability} guarantees that policy~$\pi_2$ achieves every throughput rate up to $\mu(\mathcal P^D)$ for any fixed $T_0>0$ and $\alpha\in(0,1)$, the choice of $(T_0,\alpha)$ affects finite-horizon performance. Fixing $\rho=0.9$ ($\lambda=0.045$) in our baseline setting (uniform admissions with $\mathrm{CV}=0.05$, lognormal service with $\mathrm{CV}=0.50$), we vary $T_0\in\{1,5,10,15,20\}$ and $\alpha\in\{0.1,0.2,\ldots,0.9\}$ across $100$ independent replications of length $T=2\times 10^5$~time units. As Figure~\ref{fig:sensitivity_heatmap} shows, policy~$\pi_2$ attains $98.13\%$--$99.75\%$ across all tested $T_0$ and $\alpha\le 0.8$, confirming strong robustness to $(T_0,\alpha)$. Noticeable finite-horizon shortfalls arise only as $\alpha$ approaches one: at $\alpha=0.9$, attainment falls to $95.80\%$--$96.81\%$ across all $T_0$.  Because the nominal duration $h_k=T_0+L_k^\alpha$ is then large relative to the backlog $L_k$, scheduled activities can exhaust small queues mid-frame and sit idle until the cutoff $\tau_k$, causing orders to accumulate to a higher operating backlog that keeps activities busy throughout each nominal interval. Over a finite horizon $T$, this elevated in-system backlog $N(T)-D(T)$ accounts for the $3\%$--$4\%$ shortfall; as $T\to\infty$, however, it becomes negligible relative to cumulative admissions, and throughput attainment approaches $100\%$.

\section{Concluding Remarks}
\label{sec:conclusion}

This paper characterizes the capacity of stochastic processes with collaboration and multitasking, proving that it equals the deterministic capacity benchmark $\mu(\mathcal P^D)$ evaluated at the mean service times. Under i.i.d.\ finite-mean service requirements, this equivalence holds whether service is preemptive or nonpreemptive, with or without precedence constraints, and with single or multiple copies of each resource: the deterministic benchmark bounds the long-run throughput rate almost surely under every admissible policy, and our dynamic scheduling policies achieve every rate up to it.

Our policy constructions show how real-time scheduling attains this capacity boundary under progressively stricter constraints. First, under nonpreemptive service, staggered task completions can lock out multi-resource collaborative activities; our review-and-drain mechanism eliminates locking by periodically pausing new starts until all resources simultaneously clear. Second, under general precedence constraints, scheduling must track executable work rather than total unfinished counts; we resolve this by routing each job sequentially along a fixed topological ordering and selecting configurations via differential pressures with zero-pressure pruning across the resulting tandem queues. Together, these mechanisms achieve full long-run capacity, as confirmed by our numerical study of an assembly-and-inspection cell.

From a managerial perspective, our framework offers three practical takeaways bridging static capacity planning and real-time execution. First, firms can compute exact stochastic process capacity directly from the static configuration LP evaluated at mean service times to guide production planning and demand admission. Second, managers can use this static LP and its dual to identify bottlenecks and quantify the exact capacity gains from adding resource copies or reducing mean processing times. Third, for daily operations, our algorithms provide dynamic scheduling policies allocating shared resources across activities and jobs to sustain any target throughput rate up to capacity.

Two promising directions remain for future research. First, while our results establish pathwise stability under finite first moments, characterizing stronger stability properties such as positive recurrence remains open. Second, extending our framework to multi-product processes with heterogeneous job classes would broaden the theory to more complex service and manufacturing environments.

\setlength{\bibsep}{4pt}
\renewcommand\bibfont{\footnotesize}
\bibliographystyle{ormsv080}
\bibliography{references}

\clearpage
\renewcommand{\theequation}{A-\arabic{equation}}
\renewcommand{\theHequation}{A-\arabic{equation}}
\setcounter{equation}{0}
\renewcommand{\thefigure}{A-\arabic{figure}}
\setcounter{figure}{0}
\renewcommand{\thelemma}{A.\arabic{lemma}}
\setcounter{lemma}{0}
\renewcommand{\theclaim}{A.\arabic{claim}}
\setcounter{claim}{0}
\renewcommand{\thetheorem}{A.\arabic{theorem}}
\renewcommand{\theHtheorem}{A.\arabic{theorem}}
\setcounter{theorem}{0}

\renewcommand{\thedefinition}{A.\arabic{definition}}
\setcounter{definition}{0}
\renewcommand{\thepage}{A\arabic{page}}
\setcounter{page}{1}
\def\theHlemma{appendix.\arabic{section}.\arabic{lemma}}

\begin{appendices}

\begin{center}
\LARGE{\textbf{Online Appendix} -- \emph{Capacity of Collaborative and Multitasking
Stochastic Processes}}
\end{center}

\small

\smallskip

\baselineskip=16.8pt

\noindent Throughout the appendix, we suppress the policy superscript $\pi$ and
the admission-rate superscript $\lambda$ when they are clear from the
context.

\section{Proofs of the Results in Section~\ref{sec:model-pathwise-capacity}}
\label{app:common-upper-bound-proofs}

\noindent
{\bf Proof of Lemma~\ref{lem:busy-time-rate}:}
Fix an admissible policy $\pi\in\Pi$ and, for each $v\in V$, define the
partial sums of service requirements
\begin{equation}
\label{eq:cumulative-service-requirements}
S_v(n):=\sum_{k=1}^{n}\sigma_{v,k},
\qquad S_v(0):=0.
\end{equation}
By the strong law of large numbers and the finiteness of $V$, almost
surely, $S_v(n)/n\to m_v$ as $n\to\infty$ simultaneously for all
$v\in V$. Recall that at each activity $v$, at most one task can be in
progress (or interrupted) at any time, and it must complete before the
next task starts. Because each starting task is assigned the next unused
sample $\sigma_{v,k}$, the cumulative busy time $B_v(t)$ satisfies
\begin{equation}
\label{eq:service-prefix-sandwich}
S_v(D_v(t))
\leq B_v(t)
\leq S_v(D_v(t)+1),
\qquad t\ge 0.
\end{equation}

Since $D_v(t)$ is nondecreasing in $t$, as $t\to\infty$ either $D_v(t)$
remains bounded or $D_v(t)\to\infty$. In the former case,
\eqref{eq:service-prefix-sandwich} implies that $B_v(t)$ is also bounded,
so $(B_v(t)-m_v D_v(t))/t\to 0$ holds trivially. In the latter case,
$S_v(D_v(t))/D_v(t)\to m_v>0$ and $S_v(D_v(t))\le B_v(t)\le t$ imply
$\limsup_{t\to\infty} D_v(t)/t\le 1/m_v<\infty$. Subtracting $m_v D_v(t)$
from~\eqref{eq:service-prefix-sandwich} and dividing by $t>0$ gives
\[
\left(\frac{S_v(D_v(t))}{D_v(t)}-m_v\right)\frac{D_v(t)}{t}
\leq
\frac{B_v(t)-m_v D_v(t)}{t}
\leq
\left(\frac{S_v(D_v(t)+1)}{D_v(t)}-m_v\right)\frac{D_v(t)}{t}.
\]
Because $S_v(D_v(t))/D_v(t)\to m_v$, $S_v(D_v(t)+1)/D_v(t)\to m_v$, and
$\limsup_{t\to\infty} D_v(t)/t\le 1/m_v$, both outer terms vanish as
$t\to\infty$, and the squeeze theorem yields the result.
\hfill $\blacksquare$

\noindent
{\bf Proof of Theorem~\ref{thm:common-upper-bound}:}
Fix an admissible policy $\pi\in\Pi$. Recall from~\eqref{eq:occupation-busy-identity}
that the realized configuration time-sharing vector
$\vec x(t)=(x_I(t))_{I\in\mathcal I}$ up to time $t>0$ belongs to the
simplex $\Delta_{\mathcal I}$ and satisfies
$s_v(\vec x(t))=B_v(t)/(m_v t)$ for every $v\in V$. Define the maximum
discrepancy across activities between the realized task completion rate
and the effective service rate under $\vec x(t)$:
\[
\varepsilon(t)
:=
\max_{v\in V}\left|\frac{D_v(t)}{t}-s_v(\vec x(t))\right|
=
\max_{v\in V}\left|\frac{D_v(t)}{t}-\frac{B_v(t)}{m_v t}\right|.
\]
By Lemma~\ref{lem:busy-time-rate} and the finiteness of $V$, we have
$\varepsilon(t)\to 0$ almost surely as $t\to\infty$. Furthermore, by the
definition of $\varepsilon(t)$, every activity $v\in V$ satisfies
$D_v(t)/t\le s_v(\vec x(t))+\varepsilon(t)$ for all $t>0$.

Because a job is completed only after it has finished its required task
at every activity $v\in V$, we have $D(t)\le D_v(t)$ for all $v\in V$,
and hence $D(t)/t\le\min_{v\in V} D_v(t)/t$. Combining this bound with $D_v(t)/t\le s_v(\vec x(t))+\varepsilon(t)$ and the fact that
$\vec x(t)\in\Delta_{\mathcal I}$ is a feasible time-sharing allocation
in the deterministic capacity program~\eqref{Primal-LP} yields, for
every $t>0$,
\[
\frac{D(t)}{t}
\leq \min_{v\in V}\frac{D_v(t)}{t}
\leq \min_{v\in V}s_v(\vec x(t))+\varepsilon(t)
\leq \max_{\vec x\in\Delta_{\mathcal I}}\min_{v\in V}s_v(\vec x)+\varepsilon(t)
= \mu(\mathcal P^D)+\varepsilon(t).
\]
Taking the upper limit as $t\to\infty$ and using $\varepsilon(t)\to 0$
almost surely establishes~\eqref{eq:pathwise-upper-bound}:
\[
\limsup_{t\to\infty}\frac{D(t)}{t}\leq\mu(\mathcal P^D)
\qquad\text{a.s.}
\]
Finally, if a throughput rate $r\ge 0$ is achievable under $\pi$ as
defined in~\eqref{eq:throughput-rate}, then $\liminf_{t\to\infty} D(t)/t\ge r$
almost surely. Combining this with~\eqref{eq:pathwise-upper-bound} gives
\[
r
\leq \liminf_{t\to\infty}\frac{D(t)}{t}
\leq \limsup_{t\to\infty}\frac{D(t)}{t}
\leq \mu(\mathcal P^D)
\qquad\text{a.s.},
\]
which implies $r^\pi\le\mu(\mathcal P^D)$. Since $\pi\in\Pi$ was
arbitrary, taking the supremum over all $\pi\in\Pi$ as in
Definition~\ref{def:stochastic-capacity} yields
$\mu(\mathcal P^S)=\sup_{\pi\in\Pi}r^\pi\le\mu(\mathcal P^D)$.
\hfill $\blacksquare$

\section{Proofs of the Results in Section~\ref{sec:scenario1}}
\label{app:scenario1-proof}

\noindent
{\bf Proof of Proposition~\ref{prop:activity-characterization}:}
We first show that $\textnormal{(i)}\Rightarrow\textnormal{(ii)}$.
Because a job is completed only after it finishes all of its required
tasks, and no task can finish before its job is admitted, we have
$D(t)\le D_v(t)\le N(t)$ for every $v\in V$ and $t\ge 0$. Dividing by
$t>0$ and using $N(t)/t\to\lambda$ almost surely, statement~\textnormal{(i)}
($\liminf_{t\to\infty} D(t)/t\ge\lambda$ almost surely) implies that,
for every $v\in V$,
\[
\lambda
\le\liminf_{t\to\infty}\frac{D(t)}{t}
\le\liminf_{t\to\infty}\frac{D_v(t)}{t}
\le\limsup_{t\to\infty}\frac{D_v(t)}{t}
\le\lim_{t\to\infty}\frac{N(t)}{t}
=\lambda
\qquad\text{a.s.},
\]
which yields $D_v(t)/t\to\lambda$ almost surely and establishes
statement~\textnormal{(ii)}.

Next, we show that $\textnormal{(ii)}\Longleftrightarrow\textnormal{(iii)}$.
By the queue-balance identity $Q_v(t)=N(t)-D_v(t)$
in~\eqref{eq:unfinished-activity-Q}, dividing by $t>0$ gives
$Q_v(t)/t=N(t)/t-D_v(t)/t$. Since $N(t)/t\to\lambda$ almost surely,
$D_v(t)/t\to\lambda$ almost surely is equivalent to $Q_v(t)/t\to 0$
almost surely for every $v\in V$.

Finally, we show that $\textnormal{(iii)}\Rightarrow\textnormal{(i)}$.
Every admitted job that has not yet completed by time $t$ has at least
one unfinished task among $v\in V$, which implies
\[
0\le N(t)-D(t)\le\sum_{v\in V}Q_v(t),
\qquad t\ge 0.
\]
Dividing by $t>0$ and using the finiteness of $V$, statement~\textnormal{(iii)}
($Q_v(t)/t\to 0$ almost surely for all $v\in V$) implies
$(N(t)-D(t))/t\to 0$ almost surely. Combining this with
$N(t)/t\to\lambda$ almost surely gives $D(t)/t\to\lambda$ almost surely,
which establishes statement~(i).
\hfill $\blacksquare$

\medskip
Lemma~\ref{lem:app-renewal-flln} states the functional law of large numbers for renewal processes \citep[Lemma~4.2]{dai1995positive} used in the proofs of Lemmas~\ref{lem:s1-completion} and~\ref{lem:s1-fluid-characterization}.

\begin{lemma}
\label{lem:app-renewal-flln}
Let $\{\xi_k\}_{k\ge 1}$ be an i.i.d.\ sequence of random variables satisfying $\xi_1>0$ almost surely and $\mathbb E[\xi_1]=m\in(0,\infty)$, and define the renewal counting process
\[
\nu(t)
:=
\max\left\{
n\in\mathbb Z_{\ge 0}:\sum_{k=1}^{n}\xi_k\le t
\right\},
\qquad t\ge 0,
\]
where the empty sum for $n=0$ is zero. Almost surely, for every finite $T\ge 0$,
\[
\sup_{0\le t\le T}
\left|
\frac{\nu(rt)}{r}-\frac{t}{m}
\right|
\longrightarrow 0
\qquad\text{as }r\to\infty.
\]
\end{lemma}

\noindent
{\bf Proof of Lemma~\ref{lem:s1-completion}:}
For each $v\in V$, recall the partial sums of service requirements $S_v(n)=\sum_{k=1}^n\sigma_{v,k}$ (with $S_v(0)=0$) from~\eqref{eq:cumulative-service-requirements}, and define the service-renewal counting process
\[
\nu_v(y)
:=
\max\left\{
n\in\mathbb Z_{\ge0}:S_v(n)\le y
\right\},
\qquad y\ge0,
\]
which counts the number of activity-$v$ task completions generated by $y$ units of cumulative busy time. Because $\{\sigma_{v,k}\}_{k\ge 1}$ is i.i.d.\ with $\sigma_{v,1}>0$ almost surely and $\mathbb E[\sigma_{v,1}]=m_v\in(0,\infty)$, Lemma~\ref{lem:app-renewal-flln} and the finiteness of $V$ imply that, almost surely, for every $v\in V$ and every finite $T\ge 0$,
\begin{equation}\label{eq:renewal-uoc}
\sup_{0\le y\le T}
\left|
\frac{\nu_v(ry)}{r}-\frac{y}{m_v}
\right|
\longrightarrow0
\qquad\text{as }r\to\infty.
\end{equation}

Under the FCFS discipline and preemptive-resume service in Sections~\ref{sec:stochastic-capacity} and~\ref{subsec:s1-policy-achievability}, at most one task is in service (or interrupted) at activity $v$ at any time, and tasks start and complete sequentially in the order of their assigned service requirements $\sigma_{v,1},\sigma_{v,2},\ldots$. Thus, at least $n$ tasks at activity $v$ have completed by time $t$ if and only if the cumulative busy time $B_v(t)$ has reached their combined service requirement $S_v(n)$, meaning $D_v(t)\ge n \Longleftrightarrow B_v(t)\ge S_v(n)$ and hence $D_v(t)=\nu_v(B_v(t))$ for all $t\ge 0$. Moreover, because at most one task is served at activity $v$ at any instant, we have $0\le B_v(rs)\le rs\le rT$, so the scaled busy time $B_v(rs)/r$ always lies in $[0,T]$ for $s\in[0,T]$. Substituting $D_v(rs)=\nu_v(B_v(rs))$ and bounding the supremum over $s\in[0,T]$ by that over all $y\in[0,T]$ in~\eqref{eq:renewal-uoc} yields, almost surely,
\[
\sup_{0\le s\le T}
\left|
\frac{D_v(rs)}{r}
-\frac{B_v(rs)}{rm_v}
\right|
=
\sup_{0\le s\le T}
\left|
\frac{\nu_v(B_v(rs))}{r}
-\frac{B_v(rs)}{rm_v}
\right|
\le
\sup_{0\le y\le T}
\left|
\frac{\nu_v(ry)}{r}-\frac{y}{m_v}
\right|
\longrightarrow0
\qquad\text{as }r\to\infty,
\]
simultaneously for all $v\in V$ and every finite $T\ge0$.
\hfill $\blacksquare$

\medskip

To establish the complementarity condition in Lemma~\ref{lem:s1-fluid-characterization}, we apply the following convergence property of Stieltjes integrals, adapted from \citet[Lemma~4.4]{dai1995positive}.

\begin{lemma}
\label{lem:app-dai-stieltjes}
Let $\{z_\ell\}_{\ell\ge 1}$ be a sequence of real-valued functions on $[0,\infty)$ that are right-continuous on $[0,\infty)$ with left limits on $(0,\infty)$, and let $\{y_\ell\}_{\ell\ge 1}$ be a sequence of continuous, nondecreasing functions on $[0,\infty)$. If $(z_\ell,y_\ell)\to(z,y)$ u.o.c.\ as $\ell\to\infty$, where $z$ and $y$ are continuous on $[0,\infty)$, then
\[
\int_0^t z_\ell(s)\,dy_\ell(s)
\longrightarrow
\int_0^t z(s)\,dy(s)
\qquad\text{u.o.c.\ as }\ell\to\infty.
\]
\end{lemma}

\noindent
{\bf Proof of Lemma~\ref{lem:s1-fluid-characterization}:}
Applying Lemma~\ref{lem:app-renewal-flln} to the renewal admission process $N(t)$ (with $N(t)\equiv 0$ when $\lambda=0$) together with the service-completion FLLN in Lemma~\ref{lem:s1-completion} shows that, almost surely, for every finite $T\ge 0$,
\begin{equation}\label{eq:p0-prelimit-fllns}
\sup_{0\le t\le T}\left|\frac{N(rt)}{r}-\lambda t\right|\longrightarrow 0
\qquad\text{and}\qquad
\sup_{0\le t\le T}\left|\frac{D_v(rt)}{r}-\frac{\bar B_v^r(t)}{m_v}\right|\longrightarrow 0,
\quad v\in V,
\end{equation}
as $r\to\infty$. Fix a sample path on which~\eqref{eq:p0-prelimit-fllns} holds, and consider an arbitrary sequence $\{r_\ell\}_{\ell\ge 1}$ with $r_\ell\to\infty$.

We first establish u.o.c.\ subsequential convergence, Lipschitz regularity, and the fluid queue balance~\eqref{eq:p0-fluid-balance}. Recall from Section~\ref{subsec:s1-fluid-analysis} that $T_I^C(t)$ is the cumulative time configuration $I$ is selected, $B_v(t)$ is the realized busy time of activity $v$, and $E_v(t)$ is its unused time allocation up to time $t$. Because each process integrates a $\{0,1\}$-valued indicator over time, its increment over any interval $[r_\ell s,r_\ell t]$ ($0\le s\le t$) lies between $0$ and $r_\ell(t-s)$. Dividing by $r_\ell$ shows that the fluid-scaled processes $\bar T_I^{r_\ell}(t)=T_I^C(r_\ell t)/r_\ell$, $\bar B_v^{r_\ell}(t)=B_v(r_\ell t)/r_\ell$, and $\bar E_v^{r_\ell}(t)=E_v(r_\ell t)/r_\ell$ defined in~\eqref{eq:p0-fluid-scaling} start at zero and are nondecreasing and $1$-Lipschitz on $[0,\infty)$: for all $0\le s\le t$,
\begin{equation}\label{eq:p0-scaled-lipschitz}
0\le \bar T_I^{r_\ell}(t)-\bar T_I^{r_\ell}(s)\le t-s,
\quad
0\le \bar B_v^{r_\ell}(t)-\bar B_v^{r_\ell}(s)\le t-s,
\quad
0\le \bar E_v^{r_\ell}(t)-\bar E_v^{r_\ell}(s)\le t-s.
\end{equation}
In particular, on any compact interval $[0,T]$, setting $s=0$ shows that all three families are uniformly bounded in $[0,T]$, and their common $1$-Lipschitz bound implies that they are uniformly equicontinuous. Because $\mathcal I$ and $V$ are finite, the Arzel\`a--Ascoli theorem on each integer horizon $T=1,2,\ldots$ and a diagonal argument yield a subsequence $\{r'_m\}_{m\ge 1}$ of $\{r_\ell\}_{\ell\ge 1}$ along which
\[
(\vec{\bar T}^{r'_m},\vec{\bar B}^{r'_m},\vec{\bar E}^{r'_m})
\longrightarrow (\vec{\Gamma},\vec{b},\vec{e})
\]
uniformly on every compact interval $[0,T]$ (u.o.c.). Passing to the limit $m\to\infty$ in~\eqref{eq:p0-scaled-lipschitz} shows that each limit trajectory $\Gamma_I,b_v,e_v$ is nonnegative, nondecreasing, and $1$-Lipschitz on $[0,\infty)$, with $\Gamma_I(0)=b_v(0)=e_v(0)=0$.

Next, recall from~\eqref{eq:unfinished-activity-Q} that the unfinished task count $Q_v(t)=N(t)-D_v(t)$ equals cumulative admissions minus completions. Dividing $Q_v(r'_m t)$ by $r'_m$ and adding and subtracting $\bar B_v^{r'_m}(t)/m_v$ gives
\[
\bar Q_v^{r'_m}(t)
=
\frac{N(r'_m t)}{r'_m}
-\frac{\bar B_v^{r'_m}(t)}{m_v}
-\left(\frac{D_v(r'_m t)}{r'_m}-\frac{\bar B_v^{r'_m}(t)}{m_v}\right).
\]
By~\eqref{eq:p0-prelimit-fllns}, on any compact interval $[0,T]$, the first term converges uniformly to $\lambda t$ and the parenthetical error term converges uniformly to $0$, while $\bar B_v^{r'_m}(t)/m_v$ converges uniformly to $b_v(t)/m_v$ along the chosen subsequence. Hence $\vec{\bar Q}^{r'_m}\to \vec{q}$ u.o.c.\ along the same subsequence, where $\vec{q}$ satisfies the fluid queue balance~\eqref{eq:p0-fluid-balance}:
\[
q_v(t)=\lambda t-\frac{b_v(t)}{m_v},
\qquad v\in V,\quad t\ge 0.
\]
Nonnegativity of $\bar Q_v^{r'_m}$ gives $q_v\ge 0$. The fluid queue balance gives $q_v(0)=0$ and a Lipschitz constant of $\lambda+1/m_v$ for $q_v$.

We now show~\eqref{eq:p0-fluid-allocation} and~\eqref{eq:p0-fluid-normalization}. On each sample path, the nominal time $G_v(t)=\sum_{I\in\mathcal I:v\in I}T_I^C(t)$ allocated to activity $v$ decomposes into $B_v(t)+E_v(t)$, and selecting a unique configuration in $\mathcal I$ at every instant gives $\sum_{I\in\mathcal I}T_I^C(t)=t$. Evaluating both identities at $r'_m t$ and dividing by $r'_m$ yields
\[
\bar B_v^{r'_m}(t)+\bar E_v^{r'_m}(t)
=\sum_{I\in\mathcal I:v\in I}\bar T_I^{r'_m}(t)
\qquad\text{and}\qquad
\sum_{I\in\mathcal I}\bar T_I^{r'_m}(t)=t.
\]
Letting $m\to\infty$ and using the uniform convergence $(\vec{\bar T}^{r'_m},\vec{\bar B}^{r'_m},\vec{\bar E}^{r'_m})\to(\vec{\Gamma},\vec{b},\vec{e})$ yields~\eqref{eq:p0-fluid-allocation} and~\eqref{eq:p0-fluid-normalization}:
\[
b_v(t)+e_v(t)=\sum_{I\in\mathcal I:v\in I}\Gamma_I(t),
\quad v\in V,
\qquad\text{and}\qquad
\sum_{I\in\mathcal I}\Gamma_I(t)=t.
\]

Finally, we show the complementarity condition~\eqref{eq:p0-fluid-complementarity}.
Fix $v\in V$ and a finite horizon $t\ge 0$. Because unused time
$E_v(\theta)=\int_0^\theta\mathbf 1\{v\in C(u),\,Q_v(u)=0\}\,du$ can
increase only when $Q_v(\theta)=0$, a change of variables
$\theta=r'_m s$ gives
\begin{equation}\label{eq:p0-prelimit-comp}
\int_0^t \bar Q_v^{r'_m}(s)\,d\bar E_v^{r'_m}(s)
=
\frac{1}{(r'_m)^2}\int_0^{r'_m t} Q_v(\theta)\,dE_v(\theta)
=0.
\end{equation}
For each $m\ge 1$, the scaled queue trajectory $\bar Q_v^{r'_m}$ is
right-continuous on $[0,\infty)$ with left limits on $(0,\infty)$ (jumping
only at job-admission and task-completion epochs), while $\bar E_v^{r'_m}$
is continuous and nondecreasing, and
$(\bar Q_v^{r'_m},\bar E_v^{r'_m})\to(q_v,e_v)$ u.o.c.\ with continuous
limits $q_v$ and $e_v$. Applying Lemma~\ref{lem:app-dai-stieltjes}
and using~\eqref{eq:p0-prelimit-comp} therefore yields
\[
\int_0^t q_v(s)\,de_v(s)
=
\lim_{m\to\infty}\int_0^t \bar Q_v^{r'_m}(s)\,d\bar E_v^{r'_m}(s)
=0.
\]
Since $v\in V$, $t\ge 0$, and the sequence $r_\ell\to\infty$ were
arbitrary, the proof is complete.
\hfill $\blacksquare$

\medskip

\noindent
{\bf Proof of Lemma~\ref{lem:s1-maxweight-fluid}:}
Consider any scaling sequence $\{r_\ell\}_{\ell\ge 1}$ with $r_\ell\to\infty$ along which $(\vec{\bar Q}^{r_\ell},\vec{\bar T}^{r_\ell},\vec{\bar B}^{r_\ell},\vec{\bar E}^{r_\ell})\to(\vec{q},\vec{\Gamma},\vec{b},\vec{e})$ u.o.c., and fix a regular time $t>0$ at which $(\vec{q},\vec{\Gamma},\vec{b},\vec{e})$ is differentiable. Recall from Section~\ref{sec:scenario1} that $W_I(\vec{q})=\sum_{v\in I}q_v/m_v$ is the queue-weighted completion rate of configuration $I\in\mathcal I$ and $W^*(\vec{q})=\max_{J\in\mathcal I}W_J(\vec{q})$. If $\vec{q}(t)=\vec{0}$, then both sides of~\eqref{eq:p0-mw-busy-time} equal zero and the identity holds trivially. Suppose henceforth that $\vec{q}(t)\ne \vec{0}$.

We first show that only configurations attaining $W^*(\vec{q}(t))$ can receive a positive fluid occupation rate $\dot\Gamma_I(t)>0$. Consider any nonmaximizing configuration $I\in\mathcal I$ with $W_I(\vec{q}(t))<W^*(\vec{q}(t))$, choose a configuration $J\in\mathcal I$ attaining $W_J(\vec{q}(t))=W^*(\vec{q}(t))$, and define the optimality gap $\gamma:=W_J(\vec{q}(t))-W_I(\vec{q}(t))>0$. By continuity of $\vec{q}$ and linearity of $W_J-W_I$, there exists $\delta\in(0,t)$ such that $W_J(\vec{q}(\theta))-W_I(\vec{q}(\theta))>3\gamma/4$ for all $\theta\in[t-\delta,t+\delta]$. Because $\vec{\bar Q}^{r_\ell}\to \vec{q}$ uniformly on $[t-\delta,t+\delta]$ and $W_J-W_I$ is linear, for all sufficiently large $\ell$ and all $\theta\in[t-\delta,t+\delta]$ we have $W_J\bigl(\vec{\bar Q}^{r_\ell}(\theta)\bigr)-W_I\bigl(\vec{\bar Q}^{r_\ell}(\theta)\bigr)>\gamma/2$, and multiplying by $r_\ell>0$ gives
\[
W_J\bigl(\vec{Q}(r_\ell\theta)\bigr)-W_I\bigl(\vec{Q}(r_\ell\theta)\bigr)
=
r_\ell\Bigl[W_J\bigl(\vec{\bar Q}^{r_\ell}(\theta)\bigr)-W_I\bigl(\vec{\bar Q}^{r_\ell}(\theta)\bigr)\Bigr]
>0,
\qquad \theta\in[t-\delta,t+\delta].
\]
Hence the MaxWeight selection rule~\eqref{eq:p0-mw-selection} never selects configuration $I$ during $[r_\ell(t-\delta),\,r_\ell(t+\delta)]$, which gives
\[
\bar T_I^{r_\ell}(t+\delta)-\bar T_I^{r_\ell}(t-\delta)
=
\frac{1}{r_\ell}\Bigl[T_I^C\bigl(r_\ell(t+\delta)\bigr)-T_I^C\bigl(r_\ell(t-\delta)\bigr)\Bigr]
=0.
\]
Letting $\ell\to\infty$ yields $\Gamma_I(t+\delta)-\Gamma_I(t-\delta)=0$. Since $\Gamma_I$ is nondecreasing, it is constant on $[t-\delta,t+\delta]$, and therefore $\dot\Gamma_I(t)=0$ whenever $W_I(\vec{q}(t))<W^*(\vec{q}(t))$. Differentiating $\sum_{I\in\mathcal I}\Gamma_I(s)=s$ in~\eqref{eq:p0-fluid-normalization} at $s=t$ (and using that each $\Gamma_I$ is nondecreasing) gives $\dot\Gamma_I(t)\ge 0$ and $\sum_{I\in\mathcal I}\dot\Gamma_I(t)=1$, so
\begin{equation}\label{eq:p0-mw-nominal-rate}
\sum_{I\in\mathcal I}\dot\Gamma_I(t)W_I(\vec{q}(t))=W^*(\vec{q}(t)).
\end{equation}

Next, we convert~\eqref{eq:p0-mw-nominal-rate} into the busy-time identity~\eqref{eq:p0-mw-busy-time}. Differentiating $b_v(s)+e_v(s)=\sum_{I\in\mathcal I:v\in I}\Gamma_I(s)$ in~\eqref{eq:p0-fluid-allocation} at $s=t$ gives $\dot b_v(t)+\dot e_v(t)=\sum_{I\in\mathcal I:v\in I}\dot\Gamma_I(t)$ for each $v\in V$. Moreover, unused service rate carries zero queue weight, i.e., $q_v(t)\dot e_v(t)=0$: this holds directly if $q_v(t)=0$, whereas if $q_v(t)>0$, continuity of $q_v$ yields $\delta'\in(0,t)$ and $\eta>0$ such that $q_v(s)\ge\eta$ for all $s\in[t-\delta',t+\delta']$. Since $q_v\ge 0$ and $e_v$ is nondecreasing, the complementarity condition~\eqref{eq:p0-fluid-complementarity} on $[0,t+\delta']$ gives
\[
0
=
\int_0^{t+\delta'} q_v(s)\,de_v(s)
\ge
\int_{t-\delta'}^{t+\delta'} q_v(s)\,de_v(s)
\ge
\eta\bigl[e_v(t+\delta')-e_v(t-\delta')\bigr]
\ge 0,
\]
so $e_v(t+\delta')=e_v(t-\delta')$; monotonicity of $e_v$ implies that $e_v$ is constant on $[t-\delta',t+\delta']$, and hence $\dot e_v(t)=0$. Substituting $q_v(t)\dot e_v(t)=0$, interchanging the finite sums over $v\in V$ and $I\in\mathcal I$, and applying~\eqref{eq:p0-mw-nominal-rate} yield
\[
\sum_{v\in V}\frac{q_v(t)}{m_v}\dot b_v(t)
=
\sum_{v\in V}\frac{q_v(t)}{m_v}\left(\sum_{I\in\mathcal I:v\in I}\dot\Gamma_I(t)-\dot e_v(t)\right)
=
\sum_{I\in\mathcal I}\dot\Gamma_I(t)\sum_{v\in I}\frac{q_v(t)}{m_v} 
=
\sum_{I\in\mathcal I}\dot\Gamma_I(t)W_I(\vec{q}(t))
=
W^*(\vec{q}(t)),
\]
which establishes~\eqref{eq:p0-mw-busy-time}.
\hfill $\blacksquare$

\medskip

\noindent
{\bf Proof of Lemma~\ref{lem:s1-fluid-stability}:}
Because the simplex $\Delta_{\mathcal I}$ in~\eqref{eq:simplex} is compact and $\vec x\mapsto\min_{v\in V}s_v(\vec x)$ is continuous, the deterministic capacity program~\eqref{Primal-LP} attains its optimal value $\mu(\mathcal P^D)$ at some time-sharing allocation $\vec x^*=(x_I^*)_{I\in\mathcal I}\in\Delta_{\mathcal I}$, which satisfies $s_v(\vec x^*)=\sum_{I\in\mathcal I}x_I^*\mathbf 1\{v\in I\}/m_v\ge\mu(\mathcal P^D)$ for every $v\in V$. Since $x_I^*\ge 0$ and $\sum_{I\in\mathcal I}x_I^*=1$, for every $\vec{q}\in\mathbb R_+^V$,
\[
W^*(\vec{q})
=
\max_{I\in\mathcal I}W_I(\vec{q})
\ge
\sum_{I\in\mathcal I}x_I^*W_I(\vec{q})
=
\sum_{I\in\mathcal I}x_I^*\sum_{v\in I}\frac{q_v}{m_v}
=
\sum_{v\in V}q_v s_v(\vec x^*)
\ge
\mu(\mathcal P^D)\sum_{v\in V}q_v.
\]

Consider the quadratic Lyapunov function $L(\vec{q}):=\frac12\sum_{v\in V}q_v^2$. Because $(\vec{q},\vec{b})$ is Lipschitz continuous, it is differentiable at almost every $t>0$. At any such time with $\vec{q}(t)=\vec{0}$, we immediately have $\frac{d}{dt}L(\vec{q}(t))=\sum_{v\in V}q_v(t)\dot q_v(t)=0$. If instead $\vec{q}(t)\ne \vec{0}$, substituting $\dot q_v(t)=\lambda-\dot b_v(t)/m_v$, the assumed busy-time identity, and the lower bound on $W^*(\vec{q}(t))$ above gives, for $0\le\lambda\le\mu(\mathcal P^D)$ and almost every such $t$,
\[
\thickmuskip=4mu plus 5mu\relax
\frac{d}{dt}L(\vec{q}(t))
=
\sum_{v\in V}q_v(t)\dot q_v(t)
=
\lambda\sum_{v\in V}q_v(t)-\sum_{v\in V}\frac{q_v(t)}{m_v}\dot b_v(t)
=
\lambda\sum_{v\in V}q_v(t)-W^*(\vec{q}(t))
\le
-\bigl(\mu(\mathcal P^D)-\lambda\bigr)\sum_{v\in V}q_v(t)
\le 0.
\]
Thus $\frac{d}{ds}L(\vec{q}(s))\le 0$ for almost every $s>0$. On any finite interval $[0,t]$, each $q_v$ is Lipschitz continuous and bounded, so $s\mapsto L(\vec{q}(s))$ is Lipschitz continuous as well. Integrating its derivative over $[0,t]$ with $\vec{q}(0)=\vec{0}$ yields
\[
0
\le
L(\vec{q}(t))
=
L(\vec{q}(0))+\int_0^t \frac{d}{ds}L(\vec{q}(s))\,ds
\le
L(\vec{q}(0))
=0,
\]
which implies $L(\vec{q}(t))=0$ and hence $\vec{q}(t)=\vec{0}$ for all $t\ge 0$.
\hfill $\blacksquare$

\medskip

\noindent
{\bf Proof of Lemma~\ref{prop:fluid-weak-to-rate}:}
Fix a sample path in the probability-one event on which the hypothesis on subsequence convergence holds. Suppose, toward a contradiction, that $Q_v(t)/t$ fails to converge to zero as $t\to\infty$ for some $v\in V$. Because $Q_v(t)\ge 0$, there exist a constant $\delta>0$ and a sequence of times $t_\ell\to\infty$ such that $Q_v(t_\ell)/t_\ell\ge\delta$ for all $\ell\ge 1$.

Define the scaling sequence $\{r_\ell\}_{\ell\ge 1}$ with $r_\ell:=t_\ell\to\infty$, which maps each time $t_\ell$ to unit fluid time $s=1$ via $\bar Q_v^{r_\ell}(1)=Q_v(t_\ell)/t_\ell$. By hypothesis, $\{r_\ell\}_{\ell\ge 1}$ admits a subsequence $\{r'_m\}_{m\ge 1}$ along which $\vec{\bar Q}^{r'_m}(s)\to \vec{q}(s)\equiv \vec{0}$ uniformly on compact intervals. Evaluating this convergence at $s=1$ yields
\[
\frac{Q_v(r'_m)}{r'_m}
=
\bar Q_v^{r'_m}(1)
\longrightarrow
q_v(1)=0
\qquad\text{as }m\to\infty,
\]
contradicting $Q_v(r'_m)/r'_m\ge\delta>0$ because each $r'_m$ is one of the $t_\ell$. Hence $Q_v(t)/t\to 0$ as $t\to\infty$ for every $v\in V$ on this sample path, and therefore almost surely.
\hfill $\blacksquare$

\section{Proofs of the Results in Section~\ref{sec:scenario2}}
\label{app:scenario2-proof}
Lemma~\ref{lem:s2-fluid-characterization} verifies well-posedness of the
review-and-drain frames and establishes the basic fluid-limit characterization
in Section~\ref{sec:scenario2} used to prove Theorem~\ref{thm:s2-achievability}.

\begin{lemma}
\label{lem:s2-fluid-characterization}
Under the review-and-drain MaxWeight policy $\pi_1$ of Section~\ref{sec:scenario2},
the review epochs $0=t_0<t_1<t_2<\cdots$ are well defined almost surely with
$t_k\to\infty$ as $k\to\infty$. Moreover, almost surely, every sequence
$\{r_\ell\}_{\ell\ge 1}$ with $r_\ell\to\infty$ admits a subsequence $\{r'_m\}_{m\ge 1}$
and a limit trajectory $(\vec{q},\vec{b})$ such that
\[
(\vec{\bar Q}^{r'_m},\vec{\bar B}^{r'_m})\longrightarrow (\vec{q},\vec{b})
\qquad\text{u.o.c.\ as }m\to\infty.
\]
The limit satisfies $\vec{q}(0)=\vec{b}(0)=\vec{0}$. Each $b_v$ is nondecreasing
and $1$-Lipschitz, and each $q_v$ is nonnegative and Lipschitz continuous. Moreover,
\[
q_v(t)=\lambda t-\frac{b_v(t)}{m_v}, \qquad v\in V,\quad t\ge 0.
\]
\end{lemma}

\noindent
{\bf Proof of Lemma~\ref{lem:s2-fluid-characterization}:}
We first verify well-posedness and divergence of $\{t_k\}_{k\ge 0}$ on the
probability-one event where $N(t)<\infty$ for all $t\ge 0$ and
$\sigma_{v,i}\in(0,\infty)$ for all $v\in V$ and $i\ge 1$. By induction on
$k\ge 0$, we show that $t_k<\infty$, all resources are idle at $t_k$, and
$\vec{Q}(t_k)$ is finite. At $t_0=0$, all resources are idle and $\vec{Q}(0)=\vec{0}$ by the
initial conditions in Section~\ref{sec:stochastic-capacity}. Given the claim at $t_k<\infty$, the backlog
$L_k=\sum_{v\in V}Q_v(t_k)$ is finite, so both $h_k=T_0+L_k^\alpha\in[T_0,\infty)$
and $\tau_k=t_k+h_k$ are finite. At $\tau_k$, policy $\pi_1$ stops starting new
tasks, and each activity $v\in V$ holds at most one ongoing task with a finite
remaining service time. Hence all ongoing tasks finish at a finite next review
epoch
\[
t_{k+1}=\inf\{t\ge\tau_k:\text{all resources are idle at }t\}\in[\tau_k,\infty),
\]
at which all resources are idle and
$Q_v(t_{k+1})=N(t_{k+1})-D_v(t_{k+1})\le N(t_{k+1})<\infty$ for all $v\in V$.
This closes the induction. Since $t_{k+1}-t_k\ge h_k\ge T_0>0$ for every
$k\ge 0$, we have $0=t_0<t_1<t_2<\cdots$ and $t_k\ge kT_0\to\infty$ as
$k\to\infty$.

Next, under $\pi_1$, each activity $v\in V$ still serves at most one task at a
time nonpreemptively in FCFS order, so $D_v(t)$ still equals the service-renewal
count $\nu_v(B_v(t))$ from the proof of Lemma~\ref{lem:s1-completion}, and both
FLLNs in~\eqref{eq:p0-prelimit-fllns} remain valid almost surely. For any
sequence $r_\ell\to\infty$, each scaled busy-time process
$\bar B_v^{r_\ell}(t)=B_v(r_\ell t)/r_\ell$ starts at zero and is nondecreasing
and $1$-Lipschitz. As in the proof of Lemma~\ref{lem:s1-fluid-characterization},
the Arzel\`a--Ascoli theorem and diagonalization across compact intervals yield
a subsequence $\{r'_m\}_{m\ge 1}$ along which $\vec{\bar B}^{r'_m}\to \vec{b}$ u.o.c., with
$\vec{b}(0)=\vec{0}$ and the same monotonicity and Lipschitz constant. Combining~\eqref{eq:p0-prelimit-fllns}
and $\bar B_v^{r'_m}\to b_v$ in the scaled queue balance
$\bar Q_v^{r'_m}(t)=N(r'_m t)/r'_m-D_v(r'_m t)/r'_m$ then gives
$\vec{\bar Q}^{r'_m}\to \vec{q}$ u.o.c.\ along the same subsequence, where
$q_v(t)=\lambda t-b_v(t)/m_v$. Nonnegativity follows from $\bar Q_v^{r'_m}\ge 0$.
The balance gives $q_v(0)=0$ and a Lipschitz constant of $\lambda+1/m_v$ for $q_v$.
\hfill $\blacksquare$

\medskip

Because the tasks still in progress at frame cutoffs are dynamically selected by
past scheduling decisions, their service-sample indices form a path-dependent
subset rather than a deterministic block. To bound their combined residual
service time in Lemma~\ref{lem:s2-residual-control}, we establish the following
uniform sample-selection estimate under finite first moments.

\begin{lemma}
\label{lem:s2-selection}
Let $\{\xi_i\}_{i\ge 1}$ be i.i.d.\ nonnegative random variables with
$\mathbb E[\xi_1]<\infty$. Almost surely, simultaneously for every constant
$C\ge 0$ and all nonnegative integer-valued functions $M_r$ and $\ell_r$ of
$r>0$ satisfying $M_r\le Cr$ and $\ell_r=o(r)$ as $r\to\infty$,
\[
\sup_{\substack{J\subseteq\{1,\ldots,M_r\}\\ |J|\le \ell_r}}
\frac1r\sum_{i\in J}\xi_i
\longrightarrow 0
\qquad \text{as } r\to\infty,
\]
where the sum (and maximum below) over an empty index set is zero. In
particular, for every $C\ge 0$,
\[
\max_{1\le i\le Cr}\frac{\xi_i}{r}\longrightarrow 0
\qquad \text{as } r\to\infty.
\]
\end{lemma}

\noindent
{\bf Proof of Lemma~\ref{lem:s2-selection}:}
For each truncation threshold $\beta\in\mathbb N$, decompose $\xi_i$ into a bounded part at most $\beta$ and a tail-excess variable $Y_i^\beta:=\xi_i\mathbf 1\{\xi_i>\beta\}$, so that $\xi_i=\xi_i\mathbf 1\{\xi_i\le\beta\}+Y_i^\beta\le\beta+Y_i^\beta$. Because $\{\xi_i\}_{i\ge 1}$ is i.i.d.\ with $\mathbb E[\xi_1]<\infty$, for each $\beta\in\mathbb N$ the sequence $\{Y_i^\beta\}_{i\ge 1}$ is i.i.d.\ with $\mathbb E[Y_1^\beta]=\mathbb E[\xi_1\mathbf 1\{\xi_1>\beta\}]<\infty$. By the strong law of large numbers and the countability of $\mathbb N$, there is a single probability-one event on which $\frac{1}{n}\sum_{i=1}^n Y_i^\beta\to\mathbb E[\xi_1\mathbf 1\{\xi_1>\beta\}]$ as $n\to\infty$ simultaneously for all $\beta\in\mathbb N$.

Fix a sample path in this event, a constant $C\ge 0$, and nonnegative integer-valued functions $M_r\le Cr$ and $\ell_r=o(r)$. For any $\beta\in\mathbb N$ and any subset $J\subseteq\{1,\ldots,M_r\}$ with $|J|\le\ell_r$, nonnegativity of $Y_i^\beta$ gives $\sum_{i\in J}\xi_i\le\beta|J|+\sum_{i=1}^{M_r}Y_i^\beta$, and hence
\[
\sup_{\substack{J\subseteq\{1,\ldots,M_r\}\\ |J|\le\ell_r}}
\frac1r\sum_{i\in J}\xi_i
\le
\frac{\beta\ell_r}{r}
+
\frac1r\sum_{i=1}^{M_r}Y_i^\beta.
\]
As $r\to\infty$, the first term on the right-hand side vanishes since $\ell_r=o(r)$. For the second term, if $C=0$ then $M_r=0$ and the sum is zero; if $C>0$, then $M_r\le\lceil Cr\rceil$ with $\lceil Cr\rceil\to\infty$ and $\lceil Cr\rceil/r\to C$ as $r\to\infty$, so nonnegativity of $Y_i^\beta$ and the strong law yield
\[
\frac1r\sum_{i=1}^{M_r}Y_i^\beta
\le
\frac{\lceil Cr\rceil}{r}
\left(
\frac{1}{\lceil Cr\rceil}
\sum_{i=1}^{\lceil Cr\rceil}Y_i^\beta
\right)
\longrightarrow
C\,\mathbb E[\xi_1\mathbf 1\{\xi_1>\beta\}]
\qquad\text{as }r\to\infty.
\]
Consequently, for every $\beta\in\mathbb N$,
\[
\limsup_{r\to\infty}
\sup_{\substack{J\subseteq\{1,\ldots,M_r\}\\ |J|\le\ell_r}}
\frac1r\sum_{i\in J}\xi_i
\le
C\,\mathbb E[\xi_1\mathbf 1\{\xi_1>\beta\}].
\]
Because $0\le\xi_1\mathbf 1\{\xi_1>\beta\}\le\xi_1$ with $\mathbb E[\xi_1]<\infty$ and $\xi_1\mathbf 1\{\xi_1>\beta\}\to 0$ as $\beta\to\infty$, letting $\beta\to\infty$ and applying the dominated convergence theorem establishes the selection estimate. Finally, for any $C\ge 0$, setting $M_r:=\lfloor Cr\rfloor$ and $\ell_r:=1$ yields the maximal-sample bound.
\hfill $\blacksquare$

\medskip

\noindent
{\bf Proof of Lemma~\ref{lem:s2-residual-control}:}
Fix a sample path on which the FLLNs in~\eqref{eq:p0-prelimit-fllns} hold and Lemma~\ref{lem:s2-selection} holds for every service-requirement sequence $\{\sigma_{v,j}\}_{j\ge 1}$, $v\in V$. Consider a fluid limit $(\vec{q},\vec{b})$ along $r_\ell\to\infty$ and a time $t>0$ with $\vec{q}(t)\ne \vec{0}$. By continuity of $\vec{q}$, there exist $\delta_0\in(0,t/2)$ and $\gamma>0$ such that $\sum_{v\in V}q_v(s)\ge 2\gamma$ for all $s\in[t-\delta_0,t+\delta_0]$. Fix any $\delta\in(0,\delta_0)$, recall the unscaled time window $J_\ell=[r_\ell(t-\delta),\,r_\ell(t+\delta)]$ of length $2\delta r_\ell$, and let
\[
K_\ell:=\{k\ge 0:t_k\in J_\ell\}
\]
denote the set of frame indices whose review epochs fall in $J_\ell$.

We first prove part~\textnormal{(i)}. By u.o.c.\ convergence $\vec{\bar Q}^{r_\ell}\to \vec{q}$ and the finiteness of $V$, for all sufficiently large $\ell$, every frame $k\in K_\ell$ has total backlog $L_k=r_\ell\sum_{v\in V}\bar Q_v^{r_\ell}(t_k/r_\ell)\ge\gamma r_\ell$, and thus nominal duration $h_k=T_0+L_k^\alpha\ge\gamma^\alpha r_\ell^\alpha$. 
Let $M:=|K_\ell|$. Because $\{t_k\}_{k\ge 0}$ is strictly increasing and $J_\ell$ is an interval, if $M\ge 2$, then $K_\ell=\{k_1,k_1+1,\ldots,k_1+M-1\}$ is a block of $M$ consecutive integers starting at $k_1:=\min K_\ell$. Each of the first $M-1$ frames $k=k_1,\ldots,k_1+M-2$ has length
\[
t_{k+1}-t_k = h_k+\Delta_k \ge \gamma^\alpha r_\ell^\alpha.
\]
Summing over $k=k_1,\ldots,k_1+M-2$ gives $(M-1)\gamma^\alpha r_\ell^\alpha\le t_{k_1+M-1}-t_{k_1}\le 2\delta r_\ell$, as both $t_{k_1}$ and $t_{k_1+M-1}$ lie in $J_\ell$. Since $\alpha\in(0,1)$ (and the bound holds trivially when $M\le 1$), the number of frames starting in $J_\ell$ satisfies
\[
|K_\ell|
\le 1+2\delta\gamma^{-\alpha}r_\ell^{1-\alpha}
=\mathcal O(r_\ell^{1-\alpha})
=o(r_\ell).
\]

Moreover, for any frame $k\ge 0$ starting at $t_k\le r_\ell(t+\delta)$ (which includes every $k\in K_\ell$), monotonicity of $N$ and the admission FLLN $N(rs)/r\to\lambda s$ in~\eqref{eq:p0-prelimit-fllns} give $N(t_k)\le N\bigl(r_\ell(t+\delta)\bigr)=\mathcal O(r_\ell)$. Because $Q_v(t_k)\le N(t_k)$ for all $v\in V$, we obtain $L_k\le |V|N(t_k)=\mathcal O(r_\ell)$ and
\begin{equation}
\label{eq:s2-hk-uniform}
\max_{k:\,t_k\le r_\ell(t+\delta)} h_k = \max_{k:\,t_k\le r_\ell(t+\delta)}(T_0+L_k^\alpha)= \mathcal O(r_\ell^\alpha) = o(r_\ell),
\end{equation}
so $\tau_k=t_k+h_k\le r_\ell(t+\delta+1)$ for all large $\ell$. Because service samples at activity $v$ are assigned sequentially as tasks start and at most one task is ongoing at $\tau_k$, any task in progress at activity $v$ at time $\tau_k$ is the $(D_v(\tau_k)+1)$-st task to start and thus has sample index
\begin{equation}
\label{eq:s2-index-bound}
D_v(\tau_k)+1 \le N(\tau_k)+1 \le N\bigl(r_\ell(t+\delta+1)\bigr)+1 \le Cr_\ell
\end{equation}
for all large $\ell$ and all $k$ with $t_k\le r_\ell(t+\delta)$, where $C:=\lambda(t+\delta+1)+1$.

Now, for each $k\ge 0$ and $v\in V$, let $\rho_{v,k}:=B_v(t_{k+1})-B_v(\tau_k)$ denote the residual-drain busy time of activity $v$ in frame $k$, and let $\widehat K_{v,\ell}:=\{k\in K_\ell:\rho_{v,k}>0\}$ collect the frames in $K_\ell$ at whose cutoff $\tau_k$ activity $v$ has an ongoing task. Denoting that task's sample index by $j(v,k)$, we have $\rho_{v,k}\le\sigma_{v,j(v,k)}$, and the indices $j(v,k)$ are distinct across $k\in\widehat K_{v,\ell}$ because every ongoing task at $\tau_k$ finishes by $t_{k+1}$ with no new starts on $[\tau_k,t_{k+1})$. By~\eqref{eq:s2-index-bound}, the index set $A_{v,\ell}:=\{j(v,k):k\in\widehat K_{v,\ell}\}$ satisfies
\[
A_{v,\ell}\subseteq\{1,\ldots,\lfloor Cr_\ell\rfloor\},
\qquad
|A_{v,\ell}|=|\widehat K_{v,\ell}|\le |K_\ell|\le\lfloor 1+2\delta\gamma^{-\alpha}r_\ell^{1-\alpha}\rfloor=o(r_\ell).
\]
Applying Lemma~\ref{lem:s2-selection} to $\{\sigma_{v,j}\}_{j\ge 1}$ gives
\begin{equation}
\label{eq:s2-residual-busy-bound}
\sum_{k\in K_\ell}\rho_{v,k}
\le
\sum_{j\in A_{v,\ell}}\sigma_{v,j}
=o(r_\ell),
\qquad v\in V.
\end{equation}
Because no new tasks start during $[\tau_k,t_{k+1})$ and each ongoing task runs continuously to completion, the residual-drain duration $\Delta_k=t_{k+1}-\tau_k$ equals $\max_{v\in V}\rho_{v,k}\le\sum_{v\in V}\rho_{v,k}$. Summing over $k\in K_\ell$, interchanging the order of summation, and applying~\eqref{eq:s2-residual-busy-bound} across the finite set $V$ prove part~\textnormal{(i)}:
\[
\sum_{k\in K_\ell}\Delta_k
\le
\sum_{v\in V}\sum_{k\in K_\ell}\rho_{v,k}
=o(r_\ell).
\]

Next, we prove part~\textnormal{(ii)}. Because the review frames $[t_k,t_{k+1})$ ($k\ge 0$) partition $[0,\infty)$, let $k_\ell^-$ and $k_\ell^+$ denote the unique indices of the frames containing the endpoints $r_\ell(t-\delta)$ and $r_\ell(t+\delta)$ of $J_\ell$, respectively. Either boundary frame $k\in\{k_\ell^-,k_\ell^+\}$ starts at $t_k\le r_\ell(t+\delta)$, so~\eqref{eq:s2-hk-uniform} and~\eqref{eq:s2-index-bound} apply directly. By~\eqref{eq:s2-index-bound} and the maximal-sample bound in Lemma~\ref{lem:s2-selection},
\[
\Delta_k
=\max_{v\in V}\rho_{v,k}
\le
\sum_{v\in V}\max_{1\le j\le Cr_\ell}\sigma_{v,j}
=o(r_\ell),
\]
and combining this with $h_k=o(r_\ell)$ from~\eqref{eq:s2-hk-uniform} gives $t_{k+1}-t_k=h_k+\Delta_k=o(r_\ell)$ for both $k_\ell^-$ and $k_\ell^+$.

Finally, we establish the nominal-interval coverage of $J_\ell$. Comparing the window $J_\ell$ (of length $2\delta r_\ell$) with the union of frames $\bigcup_{k\in K_\ell}[t_k,t_{k+1})$ starting in $J_\ell$, the two sets can differ only at the ends: $J_\ell$ may include part of the left boundary frame $[t_{k_\ell^-},t_{k_\ell^-+1})$, while $\bigcup_{k\in K_\ell}[t_k,t_{k+1})$ may spill past $J_\ell$ only within the right boundary frame $[t_{k_\ell^+},t_{k_\ell^++1})$. By part~\textnormal{(ii)}, both boundary frames have length $o(r_\ell)$, so
\[
\Biggl|\sum_{k\in K_\ell}(t_{k+1}-t_k)-2\delta r_\ell\Biggr|
\le
\bigl(t_{k_\ell^-+1}-t_{k_\ell^-}\bigr)+\bigl(t_{k_\ell^++1}-t_{k_\ell^+}\bigr)
=o(r_\ell).
\]
Since $t_{k+1}-t_k=h_k+\Delta_k$ and $\sum_{k\in K_\ell}\Delta_k=o(r_\ell)$ by part~\textnormal{(i)}, subtracting the drain times gives
\begin{equation}
\label{eq:s2-nominal-sum}
\sum_{k\in K_\ell}h_k=2\delta r_\ell+o(r_\ell).
\end{equation}

Moreover, every frame $k\in K_\ell\setminus\{k_\ell^+\}$ satisfies
$r_\ell(t-\delta)\le t_k\le r_\ell(t+\delta)$ and $k<k_\ell^+$, so
$\tau_k\le t_{k+1}\le t_{k_\ell^+}\le r_\ell(t+\delta)$ and hence
$[t_k,\tau_k)\subset J_\ell$. Because the nominal intervals $[t_k,\tau_k)$ are
pairwise disjoint with length $h_k$, we obtain
\[
\sum_{k\in K_\ell}h_k - h_{k_\ell^+}
\le
\sum_{k\in K_\ell\setminus\{k_\ell^+\}}h_k
\le
\sum_{k:\,[t_k,\tau_k)\subset J_\ell}h_k
\le
2\delta r_\ell.
\]
Substituting~\eqref{eq:s2-nominal-sum} and $h_{k_\ell^+}=o(r_\ell)$
from~\eqref{eq:s2-hk-uniform} shows that the complete nominal intervals in
$J_\ell$ have combined length $2\delta r_\ell-o(r_\ell)$.
\hfill $\blacksquare$

\medskip

\noindent
{\bf Proof of Lemma~\ref{lem:s2-mw-identity}:}
Fix a sample path on which Lemmas~\ref{lem:s2-fluid-characterization}
and~\ref{lem:s2-residual-control} hold, consider a fluid limit
$(\vec{\bar Q}^{r_\ell},\vec{\bar B}^{r_\ell})\to(\vec{q},\vec{b})$ u.o.c., and fix a regular time
$t>0$ with $\vec{q}(t)\ne \vec{0}$.
Let
\[
P:=\{v\in V:q_v(t)>0\}
\qquad\text{and}\qquad
M^*:=\argmax_{I\in\mathcal I}W_I(\vec{q}(t))
\]
denote the set of activities with strictly positive fluid queues at time $t$ and
the set of configurations attaining $W^*(\vec{q}(t))$. Because $\vec{q}(t)\ne \vec{0}$ and the
sets $V$ and $\mathcal I$ are finite, $P$ is nonempty with
$\min_{v\in P}q_v(t)>0$, and whenever $M^*\ne\mathcal I$, optimal configurations
beat suboptimal ones by a strictly positive gap at time $t$. By continuity of
$\vec{q}$ and linearity of each $W_I$, we can choose $\eta>0$ and $\delta_0\in(0,t/2)$
small enough that Lemma~\ref{lem:s2-residual-control} holds for every
$\delta\in(0,\delta_0)$ and, throughout $[t-\delta_0,t+\delta_0]$,
\[
q_v(s)\ge 2\eta \quad (v\in P)
\qquad\text{and}\qquad
W_I(\vec{q}(s))\ge W_J(\vec{q}(s))+2\eta
\quad (I\in M^*,\ J\notin M^*).
\]

Fix $\delta\in(0,\delta_0)$, set $J_\ell=[r_\ell(t-\delta),\,r_\ell(t+\delta)]$,
and let $\mathcal C_\ell:=\{k\ge 0:[t_k,\tau_k)\subset J_\ell\}$ collect the
frames whose nominal intervals lie completely inside $J_\ell$. Since
$h_k\ge T_0>0$, every $k\in\mathcal C_\ell$ has
$t_k\in[t_k,\tau_k)\subset J_\ell$, and every $\theta\in[t_k,\tau_k)$ satisfies
$\theta/r_\ell\in[t-\delta,t+\delta]\subset[t-\delta_0,t+\delta_0]$. By uniform
convergence $\vec{\bar Q}^{r_\ell}\to \vec{q}$ on $[t-\delta,t+\delta]$ and linearity of
each $W_I$, for all sufficiently large $\ell$ and all
$s\in[t-\delta,t+\delta]$,
\[
\bar Q_v^{r_\ell}(s)\ge\eta \quad (v\in P)
\qquad\text{and}\qquad
W_I\bigl(\vec{\bar Q}^{r_\ell}(s)\bigr)\ge W_J\bigl(\vec{\bar Q}^{r_\ell}(s)\bigr)+\eta
\quad (I\in M^*,\ J\notin M^*).
\]
Evaluating these two bounds at $s=\theta/r_\ell$ ($\theta\in[t_k,\tau_k)$) and
$s=t_k/r_\ell$, respectively, and multiplying by $r_\ell>0$ via
$\vec{Q}(\theta)=r_\ell\vec{\bar Q}^{r_\ell}(\theta/r_\ell)$ give, for every
$k\in\mathcal C_\ell$,
\[
Q_v(\theta)\ge\eta r_\ell>0
\quad (v\in P,\ \theta\in[t_k,\tau_k))
\qquad\text{and}\qquad
W_I(\vec{Q}(t_k))\ge W_J(\vec{Q}(t_k))+\eta r_\ell
\quad (I\in M^*,\ J\notin M^*).
\]
Hence every activity $v\in P$ remains nonempty throughout $[t_k,\tau_k)$, and
the MaxWeight choice at $t_k$ satisfies $I_k\in M^*$.

Because all resources are free at $t_k$ and policy $\pi_1$ immediately starts a
waiting task whenever an activity in $I_k$ is idle during $[t_k,\tau_k)$, every
selected activity $v\in P\cap I_k$ works continuously across $[t_k,\tau_k)$,
whereas unselected activities $v\notin I_k$ do not run:
\[
B_v(\tau_k)-B_v(t_k)=h_k\quad (v\in P\cap I_k),
\qquad
B_v(\tau_k)-B_v(t_k)=0\quad (v\in P\setminus I_k).
\]
Since $q_v(t)=0$ for $v\notin P$ and $I_k\in M^*$, weighting by $q_v(t)/m_v$
and summing over $v\in V$ yields, for every $k\in\mathcal C_\ell$,
\begin{equation}
\label{eq:s2-per-frame-mw}
\sum_{v\in V}\frac{q_v(t)}{m_v}\bigl[B_v(\tau_k)-B_v(t_k)\bigr]
=
h_k\sum_{v\in P\cap I_k}\frac{q_v(t)}{m_v}
=
h_k\sum_{v\in I_k}\frac{q_v(t)}{m_v}
=
h_k W_{I_k}(\vec{q}(t))
=
h_k W^*(\vec{q}(t)).
\end{equation}

Next, since $h_k\ge T_0>0$ for all $k\ge 0$, the set $\mathcal C_\ell$ is
finite, and each $[t_k,\tau_k)$ ($k\in\mathcal C_\ell$) is a half-open
subinterval of $[r_\ell(t-\delta),\,r_\ell(t+\delta))$. Removing these pairwise
disjoint half-open subintervals from $[r_\ell(t-\delta),\,r_\ell(t+\delta))$
leaves finitely many disjoint half-open subintervals whose lengths sum to
\[
2\delta r_\ell-\sum_{k\in\mathcal C_\ell}h_k
=o(r_\ell)
\]
by Lemma~\ref{lem:s2-residual-control}. Because at most one task is served at
activity $v$ at any time, $B_v$ satisfies $0\le B_v(b)-B_v(a)\le b-a$ on every
subinterval $[a,b)$. Summing the increments of $B_v$ across the resulting finite
partition of $[r_\ell(t-\delta),\,r_\ell(t+\delta))$ therefore yields
\begin{equation}
\label{eq:s2-window-busy-diff}
0\le
B_v\bigl(r_\ell(t+\delta)\bigr)-B_v\bigl(r_\ell(t-\delta)\bigr)
-
\sum_{k\in\mathcal C_\ell}\bigl[B_v(\tau_k)-B_v(t_k)\bigr]
\le
2\delta r_\ell-\sum_{k\in\mathcal C_\ell}h_k
=o(r_\ell),
\qquad v\in V.
\end{equation}

Finally, weighting~\eqref{eq:s2-window-busy-diff} by $q_v(t)/m_v$, summing over
$v\in V$, and substituting~\eqref{eq:s2-per-frame-mw} and
$\sum_{k\in\mathcal C_\ell}h_k=2\delta r_\ell-o(r_\ell)$ yield
\[
\sum_{v\in V}\frac{q_v(t)}{m_v}
\Bigl[B_v\bigl(r_\ell(t+\delta)\bigr)-B_v\bigl(r_\ell(t-\delta)\bigr)\Bigr]
=
W^*(\vec{q}(t))\sum_{k\in\mathcal C_\ell}h_k+o(r_\ell)
=
2\delta r_\ell W^*(\vec{q}(t))+o(r_\ell).
\]
Dividing by $2\delta r_\ell$ and letting $\ell\to\infty$ via
$\bar B_v^{r_\ell}(t\pm\delta)=B_v\bigl(r_\ell(t\pm\delta)\bigr)/r_\ell\to b_v(t\pm\delta)$
yields
\[
\sum_{v\in V}\frac{q_v(t)}{m_v}
\frac{b_v(t+\delta)-b_v(t-\delta)}{2\delta}
=
W^*(\vec{q}(t)).
\]
Letting $\delta\downarrow 0$ at the regular time $t$ gives
$\sum_{v\in V}\frac{q_v(t)}{m_v}\dot b_v(t)=W^*(\vec{q}(t))$.
\hfill $\blacksquare$

%%%%%%%%%%%%%%%%%%%%%%%%%%%%%%%%%%%%%%%%%%%%%%%%%%%%%%%%%%%%%%%%%%%%
\section{Proofs of the Results in Section~\ref{sec:scenario3}}
\label{app:scenario3-proof}
We first verify that policy $\pi_2$ belongs to $\Pi_2$ and generates
well-defined review epochs $0=t_0<t_1<t_2<\cdots$ with $t_k\to\infty$ almost
surely. Because $(v_1,\ldots,v_n)$ is a topological ordering of $G=(V,A)$,
every predecessor of $v_j$ in $G$ lies in $\{v_1,\ldots,v_{j-1}\}$. Under
sequential activity routing, a job enters the executable state queue $U_j$ only
after completing $v_1,\ldots,v_{j-1}$, so all precedence constraints in $A$ are
satisfied whenever a task starts. For resource feasibility, all resources are
idle at each review epoch $t_k$, and no new activity outside $I_k$ starts
during $[t_k,t_{k+1})$. Because any subset of an independent set in
$\mathcal I$ also belongs to $\mathcal I$, both the pruned configuration
$I_k\subseteq J_k\in\mathcal I$ and the set of active activities at every
instant in $[t_k,t_{k+1})$ (which is always a subset of $I_k$) belong to
$\mathcal I$. Since started tasks run nonpreemptively to completion and
decisions depend only on observed queue counts, we have $\pi_2\in\Pi_2$.

Moreover, summing the tandem equations~\eqref{eq:s3-chain-0}--\eqref{eq:s3-chain-i}
gives $\sum_{j=1}^n U_j(t)=Q_{v_n}(t)=N(t)-D_{v_n}(t)\le N(t)$, so the frame
backlog satisfies $L_k=\sum_{j=1}^n U_j(t_k)\le N(t_k)$ at every review epoch
$t_k$. Because at most one task per activity is ongoing at $\tau_k=t_k+h_k$,
the inductive argument in the proof of Lemma~\ref{lem:s2-fluid-characterization}
directly yields $0=t_0<t_1<t_2<\cdots$ and $t_k\ge kT_0\to\infty$ almost surely.

\medskip

\noindent
{\bf Proof of Lemma~\ref{lem:s3-fluid-characterization}:}
Under policy $\pi_2$, admissions follow $N(t)$ and each activity $v_j$
($j=1,\ldots,n$) serves at most one task at a time nonpreemptively in FCFS
order, so $D_{v_j}(t)$ still equals the service-renewal count
$\nu_{v_j}(B_{v_j}(t))$ from the proof of Lemma~\ref{lem:s1-completion}, and
both FLLNs in~\eqref{eq:p0-prelimit-fllns} remain valid almost surely. Fix a
sample path on which~\eqref{eq:p0-prelimit-fllns} holds.

For any sequence $r_\ell\to\infty$, each scaled busy-time process
$\bar B_{v_j}^{r_\ell}$ starts at zero and is nondecreasing and $1$-Lipschitz.
As in the proof of Lemma~\ref{lem:s2-fluid-characterization}, Arzel\`a--Ascoli
diagonalization yields a subsequence $\{r'_m\}_{m\ge 1}$ along which
$\vec{\bar B}^{r'_m}\to \vec{b}$ u.o.c., with $\vec{b}(0)=\vec{0}$ and the same
monotonicity and Lipschitz constant. By~\eqref{eq:p0-prelimit-fllns},
$N(r'_m t)/r'_m\to\lambda t$ and
$D_{v_j}(r'_m t)/r'_m\to b_{v_j}(t)/m_{v_j}$ u.o.c. Passing to the limit in
the scaled tandem equations~\eqref{eq:s3-chain-0}--\eqref{eq:s3-chain-i},
\[
\bar U_1^{r'_m}(t)=\frac{N(r'_m t)}{r'_m}-\frac{D_{v_1}(r'_m t)}{r'_m},
\qquad
\bar U_j^{r'_m}(t)=\frac{D_{v_{j-1}}(r'_m t)}{r'_m}-\frac{D_{v_j}(r'_m t)}{r'_m}
\quad (j=2,\ldots,n),
\]
gives $\vec{\bar U}^{r'_m}\to \vec{u}$ u.o.c.\ along the same subsequence, where $\vec{u}$
satisfies~\eqref{eq:s3-fluid-0}--\eqref{eq:s3-fluid-i}. Nonnegativity of
$\bar U_j^{r'_m}$ gives $u_j\ge 0$. The tandem balances give
$u_j(0)=0$ and Lipschitz continuity of each
$u_j$.
\hfill $\blacksquare$

\medskip

\noindent
{\bf Proof of Lemma~\ref{prop:s3-fluid-pressure-identities}:}
Fix a sample path on which $0=t_0<t_1<\cdots$ with $t_k\to\infty$,
\eqref{eq:p0-prelimit-fllns} holds, and Lemma~\ref{lem:s2-selection} holds for
$\{\sigma_{v_j,i}\}_{i\ge 1}$ for every $j=1,\ldots,n$. 
Consider any fluid limit $(\vec{u},\vec{b})$ attained along a scaling sequence $r_\ell\to\infty$,
so $(\vec{\bar U}^{r_\ell},\vec{\bar B}^{r_\ell})\to(\vec{u},\vec{b})$ u.o.c. Fix any time $t>0$ with $\vec{u}(t)\ne \vec{0}$. On the one hand,
$\sum_{j=1}^n u_j(t)>0$ and $\vec{\bar U}^{r_\ell}\to \vec{u}$ u.o.c.\ ensure a linear
backlog lower bound $L_k=r_\ell\sum_{j=1}^n\bar U_j^{r_\ell}(t_k/r_\ell)=\Theta(r_\ell)$
on frames starting near $r_\ell t$; on the other hand, $L_k\le N(t_k)$, and at
most one task per activity $v_j$ is ongoing at $\tau_k$, with sample index
$D_{v_j}(\tau_k)+1\le N(\tau_k)+1$. Applying the proof of Lemma~\ref{lem:s2-residual-control} to
$(\vec{\bar U}^{r_\ell},\vec{u})$
therefore yields $\delta_0\in(0,t/2)$ such that for every
$\delta\in(0,\delta_0)$, letting $J_\ell:=[r_\ell(t-\delta),\,r_\ell(t+\delta)]$
and $\mathcal C_\ell:=\{k\ge 0:[t_k,\tau_k)\subset J_\ell\}$, the complete
nominal intervals in $J_\ell$ satisfy
\begin{equation}
\label{eq:s3-nominal-sum}
\sum_{k\in\mathcal C_\ell}h_k=2\delta r_\ell-o(r_\ell).
\end{equation}
Since $h_k\ge T_0>0$, the set $\mathcal C_\ell$ is finite, and removing the
pairwise disjoint half-open subintervals $\{[t_k,\tau_k):k\in\mathcal C_\ell\}$
from $[r_\ell(t-\delta),\,r_\ell(t+\delta))$ leaves finitely many disjoint
half-open subintervals whose lengths sum to
$2\delta r_\ell-\sum_{k\in\mathcal C_\ell}h_k=o(r_\ell)$. Because
$0\le B_{v_j}(b)-B_{v_j}(a)\le b-a$ on every subinterval $[a,b)$, summing the
increments of $B_{v_j}$ across this finite partition of
$[r_\ell(t-\delta),\,r_\ell(t+\delta))$ as in~\eqref{eq:s2-window-busy-diff}
implies that, for every $j=1,\ldots,n$,
\begin{equation}
\label{eq:s3-window-busy-diff}
0\le
B_{v_j}\bigl(r_\ell(t+\delta)\bigr)-B_{v_j}\bigl(r_\ell(t-\delta)\bigr)
-
\sum_{k\in\mathcal C_\ell}\bigl[B_{v_j}(\tau_k)-B_{v_j}(t_k)\bigr]
\le
2\delta r_\ell-\sum_{k\in\mathcal C_\ell}h_k
=o(r_\ell).
\end{equation}

We first show~\eqref{eq:s3-fluid-positive-pressure}.
Fix a regular time $t>0$ with $\vec{u}(t)\ne \vec{0}$, recalling the convention $U_{n+1}(s)\equiv 0$, $\bar U_{n+1}^r(s)\equiv 0$, and $u_{n+1}(s)\equiv 0$.
For
each configuration $I\in\mathcal I$, let
$w_I^{\mathrm P}(\vec{u}):=\sum_{j:v_j\in I}p_j(\vec{u})/m_{v_j}$ denote its
pressure-weighted completion rate (so
$W^{\mathrm P}(\vec{u})=\max_{I\in\mathcal I}w_I^{\mathrm P}(\vec{u})$), and define
\[
P:=\{j\in\{1,\ldots,n\}:p_j(\vec{u}(t))>0\}
\qquad\text{and}\qquad
M^*:=\argmax_{I\in\mathcal I}w_I^{\mathrm P}(\vec{u}(t))
\]
as the set of stages with strictly positive fluid pressure at time $t$ and the
set of configurations attaining $W^{\mathrm P}(\vec{u}(t))$, respectively. Because
$\vec{u}(t)\ne \vec{0}$ and $u_{n+1}(t)=0$, the set $P$ is nonempty (otherwise
$0\le u_1(t)\le u_2(t)\le\cdots\le u_{n+1}(t)=0$, forcing $\vec{u}(t)=\vec{0}$), and
whenever $M^*\ne\mathcal I$, optimal configurations beat suboptimal ones by a
strictly positive gap at time $t$. Let $\delta_0\in(0,t/2)$ be the radius
established above so that~\eqref{eq:s3-nominal-sum}
and~\eqref{eq:s3-window-busy-diff} hold for every $\delta\in(0,\delta_0)$.
Because $\vec{u}$ is continuous, each $w_I^{\mathrm P}$ is Lipschitz continuous (as
$|a^+-b^+|\le |a-b|$), and $\mathcal I$ is finite, there exist $\eta_1>0$ and
$\delta_1\in(0,\delta_0]$ such that throughout $[t-\delta_1,t+\delta_1]$,
\[
u_j(s)-u_{j+1}(s)\ge 2\eta_1\quad (j\in P)
\qquad\text{and}\qquad
w_I^{\mathrm P}(\vec{u}(s))\ge w_J^{\mathrm P}(\vec{u}(s))+2\eta_1
\quad (I\in M^*,\ J\notin M^*).
\]

Fix $\delta\in(0,\delta_1)$. Since $h_k\ge T_0>0$, every $k\in\mathcal C_\ell$
has $t_k\in[t_k,\tau_k)\subset J_\ell$, and every $\theta\in[t_k,\tau_k)$
satisfies $\theta/r_\ell\in[t-\delta,t+\delta]\subset[t-\delta_1,t+\delta_1]$.
By uniform convergence $\vec{\bar U}^{r_\ell}\to \vec{u}$ on $[t-\delta,t+\delta]$ and
Lipschitz continuity of each $w_I^{\mathrm P}$, for all sufficiently large
$\ell$ and all $s\in[t-\delta,t+\delta]$,
\begin{align*}
\bar U_j^{r_\ell}(s)-\bar U_{j+1}^{r_\ell}(s) &\ge \eta_1
\qquad (j\in P),\\
w_I^{\mathrm P}\bigl(\vec{\bar U}^{r_\ell}(s)\bigr) &\ge w_J^{\mathrm P}\bigl(\vec{\bar U}^{r_\ell}(s)\bigr)+\eta_1
\qquad (I\in M^*,\ J\notin M^*).
\end{align*}
Evaluating these two bounds at $s=\theta/r_\ell$ ($\theta\in[t_k,\tau_k)$) and
$s=t_k/r_\ell$, respectively, and multiplying by $r_\ell>0$ using
$U_{j+1}(\theta)\ge 0$ and positive homogeneity
$w_I^{\mathrm P}(\vec{U}(t_k))=r_\ell w_I^{\mathrm P}(\vec{\bar U}^{r_\ell}(t_k/r_\ell))$
give, for every $k\in\mathcal C_\ell$,
\begin{align*}
U_j(\theta) &\ge U_j(\theta)-U_{j+1}(\theta)\ge\eta_1 r_\ell>0
\qquad (j\in P,\ \theta\in[t_k,\tau_k)),\\
w_I^{\mathrm P}(\vec{U}(t_k)) &\ge w_J^{\mathrm P}(\vec{U}(t_k))+\eta_1 r_\ell
\qquad (I\in M^*,\ J\notin M^*).
\end{align*}
The first inequality ensures that $U_j$ remains nonempty throughout
$[t_k,\tau_k)$ for every $j\in P$; moreover, setting $\theta=t_k$ gives
$p_j(\vec{U}(t_k))=(U_j(t_k)-U_{j+1}(t_k))^+\ge\eta_1 r_\ell>0$ for every $j\in P$,
so zero-pressure pruning $I_k=\{v_j\in J_k:p_j(\vec{U}(t_k))>0\}$ retains every stage
$j\in P$ selected in $J_k$ (i.e., $v_j\in I_k\Longleftrightarrow v_j\in J_k$
for all $j\in P$). Meanwhile, the second inequality ensures $J_k\in M^*$.

Because all resources are free at $t_k$ and policy $\pi_2$ immediately starts a
waiting task whenever an activity in $I_k$ is idle during $[t_k,\tau_k)$, every
activity $v_j\in I_k$ with $j\in P$ works continuously across $[t_k,\tau_k)$,
whereas activities $v_j\notin I_k$ do not run:
\[
B_{v_j}(\tau_k)-B_{v_j}(t_k)=h_k\quad (j\in P,\ v_j\in I_k),
\qquad
B_{v_j}(\tau_k)-B_{v_j}(t_k)=0\quad (j\in P,\ v_j\notin I_k).
\]
Using $p_j(\vec{u}(t))=0$ for $j\notin P$, the equivalence
$v_j\in I_k\Longleftrightarrow v_j\in J_k$ on $P$, and $J_k\in M^*$, weighting
by $p_j(\vec{u}(t))/m_{v_j}$ and summing over $j=1,\ldots,n$ gives, for every
$k\in\mathcal C_\ell$,
\begin{align*}
\sum_{j=1}^n\frac{p_j(\vec{u}(t))}{m_{v_j}}
\bigl[B_{v_j}(\tau_k)-B_{v_j}(t_k)\bigr]
&=
h_k\sum_{j\in P:\,v_j\in I_k}\frac{p_j(\vec{u}(t))}{m_{v_j}}
=
h_k\sum_{j\in P:\,v_j\in J_k}\frac{p_j(\vec{u}(t))}{m_{v_j}} \\
&=
h_k\sum_{j:\,v_j\in J_k}\frac{p_j(\vec{u}(t))}{m_{v_j}}
=
h_k w_{J_k}^{\mathrm P}(\vec{u}(t))
=
h_k W^{\mathrm P}(\vec{u}(t)).
\end{align*}
Weighting~\eqref{eq:s3-window-busy-diff} by $p_j(\vec{u}(t))/m_{v_j}\ge 0$, summing
over $j=1,\ldots,n$, and substituting the per-frame identity above together
with~\eqref{eq:s3-nominal-sum} yield
\[
\sum_{j=1}^n\frac{p_j(\vec{u}(t))}{m_{v_j}}
\Bigl[B_{v_j}\bigl(r_\ell(t+\delta)\bigr)-B_{v_j}\bigl(r_\ell(t-\delta)\bigr)\Bigr]
=
W^{\mathrm P}(\vec{u}(t))\sum_{k\in\mathcal C_\ell}h_k+o(r_\ell)
=
2\delta r_\ell W^{\mathrm P}(\vec{u}(t))+o(r_\ell).
\]
Dividing by $2\delta r_\ell$ and letting $\ell\to\infty$ via
$\bar B_{v_j}^{r_\ell}(t\pm\delta)=B_{v_j}\bigl(r_\ell(t\pm\delta)\bigr)/r_\ell\to b_{v_j}(t\pm\delta)$
yields
\[
\sum_{j=1}^n\frac{p_j(\vec{u}(t))}{m_{v_j}}
\frac{b_{v_j}(t+\delta)-b_{v_j}(t-\delta)}{2\delta}
=
W^{\mathrm P}(\vec{u}(t)).
\]
Letting $\delta\downarrow 0$ at the regular time $t$
establishes~\eqref{eq:s3-fluid-positive-pressure}.

We now prove~\eqref{eq:s3-fluid-signed-pressure}.
Fix a regular time $t>0$, and suppose first that $u_j(t)<u_{j+1}(t)$ for some
$j\in\{1,\ldots,n\}$. Since $u_n(t)\ge 0=u_{n+1}(t)$, this requires $j\le n-1$
and $u_{j+1}(t)>u_j(t)\ge 0$, so $\vec{u}(t)\ne \vec{0}$ and the window
bound~\eqref{eq:s3-window-busy-diff} holds for every $\delta\in(0,\delta_0)$ for
the radius $\delta_0\in(0,t/2)$ established above. By continuity of $\vec{u}$, there
exist $\eta_2>0$ and $\delta_2\in(0,\delta_0]$ such that
$u_j(s)-u_{j+1}(s)\le -2\eta_2$ for all $s\in[t-\delta_2,t+\delta_2]$. Fix
$\delta\in(0,\delta_2)$. Since $h_k\ge T_0>0$, every frame $k\in\mathcal C_\ell$
has $t_k\in[t_k,\tau_k)\subset J_\ell$ and hence
$t_k/r_\ell\in[t-\delta,t+\delta]\subset[t-\delta_2,t+\delta_2]$. By uniform
convergence $\vec{\bar U}^{r_\ell}\to \vec{u}$ on $[t-\delta,t+\delta]$, for all
sufficiently large $\ell$ we have
$\bar U_j^{r_\ell}(s)-\bar U_{j+1}^{r_\ell}(s)\le -\eta_2$ across
$s\in[t-\delta,t+\delta]$, so every $k\in\mathcal C_\ell$ satisfies
\[
U_j(t_k)-U_{j+1}(t_k)
=
r_\ell\bigl[\bar U_j^{r_\ell}(t_k/r_\ell)-\bar U_{j+1}^{r_\ell}(t_k/r_\ell)\bigr]
\le -\eta_2 r_\ell<0.
\]
Hence $p_j(\vec{U}(t_k))=(U_j(t_k)-U_{j+1}(t_k))^+=0$, and zero-pressure pruning
under $\pi_2$ excludes $v_j$ from $I_k$. Since all resources are idle at $t_k$
and $v_j\notin I_k$, activity $v_j$ never runs during $[t_k,\tau_k)$, giving
$B_{v_j}(\tau_k)-B_{v_j}(t_k)=0$ for every $k\in\mathcal C_\ell$. Substituting
this into~\eqref{eq:s3-window-busy-diff} yields
$0\le B_{v_j}\bigl(r_\ell(t+\delta)\bigr)-B_{v_j}\bigl(r_\ell(t-\delta)\bigr)\le 2\delta r_\ell-\sum_{k\in\mathcal C_\ell}h_k=o(r_\ell)$.
Dividing by $2\delta r_\ell$ and letting $\ell\to\infty$ via
$\bar B_{v_j}^{r_\ell}(t\pm\delta)\to b_{v_j}(t\pm\delta)$ gives
$\bigl[b_{v_j}(t+\delta)-b_{v_j}(t-\delta)\bigr]/(2\delta)=0$, and letting
$\delta\downarrow 0$ at the regular time $t$ yields $\dot b_{v_j}(t)=0$.

Finally, let $t>0$ be any regular time with $\vec{u}(t)\ne \vec{0}$. For each
$j\in\{1,\ldots,n\}$, if $u_j(t)\ge u_{j+1}(t)$, then
$u_j(t)-u_{j+1}(t)=p_j(\vec{u}(t))$; if $u_j(t)<u_{j+1}(t)$, then
$\dot b_{v_j}(t)=0=p_j(\vec{u}(t))$. In both cases,
\[
\bigl(u_j(t)-u_{j+1}(t)\bigr)\dot b_{v_j}(t)=p_j(\vec{u}(t))\dot b_{v_j}(t),
\qquad j=1,\ldots,n.
\]
Dividing each identity by $m_{v_j}$, summing over $j=1,\ldots,n$,
and applying~\eqref{eq:s3-fluid-positive-pressure}
establishes~\eqref{eq:s3-fluid-signed-pressure}.
\hfill $\blacksquare$

\section{Extension to Multiple Copies of Resources}
\label{sec:multiple-copies}

We now relax the single-copy assumption~\eqref{eq:one-copy-per-resource} and
allow each resource $w\in W$ to have $N_w\ge 1$ interchangeable copies,
collected in the vector $\vec N:=(N_w)_{w\in W}$.
With multiple copies, several tasks of the same activity can be processed in
parallel, so a resource-feasible configuration now specifies how many parallel
service slots are allocated to each activity. We show that for the general
stochastic process with multiple resource copies, stochastic process capacity
continues to equal the corresponding deterministic capacity benchmark.

\subsection{Multi-Copy Model and Capacity Benchmark}
\label{subsec:mc-model}

Let $\mathcal P^D(\vec N)$ and $\mathcal P^S(\vec N)$ denote the deterministic
and stochastic processes under the resource-multiplicity vector $\vec N$,
retaining all other primitives from
Sections~\ref{sec:deterministic-preliminaries}
and~\ref{sec:model-pathwise-capacity}. Because each task at activity $v\in V$
simultaneously occupies one copy of every resource in $W_v$, at most
$\bar c_v:=\min_{w\in W_v}N_w$ tasks of activity $v$ can run in parallel. A
configuration is now a vector $\vec c=(c_v)_{v\in V}\in\mathbb Z_{\ge 0}^V$
specifying the number of parallel service slots $c_v$ allocated to each
activity $v\in V$. Since copies of each resource are interchangeable, $\vec c$
is resource-feasible if and only if the total number of allocated slots using
resource $w$ does not exceed $N_w$ for any $w\in W$:
\[
\widetilde{\mathcal I}(\vec N)
:=
\left\{
\vec c\in\mathbb Z_{\ge 0}^V:
\sum_{v\in V:w\in W_v}c_v\le N_w,\quad w\in W
\right\}.
\]
The set $\widetilde{\mathcal I}(\vec N)$ is finite, includes the all-zero
vector (representing complete idleness), and remains feasible whenever any slot
allocation $c_v$ is reduced.

As in Section~\ref{sec:deterministic-benchmark}, let
$\Delta_{\widetilde{\mathcal I}(\vec N)}:=\{\vec x=(x_{\vec c})_{\vec c\in\widetilde{\mathcal I}(\vec N)}:x_{\vec c}\ge0,\ \sum_{\vec c\in\widetilde{\mathcal I}(\vec N)}x_{\vec c}=1\}$
denote the simplex of time-sharing vectors over
$\widetilde{\mathcal I}(\vec N)$. Under a time-sharing allocation
$\vec x\in\Delta_{\widetilde{\mathcal I}(\vec N)}$, activity $v$ receives an
average of $\sum_{\vec c\in\widetilde{\mathcal I}(\vec N)}x_{\vec c}c_v$
parallel service slots, yielding the effective completion rate
\[
s_v^{\vec N}(\vec x)
:=
\sum_{\vec c\in\widetilde{\mathcal I}(\vec N)}
x_{\vec c}\frac{c_v}{m_v},
\qquad v\in V.
\]
Replacing $\Delta_{\mathcal I}$ and $s_v(\vec x)$ in the linear
program~\eqref{Primal-LP} with $\Delta_{\widetilde{\mathcal I}(\vec N)}$ and
$s_v^{\vec N}(\vec x)$ gives the deterministic capacity benchmark:
\begin{equation}
\mu\bigl(\mathcal P^D(\vec N)\bigr)
:=
\max_{\vec x\in\Delta_{\widetilde{\mathcal I}(\vec N)}}
\min_{v\in V}
s_v^{\vec N}(\vec x).
\label{eq:mc-benchmark}
\end{equation}

In the stochastic process $\mathcal P^S(\vec N)$, let $I_{j,v}^\pi(t)\in\{0,1\}$
indicate whether the activity-$v$ task of job $j$ is in service at time
$t$ under a policy $\pi$. With multiple resource copies, the sum
$Y_v^\pi(t):=\sum_{j\ge1}I_{j,v}^\pi(t)$ counts the number of activity-$v$
tasks being processed in parallel at time $t$. Resource feasibility requires that $\bigl(Y_v^\pi(t)\bigr)_{v\in V}\in\widetilde{\mathcal I}(\vec N)$ at almost every time $t\ge0$.
Because at most $\bar c_v$ tasks can run in parallel at activity $v$, the
cumulative processing effort $B_v^\pi(t)=\int_0^t Y_v^\pi(s)\,ds$
grows at rate at most $\bar c_v$, satisfying
$0\le B_v^\pi(t)-B_v^\pi(s)\le\bar c_v(t-s)$ for all $0\le s\le t$.
Moreover, generalizing the preemptive-resume rule in
Section~\ref{sec:stochastic-capacity}, when $\mathcal Z=0$, any interrupted
task at activity $v$ must be resumed before a new task at activity $v$ can
start; consequently, at most $\bar c_v$ tasks at activity $v$ can be started
and not yet completed (whether active or suspended) at any time. Let
$\Pi(\vec N)$ denote the resulting class of admissible policies for
$\mathcal P^S(\vec N)$, with capacity
\[
\mu\bigl(\mathcal P^S(\vec N)\bigr):=\sup_{\pi\in\Pi(\vec N)}r^\pi.
\]

\subsection{Scheduling Policy and Capacity Characterization}
\label{subsec:mc-policies}

Because any nonpreemptive policy remains admissible when preemption is allowed
($\mathcal Z=0$) and an unconstrained activity set is simply the special case
$A=\emptyset$, it suffices to construct a policy for the most constrained
setting: nonpreemptive service ($\mathcal Z=1$) with an arbitrary precedence
DAG $G=(V,A)$.

To achieve any target throughput rate $0\le\lambda\le\mu\bigl(\mathcal P^D(\vec N)\bigr)$,
we admit jobs according to the renewal process $N^\lambda(t)$
in~\eqref{eq:controlled-admission} and use the sequential activity routing rule from
Section~\ref{sec:scenario3} along a fixed topological ordering $(v_1,\ldots,v_n)$
of $G$. As in Section~\ref{sec:scenario3}, we track incomplete jobs across the
tandem executable state queues $\vec{U}(t)=(U_1(t),\ldots,U_n(t))$, where $U_j(t)$
counts jobs currently waiting for or receiving service at $v_j$. Although
multiple tasks from different jobs can now be processed in parallel at the same
activity $v_j$, each individual job still
progresses sequentially along $v_1\rightarrow\cdots\rightarrow v_n$. Thus, each
completion at $v_j$ still moves one job from $U_j$ to $U_{j+1}$ (or out of the
system when $j=n$), preserving the tandem conservation
equations~\eqref{eq:s3-chain-0}--\eqref{eq:s3-chain-i} and the prefix relation
\begin{equation}
Q_{v_j}(t)=\sum_{i=1}^{j}U_i(t),
\qquad j=1,\ldots,n.
\label{eq:mc-npp-prefix-relation}
\end{equation}

We adapt Algorithm~\ref{alg:pi2} ($\pi_2$) so
that, at each all-idle review epoch $t_k$, it chooses how many parallel service
slots to allocate to each activity. Specifically, using the differential
pressures $p_j(\vec{U}(t_k))=(U_j(t_k)-U_{j+1}(t_k))^+$ (with $U_{n+1}(t)\equiv 0$), the policy first
selects a feasible slot allocation $\vec J^k=(J_{v_j}^k)_{j=1}^n\in\widetilde{\mathcal I}(\vec N)$
that maximizes the total pressure-weighted completion rate, and prunes all zero-pressure activities:
\[
\vec J^k
\in\argmax_{\vec c\in\widetilde{\mathcal I}(\vec N)}
\sum_{j=1}^n c_{v_j}\frac{p_j(\vec{U}(t_k))}{m_{v_j}},
\qquad
I_{v_j}^k:=J_{v_j}^k\mathbf 1\{p_j(\vec{U}(t_k))>0\},
\quad j=1,\ldots,n.
\]
Because reducing slot allocations preserves feasibility, the resulting
configuration $\vec I^k=(I_{v_j}^k)_{j=1}^n$ belongs to
$\widetilde{\mathcal I}(\vec N)$ and achieves the same pressure-weighted rate as
$\vec J^k$. Using the same nominal duration $h_k:=T_0+L_k^\alpha$
and cutoff time $\tau_k:=t_k+h_k$ as in Section~\ref{sec:scenario3} (where
$L_k:=\sum_{j=1}^n U_j(t_k)$), the policy holds $\vec I^k$ fixed during the
nominal interval $[t_k,\tau_k)$ and serves up to $I_{v_j}^k$ tasks from queue $U_j$
in parallel at each activity $v_j$ in FCFS order, immediately starting the next
waiting task whenever an allocated slot becomes free. At $\tau_k$, the policy
stops starting new tasks and waits for all ongoing tasks to finish at the next
review epoch $t_{k+1}$.

The fluid-limit stability analysis of Section~\ref{sec:scenario3} extends
directly to this multi-copy policy for two reasons. First, at each cutoff time
$\tau_k$, each activity $v_j$ has at most $\bar c_{v_j}$ ongoing tasks to drain; because $\bar c_{v_j}$ is a fixed finite constant,
the total time lost to residual-drain periods and boundary frames in the unscaled window
corresponding to a sufficiently small fluid-time neighborhood of any $t>0$ with
$\vec{u}(t)\ne\vec{0}$ remains $o(r_\ell)$. Second, whenever an activity has positive fluid pressure $p_j(\vec{u}(t))>0$, its
fluid queue is strictly positive ($u_j(t)>u_{j+1}(t)\ge0$). On the unscaled
system, this means the queue $U_j$ grows linearly with $r_\ell$. For large $\ell$,
$U_j$ therefore always exceeds the maximum possible slot allocation
$\bar c_{v_j}$ during nearby nominal intervals $[t_k,\tau_k)$, ensuring that all
$I_{v_j}^k$ allocated slots remain continuously busy. Consequently, the
Lyapunov stability argument of Section~\ref{sec:scenario3} carries over
unchanged. Combining this achievability result with the multi-copy extension of
the upper bound in Theorem~\ref{thm:common-upper-bound} yields our capacity
characterization for $\mathcal P^S(\vec N)$. For brevity, we omit the formal proof of Theorem~\ref{thm:mc-capacity}, which is available upon request.

\begin{theorem}
\label{thm:mc-capacity}
For any fixed resource-multiplicity vector $\vec N$:
\begin{enumerate}
\item[\textnormal{(i)}] \emph{Upper bound:} For every admissible policy
$\pi\in\Pi(\vec N)$,
\[
\limsup_{t\to\infty}\frac{D^\pi(t)}{t}\le\mu\bigl(\mathcal P^D(\vec N)\bigr)
\quad\text{a.s.},
\qquad\text{and hence}\qquad
\mu\bigl(\mathcal P^S(\vec N)\bigr)\le\mu\bigl(\mathcal P^D(\vec N)\bigr).
\]
\item[\textnormal{(ii)}] \emph{Achievability:} Under controlled renewal
admissions at any rate $0\le\lambda\le\mu\bigl(\mathcal P^D(\vec N)\bigr)$, the multi-copy
policy defined above makes the system pathwise stable ($Q_v(t)/t\to0$ almost
surely for all $v\in V$) and thus achieves the throughput rate $\lambda$.
\end{enumerate}
Consequently,
\[
\mu\bigl(\mathcal P^S(\vec N)\bigr)
=\mu\bigl(\mathcal P^D(\vec N)\bigr).
\]
\end{theorem}

\clearpage
\end{appendices}

\newpage
\renewcommand{\thepage}{S\arabic{page}}
\setcounter{page}{1}
\renewcommand{\theequation}{S-\arabic{equation}}
\renewcommand{\theHequation}{S-\arabic{equation}}
\setcounter{equation}{0}
\renewcommand{\thelemma}{S.\arabic{lemma}}
\renewcommand{\theHtheorem}{S.\arabic{theorem}}
\setcounter{lemma}{0}
\renewcommand{\theclaim}{S.\arabic{claim}}
\setcounter{claim}{0}
\def\theHlemma{supplement.\arabic{section}.\arabic{lemma}}

\begin{center}
\LARGE{\textbf{Supplemental Material for Review Only} -- \emph{Capacity of Collaborative and Multitasking Stochastic Processes}}
\end{center}

\small

\smallskip

\baselineskip=16.8pt

\section*{Proofs of the Results in Appendix~\ref{sec:multiple-copies}}
\label{app:multiple-copies}

Throughout this supplement, fix a resource-multiplicity vector
$\vec N=(N_w)_{w\in W}\in\mathbb Z_{>0}^W$
under the model and admissibility rules of Appendix~\ref{subsec:mc-model}; as in the Online Appendix, we suppress the superscripts $\pi$ and $\lambda$ when clear from the context. All
pathwise arguments are carried out on the common probability-one event on which
the renewal FLLN of Lemma~\ref{lem:app-renewal-flln} for admissions (when
controlled renewal admissions with $\lambda>0$ are used), the service strong
laws $S_v(k)/k\to m_v$, and the selection estimate of
Lemma~\ref{lem:s2-selection} applied to $\{\sigma_{v,i}\}_{i\ge 1}$ hold for
every activity $v\in V$, where $S_v(k)=\sum_{i=1}^k\sigma_{v,i}$ with
$S_v(0)=0$. The maximum over an empty index set is interpreted as zero.

Because up to $\bar c_v$ tasks can run in parallel at activity $v$ and complete
out of start order, $D_v(t)$ is no longer given by a single renewal counting
process evaluated at the cumulative service effort
$B_v(t)=\int_0^t Y_v(s)\,ds$ summed across all active slots of activity $v$.

The following lemma extends the uniform service-completion FLLN of
Lemma~\ref{lem:s1-completion} to this parallel-slot setting for use in
Lemma~\ref{lem:mc-fluid-characterization} and Theorem~\ref{thm:mc-capacity}.

\begin{lemma}
\label{lem:mc-service-flln}
For every admissible policy $\pi\in\Pi(\vec N)$, almost surely, simultaneously
for every $v\in V$ and every finite $T\ge 0$,
\begin{equation}
\sup_{0\le s\le T}
\left|
\frac{D_v(rs)}{r}
-
\frac{B_v(rs)}{rm_v}
\right|
\longrightarrow 0
\qquad\text{as }r\to\infty;
\label{eq:mc-service-flln}
\end{equation}
in particular, setting $r=t>0$ and $s=1$ gives
$D_v(t)/t-B_v(t)/(tm_v)\to 0$ almost surely as $t\to\infty$.
\end{lemma}

\noindent {\bf Proof of Lemma~\ref{lem:mc-service-flln}:}
Fix an activity $v\in V$. Let $A_v(t)$ denote the number of distinct
activity-$v$ tasks that have entered service for the first time by time $t$.
Because tasks starting across all slots of activity $v$ draw sequentially from
$\{\sigma_{v,i}\}_{i\ge 1}$ (breaking ties among simultaneous starts in
increasing order of job index), these $A_v(t)$ tasks carry service requirements
$\sigma_{v,1},\ldots,\sigma_{v,A_v(t)}$, whose sum is $S_v(A_v(t))$. Let
$\mathcal R_v(t)\subseteq\{1,\ldots,A_v(t)\}$ denote the indices of those
started tasks that remain unfinished at time $t$; by the admissibility
condition in Appendix~\ref{subsec:mc-model}, $|\mathcal R_v(t)|\le\bar c_v$ for
all $t\ge 0$.

For each $i\in\mathcal R_v(t)$, let
$\sigma_{v,i}^{\mathrm{rem}}(t)\in[0,\sigma_{v,i}]$ denote the task's remaining
service requirement at time $t$. Every completed task in
$\{1,\ldots,A_v(t)\}\setminus\mathcal R_v(t)$ has received effort $\sigma_{v,i}$,
whereas each unfinished task in $\mathcal R_v(t)$ has received
$\sigma_{v,i}-\sigma_{v,i}^{\mathrm{rem}}(t)$. Therefore,
\[
B_v(t)
=
S_v(A_v(t))
-
\sum_{i\in\mathcal R_v(t)}\sigma_{v,i}^{\mathrm{rem}}(t),
\qquad
D_v(t)=A_v(t)-|\mathcal R_v(t)|,
\]
and eliminating $A_v(t)$ gives
\[
D_v(t)-\frac{B_v(t)}{m_v}
=
-\frac{S_v(A_v(t))-m_v A_v(t)}{m_v}
-|\mathcal R_v(t)|
+\frac{1}{m_v}\sum_{i\in\mathcal R_v(t)}\sigma_{v,i}^{\mathrm{rem}}(t).
\]
Using $|\mathcal R_v(t)|\le\bar c_v$ and
$0\le\sigma_{v,i}^{\mathrm{rem}}(t)\le\sigma_{v,i}\le\max_{1\le j\le A_v(t)}\sigma_{v,j}$,
we obtain for all $t\ge 0$:
\begin{equation}
\left|D_v(t)-\frac{B_v(t)}{m_v}\right|
\le
\frac{|S_v(A_v(t))-m_vA_v(t)|}{m_v}
+\bar c_v
+\frac{\bar c_v}{m_v}
\max_{1\le i\le A_v(t)}\sigma_{v,i}.
\label{eq:mc-flln-master-bound}
\end{equation}

Because the first and third terms in~\eqref{eq:mc-flln-master-bound} are
indexed by the policy-dependent count $A_v(t)$, replacing $A_v(rs)$ uniformly
over $s\in[0,T]$ with a deterministic $\mathcal O(r)$ horizon requires bounding $A_v(t)$
linearly in $t$. Specifically, $\sigma_{v,i}^{\mathrm{rem}}(t)\le\sigma_{v,i}$,
$|\mathcal R_v(t)|\le\bar c_v$, and $B_v(t)\le\bar c_v t$ imply
\[
S_v(A_v(t))-\bar c_v\max_{1\le i\le A_v(t)}\sigma_{v,i}
\le B_v(t)
\le \bar c_v t.
\]
Since $S_v(k)/k\to m_v>0$ and $\max_{1\le i\le k}\sigma_{v,i}/k\to 0$ as
$k\to\infty$ (by Lemma~\ref{lem:s2-selection} with $C=1$ and $r=k$), we have
$\bigl(S_v(k)-\bar c_v\max_{1\le i\le k}\sigma_{v,i}\bigr)/k\to m_v>0$, so
there exists a finite pathwise integer $K_v$ such that
$S_v(k)-\bar c_v\max_{1\le i\le k}\sigma_{v,i}\ge\frac12 m_v k$ for all
$k>K_v$. Whenever $A_v(t)>K_v$, evaluating at $k=A_v(t)$ gives
$\frac12 m_v A_v(t)\le\bar c_v t$; combining this with the case $A_v(t)\le K_v$
yields
\begin{equation}
A_v(t)
\le
\max\left\{K_v,\,\frac{2\bar c_v}{m_v}t\right\},
\qquad t\ge 0.
\label{eq:mc-service-budget-bound}
\end{equation}

Now fix any finite $T\ge 0$ and set $C_T:=\frac{2\bar c_v}{m_v}T+1$.
By~\eqref{eq:mc-service-budget-bound} and monotonicity of $A_v$, for all
$r\ge K_v$ and all $s\in[0,T]$ we have
$A_v(rs)\le A_v(rT)\le\lfloor C_T r\rfloor$.
Evaluating~\eqref{eq:mc-flln-master-bound} at $t=rs$, dividing by $r>0$, and
taking the supremum over $s\in[0,T]$ gives, for all $r\ge K_v$,
\[
\sup_{0\le s\le T}\left|\frac{D_v(rs)}{r}-\frac{B_v(rs)}{rm_v}\right|
\le
\frac{1}{m_v}\max_{0\le k\le\lfloor C_T r\rfloor}\frac{|S_v(k)-m_v k|}{r}
+\frac{\bar c_v}{r}
+\frac{\bar c_v}{m_v}\max_{1\le i\le C_T r}\frac{\sigma_{v,i}}{r}.
\]
For any $\varepsilon>0$, $S_v(k)/k\to m_v$ yields an integer $K_\varepsilon\ge 1$
such that $|S_v(k)-m_v k|\le\varepsilon k\le\varepsilon C_T r$ for all
$k\in(K_\varepsilon,\lfloor C_T r\rfloor]$. Splitting the maximum over
$\{0,\ldots,\lfloor C_T r\rfloor\}$ at $K_\varepsilon$ gives, for every $r>0$,
\[
\max_{0\le k\le\lfloor C_T r\rfloor}\frac{|S_v(k)-m_v k|}{r}
\le
\frac{1}{r}\max_{0\le k\le K_\varepsilon}|S_v(k)-m_v k|+\varepsilon C_T.
\]
Because $\max_{0\le k\le K_\varepsilon}|S_v(k)-m_v k|$ is finite and
independent of $r$, taking $\limsup_{r\to\infty}$ yields
\[
\limsup_{r\to\infty}\max_{0\le k\le\lfloor C_T r\rfloor}\frac{|S_v(k)-m_v k|}{r}
\le\varepsilon C_T,
\]
and letting $\varepsilon\downarrow 0$ shows that the first term vanishes. As
$r\to\infty$, the second term vanishes trivially, and the third vanishes by the
maximal-sample bound in Lemma~\ref{lem:s2-selection},
establishing~\eqref{eq:mc-service-flln}.
\hfill $\blacksquare$

\medskip

We next establish the multi-copy counterpart of Lemma~\ref{lem:s2-residual-control}
for the policy constructed in Appendix~\ref{subsec:mc-policies}. Because
$(v_1,\ldots,v_n)$ is a topological ordering of $G=(V,A)$, reducing slot counts
preserves membership in $\widetilde{\mathcal I}(\vec N)$, and started tasks run
nonpreemptively to completion, the multi-copy policy is admissible. Moreover, at
each review epoch $t_k$, the backlog satisfies
$L_k=\sum_{j=1}^n U_j(t_k)=Q_{v_n}(t_k)\le N(t_k)$, and at $\tau_k=t_k+h_k$ each
activity $v\in V$ holds at most $\bar c_v$ ongoing tasks with finite remaining
service times; the inductive argument in Lemma~\ref{lem:s2-fluid-characterization}
therefore ensures that $0=t_0<t_1<\cdots$ are finite with
$t_k\ge kT_0\to\infty$ on our common probability-one event.

\begin{lemma}
\label{lem:mc-residual-control}
Under controlled renewal admissions at rate $\lambda\ge 0$ and the multi-copy
policy of Appendix~\ref{subsec:mc-policies}, on the common probability-one event
above, fix a sequence $r_\ell\to\infty$, $t>0$, and $\delta\in(0,t/2)$, and let
$J_\ell:=[r_\ell(t-\delta),\,r_\ell(t+\delta)]$ and
$K_\ell:=\{k\ge 0:t_k\in J_\ell\}$. Whenever there exists $\gamma>0$ such that
$L_k\ge\gamma r_\ell$ for all $k\in K_\ell$ and all sufficiently large $\ell$,
we have:
\begin{enumerate}
\item[\textnormal{(i)}] $\sum_{k\in K_\ell}\Delta_k=o(r_\ell)$, where $\Delta_k:=t_{k+1}-\tau_k$; and
\item[\textnormal{(ii)}] each review frame $[t_k,t_{k+1})$ containing an endpoint of $J_\ell$ has total length $o(r_\ell)$.
\end{enumerate}
Consequently, the complete nominal intervals $[t_k,\tau_k)$ contained in
$J_\ell$ satisfy
\[
\sum_{k:\,[t_k,\tau_k)\subset J_\ell}h_k=2\delta r_\ell-o(r_\ell).
\]
\end{lemma}

\noindent {\bf Proof of Lemma~\ref{lem:mc-residual-control}:}
As in the proof of Lemma~\ref{lem:s2-residual-control}, $L_k\ge\gamma r_\ell$
for all $k\in K_\ell$ implies $h_k=T_0+L_k^\alpha\ge\gamma^\alpha r_\ell^\alpha$
and hence $|K_\ell|\le 1+2\delta\gamma^{-\alpha}r_\ell^{1-\alpha}=o(r_\ell)$.
Moreover, for every frame $k\ge 0$ with $t_k\le r_\ell(t+\delta)$, the admission
FLLN gives $L_k\le N(t_k)\le N\bigl(r_\ell(t+\delta)\bigr)=\mathcal O(r_\ell)$, so
\[
\max_{k:\,t_k\le r_\ell(t+\delta)}h_k
=\max_{k:\,t_k\le r_\ell(t+\delta)}\bigl(T_0+L_k^\alpha\bigr)
=\mathcal O(r_\ell^\alpha)=o(r_\ell),
\]
and thus $\tau_k=t_k+h_k\le r_\ell(t+\delta+1)$ for all large $\ell$. Because at
most $N(\tau_k)$ jobs have been admitted by time $\tau_k$, the number of
activity-$v$ tasks started by $\tau_k$ satisfies
$A_v(\tau_k)\le N(\tau_k)\le N\bigl(r_\ell(t+\delta+1)\bigr)\le Cr_\ell$ for all
large $\ell$ and all $k$ with $t_k\le r_\ell(t+\delta)$, where
$C:=\lambda(t+\delta+1)+1$.

For each $k\ge 0$ and $v\in V$, let $\rho_{v,k}:=B_v(t_{k+1})-B_v(\tau_k)$ denote
the residual-drain service effort at activity $v$ in frame $k$. Clearly $\rho_{v,k}=0$ when $t_{k+1}=\tau_k$; when $t_{k+1}>\tau_k$, under
nonpreemptive service, the unfinished tasks at $\tau_k$ are precisely the active
ones, with index set $\mathcal R_v(\tau_k)\subseteq\{1,\ldots,A_v(\tau_k)\}$
from the proof of Lemma~\ref{lem:mc-service-flln}, so
$|\mathcal R_v(\tau_k)|\le\bar c_v$ and
$\rho_{v,k}\le\sum_{i\in\mathcal R_v(\tau_k)}\sigma_{v,i}$. Because no new tasks
start during $[\tau_k,t_{k+1})$ and all active tasks finish by $t_{k+1}$, the
sets $\mathcal R_v(\tau_k)$ are pairwise disjoint across all $k\ge 0$ with $t_{k+1}>\tau_k$. For all large
$\ell$, their union $\mathcal A_{v,\ell}:=\bigcup_{k\in K_\ell:\,t_{k+1}>\tau_k}\mathcal R_v(\tau_k)$
satisfies $\mathcal A_{v,\ell}\subseteq\{1,\ldots,\lfloor Cr_\ell\rfloor\}$ and
$|\mathcal A_{v,\ell}|\le\bar c_v|K_\ell|\le\lfloor\bar c_v(1+2\delta\gamma^{-\alpha}r_\ell^{1-\alpha})\rfloor=o(r_\ell)$,
so Lemma~\ref{lem:s2-selection} gives
\[
\sum_{k\in K_\ell}\rho_{v,k}
\le
\sum_{i\in\mathcal A_{v,\ell}}\sigma_{v,i}
=o(r_\ell),
\qquad v\in V.
\]
During any nonempty drain interval $[\tau_k,t_{k+1})$, at least one ongoing task
is in service at every instant, meaning $\sum_{v\in V}Y_v(s)\ge 1$ on
$[\tau_k,t_{k+1})$, so integrating over $[\tau_k,t_{k+1})$ gives
$\Delta_k\le\sum_{v\in V}\rho_{v,k}$. Summing over $k\in K_\ell$ across the
finite set $V$ proves part~\textnormal{(i)}.

For part~\textnormal{(ii)}, let $k_\ell^-$ and $k_\ell^+$ denote the unique
frames containing $r_\ell(t-\delta)$ and $r_\ell(t+\delta)$, respectively. Both
satisfy $t_k\le r_\ell(t+\delta)$, so $h_k=o(r_\ell)$,
$A_v(\tau_k)\le Cr_\ell$, and $|\mathcal R_v(\tau_k)|\le\bar c_v$ hold for all
large $\ell$. Applying the maximal-sample bound in Lemma~\ref{lem:s2-selection}
gives
\[
\Delta_k
\le\sum_{v\in V}\rho_{v,k}
\le\sum_{v\in V}\bar c_v\max_{1\le i\le Cr_\ell}\sigma_{v,i}
=o(r_\ell),
\]
and hence $t_{k+1}-t_k=h_k+\Delta_k=o(r_\ell)$ for both $k_\ell^-$ and
$k_\ell^+$. Combining parts~\textnormal{(i)} and~\textnormal{(ii)} by the exact
same argument as at the end of the proof of Lemma~\ref{lem:s2-residual-control}
yields $\sum_{k:\,[t_k,\tau_k)\subset J_\ell}h_k=2\delta r_\ell-o(r_\ell)$.
\hfill $\blacksquare$

\medskip

For any controlled renewal admission rate $\lambda\ge 0$
in~\eqref{eq:controlled-admission}, define the fluid-scaled processes
$\bar U_j^r(t):=U_j(rt)/r$ and $\bar B_{v_j}^r(t):=B_{v_j}(rt)/r$ as
in~\eqref{eq:p0-fluid-scaling} (with $U_{n+1}(t)\equiv\bar U_{n+1}^r(t)\equiv 0$).
The next lemma characterizes the fluid limit under the multi-copy policy.

\begin{lemma}
\label{lem:mc-fluid-characterization}
Under controlled renewal admissions at rate $\lambda\ge 0$ and the multi-copy
policy of Section~\ref{subsec:mc-policies}, almost surely, every sequence
$\{r_\ell\}_{\ell\ge 1}$ with $r_\ell\to\infty$ admits a subsequence $\{r'_m\}_{m\ge 1}$
and a limit trajectory $(\vec{u},\vec{b})$ such that
\[
(\vec{\bar U}^{r'_m},\vec{\bar B}^{r'_m})\longrightarrow (\vec{u},\vec{b})
\qquad\text{u.o.c.\ as }m\to\infty.
\]
Every such fluid limit $(\vec{u},\vec{b})$ satisfies $\vec{u}(0)=\vec{b}(0)=\vec{0}$. Each $u_j$ is nonnegative and
Lipschitz continuous, and each $b_{v_j}$ is nondecreasing and
$\bar c_{v_j}$-Lipschitz. Moreover,
for all $t\ge 0$, the fluid state queues satisfy the tandem balances
\eqref{eq:s3-fluid-0}--\eqref{eq:s3-fluid-i}.
\end{lemma}

\noindent {\bf Proof of Lemma~\ref{lem:mc-fluid-characterization}:}
For any scaling sequence $\{r_\ell\}_{\ell\ge 1}$ with $r_\ell\to\infty$, the bound $0\le Y_{v_j}(s)\le\bar c_{v_j}$
implies that each $\bar B_{v_j}^{r_\ell}$ starts at zero and is nondecreasing and
$\bar c_{v_j}$-Lipschitz. Arzel\`a--Ascoli diagonalization (as in the proof of
Lemma~\ref{lem:s1-fluid-characterization}) yields a subsequence $\{r'_m\}_{m\ge 1}$
along which $\vec{\bar B}^{r'_m}\to\vec{b}$ u.o.c., with $\vec{b}(0)=\vec{0}$ and the same monotonicity and Lipschitz constants. Along the same subsequence,
Lemma~\ref{lem:mc-service-flln}, the admission FLLN $N(r'_m t)/r'_m\to\lambda t$
u.o.c., and the tandem conservation equations~\eqref{eq:s3-chain-0}--\eqref{eq:s3-chain-i}
give $\vec{\bar U}^{r'_m}\to\vec{u}$ u.o.c.\ and the tandem balances~\eqref{eq:s3-fluid-0}--\eqref{eq:s3-fluid-i}. The scaled queues are nonnegative, so each $u_j$ is nonnegative. The balances give $u_j(0)=0$ and Lipschitz continuity of each $u_j$.
\hfill $\blacksquare$

\medskip

For any fluid state
$\vec{u}=(u_1,\ldots,u_n)\in\mathbb R_+^n$ (with $u_{n+1}:=0$), recall
$p_j(\vec{u})=(u_j-u_{j+1})^+$ and define the multi-copy maximum pressure-weighted
completion rate
\[
W_{\vec N}^{\mathrm P}(\vec{u})
:=
\max_{\vec c\in\widetilde{\mathcal I}(\vec N)}
\sum_{j=1}^n c_{v_j}\frac{p_j(\vec{u})}{m_{v_j}}.
\]
The next lemma establishes the slot-weighted pressure
identities under the multi-copy policy.

\begin{lemma}
\label{lem:mc-fluid-identities}
Under controlled renewal admissions at rate $\lambda\ge 0$ and the multi-copy
policy of Section~\ref{subsec:mc-policies}, almost surely, every fluid limit
$(\vec{u},\vec{b})$ satisfies, at every regular time $t>0$, $\dot b_{v_j}(t)=0$ whenever
$u_j(t)<u_{j+1}(t)$, and if $\vec{u}(t)\ne \vec{0}$,
\begin{equation}
\sum_{j=1}^n\frac{u_j(t)-u_{j+1}(t)}{m_{v_j}}\dot b_{v_j}(t)
=\sum_{j=1}^n\frac{p_j(\vec{u}(t))}{m_{v_j}}\dot b_{v_j}(t)
=W_{\vec N}^{\mathrm P}(\vec{u}(t)).
\label{eq:mc-npp-signed-identity}
\end{equation}
\end{lemma}

\begingroup
\setlength{\emergencystretch}{1em}
\noindent {\bf Proof of Lemma~\ref{lem:mc-fluid-identities}:}
Consider any fluid limit $(\vec{u},\vec{b})$ attained along a
scaling sequence $r_\ell\to\infty$, so $(\vec{\bar U}^{r_\ell},\vec{\bar B}^{r_\ell})\to(\vec{u},\vec{b})$ u.o.c., and fix any time
$t>0$ with $\vec{u}(t)\ne \vec{0}$. Continuity of $\vec{u}$ and $\vec{\bar U}^{r_\ell}\to \vec{u}$ u.o.c.\ yield
$\delta_0\in(0,t/2)$ and $\gamma>0$ such that for every
$\delta\in(0,\delta_0)$ and all large $\ell$, every frame starting in
$J_\ell:=[r_\ell(t-\delta),\,r_\ell(t+\delta)]$ satisfies
$L_k=r_\ell\sum_{j=1}^n\bar U_j^{r_\ell}(t_k/r_\ell)\ge\gamma r_\ell$.
Setting $\mathcal C_\ell:=\{k\ge 0:[t_k,\tau_k)\subset J_\ell\}$,
Lemma~\ref{lem:mc-residual-control} gives
$\sum_{k\in\mathcal C_\ell}h_k=2\delta r_\ell-o(r_\ell)$. Removing the finitely
many pairwise disjoint half-open subintervals
$\{[t_k,\tau_k):k\in\mathcal C_\ell\}$ from
$[r_\ell(t-\delta),\,r_\ell(t+\delta))$ leaves finitely many disjoint half-open
subintervals of total length
$2\delta r_\ell-\sum_{k\in\mathcal C_\ell}h_k=o(r_\ell)$, and since
$0\le B_{v_j}(b)-B_{v_j}(a)\le\bar c_{v_j}(b-a)$ on every subinterval $[a,b)$,
we obtain for every $j=1,\ldots,n$:
\begin{equation}
\label{eq:mc-window-busy-diff}
0\le
B_{v_j}\bigl(r_\ell(t+\delta)\bigr)-B_{v_j}\bigl(r_\ell(t-\delta)\bigr)
-
\sum_{k\in\mathcal C_\ell}\bigl[B_{v_j}(\tau_k)-B_{v_j}(t_k)\bigr]
\le
\bar c_{v_j}\Bigl(2\delta r_\ell-\sum_{k\in\mathcal C_\ell}h_k\Bigr)
=o(r_\ell).
\end{equation}
\endgroup

Now fix a regular time $t>0$ with $\vec{u}(t)\ne \vec{0}$, and let
$P:=\{j\in\{1,\ldots,n\}:p_j(\vec{u}(t))>0\}\ne\emptyset$ and
$M^*:=\argmax_{\vec c\in\widetilde{\mathcal I}(\vec N)}\sum_{j=1}^n c_{v_j}p_j(\vec{u}(t))/m_{v_j}$.
As in the proof of~\eqref{eq:s3-fluid-positive-pressure} in
Lemma~\ref{prop:s3-fluid-pressure-identities}, there exist $\eta_1>0$ and
$\delta_1\in(0,\delta_0]$ such that for any fixed $\delta\in(0,\delta_1)$, all
sufficiently large $\ell$, and every $k\in\mathcal C_\ell$, we have
$\vec J^k\in M^*$ and $U_j(\theta)-U_{j+1}(\theta)\ge\eta_1 r_\ell$ for all
$j\in P$ and $\theta\in[t_k,\tau_k)$. Setting $\theta=t_k$ gives
$p_j(\vec{U}(t_k))\ge\eta_1 r_\ell>0$, so zero-pressure pruning retains all allocated
slots on $P$: $I_{v_j}^k=J_{v_j}^k$ for every $j\in P$.

To ensure that all $I_{v_j}^k$ parallel slots of each stage $j\in P$ remain
fully utilized throughout $[t_k,\tau_k)$, note that $\eta_1>0$ and
$\max_{j\in P}\bar c_{v_j}<\infty$ are independent of $\ell$, whereas
$r_\ell\to\infty$; hence $\eta_1 r_\ell>\max_{j\in P}\bar c_{v_j}$ holds for
all sufficiently large $\ell$. Because every feasible configuration satisfies
$I_{v_j}^k\le\bar c_{v_j}$ and $U_{j+1}(\theta)\ge 0$, every
$k\in\mathcal C_\ell$ then satisfies
\[
U_j(\theta)\ge U_j(\theta)-U_{j+1}(\theta)\ge\eta_1 r_\ell>\bar c_{v_j}\ge I_{v_j}^k,
\qquad j\in P,\quad \theta\in[t_k,\tau_k).
\]
Recall that all resources are idle at $t_k$ and that $U_j(\theta)$ counts jobs
waiting for or receiving service at $v_j$. At $t_k$, the policy immediately
starts $I_{v_j}^k$ tasks from queue $U_j$ in parallel; throughout $[t_k,\tau_k)$,
whenever fewer than $I_{v_j}^k$ tasks are in service at $v_j$
($Y_{v_j}(\theta)<I_{v_j}^k$), at least
$U_j(\theta)-Y_{v_j}(\theta)>I_{v_j}^k-I_{v_j}^k=0$ (hence at least one)
waiting job is available in queue $U_j$ and immediately fills the free slot.
Thus $Y_{v_j}(\theta)=I_{v_j}^k=J_{v_j}^k$ for all $\theta\in[t_k,\tau_k)$ and
$j\in P$, and integrating over $[t_k,\tau_k)$ gives
$B_{v_j}(\tau_k)-B_{v_j}(t_k)=\int_{t_k}^{\tau_k}Y_{v_j}(\theta)\,d\theta=J_{v_j}^k h_k$.
Using $p_j(\vec{u}(t))=0$ for $j\notin P$ and $\vec J^k\in M^*$ then yields, for
every $k\in\mathcal C_\ell$,
\[
\sum_{j=1}^n\frac{p_j(\vec{u}(t))}{m_{v_j}}\bigl[B_{v_j}(\tau_k)-B_{v_j}(t_k)\bigr]
=
h_k\sum_{j\in P}J_{v_j}^k\frac{p_j(\vec{u}(t))}{m_{v_j}}
=
h_k\sum_{j=1}^n J_{v_j}^k\frac{p_j(\vec{u}(t))}{m_{v_j}}
=
h_k W_{\vec N}^{\mathrm P}(\vec{u}(t)).
\]
Weighting~\eqref{eq:mc-window-busy-diff} by $p_j(\vec{u}(t))/m_{v_j}\ge 0$, summing
over $j=1,\ldots,n$, and substituting the per-frame identity above together with
$\sum_{k\in\mathcal C_\ell}h_k=2\delta r_\ell-o(r_\ell)$ yield
\[
\sum_{j=1}^n\frac{p_j(\vec{u}(t))}{m_{v_j}}
\Bigl[B_{v_j}\bigl(r_\ell(t+\delta)\bigr)-B_{v_j}\bigl(r_\ell(t-\delta)\bigr)\Bigr]
=W_{\vec N}^{\mathrm P}(\vec{u}(t))\sum_{k\in\mathcal C_\ell}h_k+o(r_\ell)
=2\delta r_\ell W_{\vec N}^{\mathrm P}(\vec{u}(t))+o(r_\ell).
\]
Dividing by $2\delta r_\ell$ and letting $\ell\to\infty$ via
$\bar B_{v_j}^{r_\ell}(t\pm\delta)=B_{v_j}\bigl(r_\ell(t\pm\delta)\bigr)/r_\ell\to b_{v_j}(t\pm\delta)$
yields
\[
\sum_{j=1}^n\frac{p_j(\vec{u}(t))}{m_{v_j}}
\frac{b_{v_j}(t+\delta)-b_{v_j}(t-\delta)}{2\delta}
=W_{\vec N}^{\mathrm P}(\vec{u}(t)),
\]
and letting $\delta\downarrow 0$ at the regular time $t$ establishes the second
equality in~\eqref{eq:mc-npp-signed-identity}.

Finally, suppose $u_j(t)<u_{j+1}(t)$ for some $j\in\{1,\ldots,n\}$ at a regular
time $t>0$. Then $u_{j+1}(t)>u_j(t)\ge 0$, so $\vec{u}(t)\ne \vec{0}$
and~\eqref{eq:mc-window-busy-diff} holds for every $\delta\in(0,\delta_0)$. As
in the proof of~\eqref{eq:s3-fluid-signed-pressure} in
Lemma~\ref{prop:s3-fluid-pressure-identities}, for sufficiently small
$\delta\in(0,\delta_0)$ and all large $\ell$, every frame $k\in\mathcal C_\ell$
has $t_k\in J_\ell$ and hence $U_j(t_k)-U_{j+1}(t_k)<0$, giving
$p_j(\vec{U}(t_k))=0$ and $I_{v_j}^k=0$; since all resources are idle at $t_k$,
activity $v_j$ never runs during $[t_k,\tau_k)$ and
$B_{v_j}(\tau_k)-B_{v_j}(t_k)=0$. Substituting this
into~\eqref{eq:mc-window-busy-diff} yields
$0\le B_{v_j}\bigl(r_\ell(t+\delta)\bigr)-B_{v_j}\bigl(r_\ell(t-\delta)\bigr)\le\bar c_{v_j}\bigl(2\delta r_\ell-\sum_{k\in\mathcal C_\ell}h_k\bigr)=o(r_\ell)$.
Dividing by $2\delta r_\ell$ and letting $\ell\to\infty$ via
$\bar B_{v_j}^{r_\ell}(t\pm\delta)\to b_{v_j}(t\pm\delta)$ gives
$\bigl[b_{v_j}(t+\delta)-b_{v_j}(t-\delta)\bigr]/(2\delta)=0$, and letting
$\delta\downarrow 0$ at the regular time $t$ yields $\dot b_{v_j}(t)=0$.
Consequently, at any regular time $t>0$ with $\vec{u}(t)\ne \vec{0}$, every
$j\in\{1,\ldots,n\}$ satisfies
$\bigl(u_j(t)-u_{j+1}(t)\bigr)\dot b_{v_j}(t)=p_j(\vec{u}(t))\dot b_{v_j}(t)$ (directly when
$u_j(t)\ge u_{j+1}(t)$, and because both sides vanish when
$u_j(t)<u_{j+1}(t)$), which combines with the second equality to
complete~\eqref{eq:mc-npp-signed-identity}.
\hfill $\blacksquare$

\medskip

\noindent {\bf Proof of Theorem~\ref{thm:mc-capacity}:}
We first prove part~\textnormal{(i)}.
Fix an admissible policy $\pi\in\Pi(\vec N)$, and let
$\vec Y(s):=(Y_v(s))_{v\in V}$ for $s\ge 0$. For each
$\vec c\in\widetilde{\mathcal I}(\vec N)$ and $t>0$, define the realized
configuration occupation fraction
\[
x_{\vec c}(t):=\frac{1}{t}\int_0^t\mathbf 1\{\vec Y(s)=\vec c\}\,ds.
\]
Because $\vec Y(s)\in\widetilde{\mathcal I}(\vec N)$ for almost every $s\ge 0$
and $\widetilde{\mathcal I}(\vec N)$ is finite and contains the zero vector,
$\vec x(t)=(x_{\vec c}(t))_{\vec c\in\widetilde{\mathcal I}(\vec N)}\in\Delta_{\widetilde{\mathcal I}(\vec N)}$.
Substituting $x_{\vec c}(t)$ and using
$\sum_{\vec c\in\widetilde{\mathcal I}(\vec N)}c_v\mathbf 1\{\vec Y(s)=\vec c\}=Y_v(s)$
gives
\[
s_v^{\vec N}(\vec x(t))
=\sum_{\vec c\in\widetilde{\mathcal I}(\vec N)}x_{\vec c}(t)\frac{c_v}{m_v}
=\frac{1}{tm_v}\int_0^t\sum_{\vec c\in\widetilde{\mathcal I}(\vec N)}c_v\mathbf 1\{\vec Y(s)=\vec c\}\,ds
=\frac{1}{tm_v}\int_0^t Y_v(s)\,ds
=\frac{B_v(t)}{tm_v},
\quad v\in V.
\]
Define $\varepsilon(t):=\max_{v\in V}\bigl|D_v(t)/t-s_v^{\vec N}(\vec x(t))\bigr|$;
by Lemma~\ref{lem:mc-service-flln} and the finiteness of $V$,
$\varepsilon(t)\to 0$ almost surely as $t\to\infty$. Since
$D(t)\le\min_{v\in V}D_v(t)$ and
$\vec x(t)\in\Delta_{\widetilde{\mathcal I}(\vec N)}$ is a feasible
time-sharing allocation in the benchmark program~\eqref{eq:mc-benchmark}, we
have, for all $t>0$,
\[
\frac{D(t)}{t}
\le\min_{v\in V}\frac{D_v(t)}{t}
\le\min_{v\in V}s_v^{\vec N}(\vec x(t))+\varepsilon(t)
\le\max_{\vec x\in\Delta_{\widetilde{\mathcal I}(\vec N)}}\min_{v\in V}s_v^{\vec N}(\vec x)+\varepsilon(t)
=\mu\bigl(\mathcal P^D(\vec N)\bigr)+\varepsilon(t).
\]
Taking $\limsup_{t\to\infty}$ yields
$\limsup_{t\to\infty}D(t)/t\le\mu\bigl(\mathcal P^D(\vec N)\bigr)$ almost
surely, which implies $r^\pi\le\mu\bigl(\mathcal P^D(\vec N)\bigr)$ for every
$\pi\in\Pi(\vec N)$ and hence
$\mu\bigl(\mathcal P^S(\vec N)\bigr)\le\mu\bigl(\mathcal P^D(\vec N)\bigr)$.

We then prove part~\textnormal{(ii)}.
Fix $0\le\lambda\le\mu\bigl(\mathcal P^D(\vec N)\bigr)$. Recall the convention $u_{n+1}=0$ in $p_j(\vec{u})=(u_j-u_{j+1})^+$. Because the simplex
$\Delta_{\widetilde{\mathcal I}(\vec N)}$ is compact and
$\vec x\mapsto\min_{v\in V}s_v^{\vec N}(\vec x)$ is continuous, the benchmark
program~\eqref{eq:mc-benchmark} attains its maximum at some
$\vec x^*\in\Delta_{\widetilde{\mathcal I}(\vec N)}$, so that
$\min_{v\in V}s_v^{\vec N}(\vec x^*)=\mu\bigl(\mathcal P^D(\vec N)\bigr)$ and
hence $s_v^{\vec N}(\vec x^*)\ge\mu\bigl(\mathcal P^D(\vec N)\bigr)$ for every
$v\in V$. Since $x_{\vec c}^*\ge 0$ and
$\sum_{\vec c\in\widetilde{\mathcal I}(\vec N)}x_{\vec c}^*=1$, for every
$\vec{u}\in\mathbb R_+^n$ the maximum in $W_{\vec N}^{\mathrm P}(\vec{u})$ is at least the
convex combination under $\vec x^*$:
\begin{align*}
W_{\vec N}^{\mathrm P}(\vec{u})
=\max_{\vec c\in\widetilde{\mathcal I}(\vec N)}
\sum_{j=1}^n c_{v_j}\frac{p_j(\vec{u})}{m_{v_j}}
&\ge\sum_{\vec c\in\widetilde{\mathcal I}(\vec N)}x_{\vec c}^*
\sum_{j=1}^n c_{v_j}\frac{p_j(\vec{u})}{m_{v_j}} \\
&=\sum_{j=1}^n p_j(\vec{u})
\Biggl(\sum_{\vec c\in\widetilde{\mathcal I}(\vec N)}x_{\vec c}^*\frac{c_{v_j}}{m_{v_j}}\Biggr)
=\sum_{j=1}^n p_j(\vec{u})s_{v_j}^{\vec N}(\vec x^*)
\ge\mu\bigl(\mathcal P^D(\vec N)\bigr)\sum_{j=1}^n p_j(\vec{u}).
\end{align*}

Consider the quadratic Lyapunov function $L(\vec{u}):=\frac12\sum_{j=1}^n u_j^2$ along
any fluid limit $(\vec{u},\vec{b})$ from Lemmas~\ref{lem:mc-fluid-characterization} and~\ref{lem:mc-fluid-identities}. Differentiating
$L(\vec{u}(t))$ along the tandem balances~\eqref{eq:s3-fluid-0}--\eqref{eq:s3-fluid-i}
and applying~\eqref{eq:mc-npp-signed-identity} gives, at
every regular time $t>0$ with $\vec{u}(t)\ne \vec{0}$,
\begin{align*}
\frac{d}{dt}L(\vec{u}(t))
=\sum_{j=1}^n u_j(t)\dot u_j(t)
&=u_1(t)\Bigl(\lambda-\frac{\dot b_{v_1}(t)}{m_{v_1}}\Bigr)
+\sum_{j=2}^n u_j(t)\Bigl(\frac{\dot b_{v_{j-1}}(t)}{m_{v_{j-1}}}-\frac{\dot b_{v_j}(t)}{m_{v_j}}\Bigr) \\
&=\lambda u_1(t)-\sum_{j=1}^n\frac{u_j(t)-u_{j+1}(t)}{m_{v_j}}\dot b_{v_j}(t)
=\lambda u_1(t)-W_{\vec N}^{\mathrm P}(\vec{u}(t)).
\end{align*}
By~\eqref{eq:arrival_bound},
$u_1(t)=\sum_{j=1}^n\bigl(u_j(t)-u_{j+1}(t)\bigr)\le\sum_{j=1}^n p_j(\vec{u}(t))$, so
$\lambda u_1(t)\le\lambda\sum_{j=1}^n p_j(\vec{u}(t))$. Combining this upper bound
with $W_{\vec N}^{\mathrm P}(\vec{u}(t))\ge\mu\bigl(\mathcal P^D(\vec N)\bigr)\sum_{j=1}^n p_j(\vec{u}(t))$
yields, at every regular time $t>0$ with $\vec{u}(t)\ne \vec{0}$,
\[
\frac{d}{dt}L(\vec{u}(t))
\le\lambda\sum_{j=1}^n p_j(\vec{u}(t))-\mu\bigl(\mathcal P^D(\vec N)\bigr)\sum_{j=1}^n p_j(\vec{u}(t))
=-\Bigl(\mu\bigl(\mathcal P^D(\vec N)\bigr)-\lambda\Bigr)\sum_{j=1}^n p_j(\vec{u}(t))
\le 0,
\]
while $\frac{d}{dt}L(\vec{u}(t))=0$ at regular times with $\vec{u}(t)=\vec{0}$. Because each $u_j$
is Lipschitz continuous, $s\mapsto L(\vec{u}(s))$ is Lipschitz continuous on every
finite interval $[0,t]$. Integrating its derivative over $[0,t]$ with $\vec{u}(0)=\vec{0}$
yields $0\le L(\vec{u}(t))=L(\vec{u}(0))+\int_0^t\frac{d}{ds}L(\vec{u}(s))\,ds\le 0$, and hence
$\vec{u}(t)=\vec{0}$ for all $t\ge 0$.

Together with Lemma~\ref{lem:mc-fluid-characterization}, this implies that,
almost surely, every sequence of scaling parameters tending to infinity admits a
subsequence along which the fluid-scaled executable queues converge u.o.c.\ to
$\vec{0}$. Since $\bar Q_{v_j}^r(t)=\sum_{i=1}^j \bar U_i^r(t)$ holds for all
$r>0$ by~\eqref{eq:mc-npp-prefix-relation}, the fluid-scaled unfinished task
counts likewise converge u.o.c.\ to $\vec{q}(t)\equiv\vec{0}$ along the same
subsequence; Lemma~\ref{prop:fluid-weak-to-rate} then yields $Q_v(t)/t\to 0$
almost surely for all $v\in V$. By
Proposition~\ref{prop:activity-characterization}, the multi-copy policy achieves
every throughput rate $0\le\lambda\le\mu\bigl(\mathcal P^D(\vec N)\bigr)$. Since
this nonpreemptive policy respects any precedence DAG $G=(V,A)$ (including
$A=\emptyset$) and remains admissible when preemption is allowed
($\mathcal Z=0$), it belongs to $\Pi(\vec N)$ across all operating regimes,
giving $\mu\bigl(\mathcal P^S(\vec N)\bigr)\ge\mu\bigl(\mathcal P^D(\vec N)\bigr)$.
Combining this with part~\textnormal{(i)} establishes
$\mu\bigl(\mathcal P^S(\vec N)\bigr)=\mu\bigl(\mathcal P^D(\vec N)\bigr)$.
\hfill $\blacksquare$
\end{document}